\documentclass[11pt,a4paper]{article}

\usepackage[T1]{fontenc}
\ifdefined\XeTeXversion
  \usepackage{newunicodechar}
  \newunicodechar{‑}{\mbox{-}}
  \newunicodechar{’}{\textquoteright}
\else
  \usepackage[utf8]{inputenc}
  \DeclareUnicodeCharacter{2011}{\mbox{-}}
\fi
\usepackage{lmodern}
\PassOptionsToPackage{legacycolonsymbols}{mathtools}
\usepackage{amsmath,amssymb,amsthm,mathtools}
\usepackage{graphicx}
\usepackage{booktabs,array}
\usepackage{geometry}
\usepackage{xcolor}
\usepackage{hyperref}
\usepackage{fancyhdr}
\usepackage{lastpage}
\usepackage{enumitem}
\usepackage{titlesec}
\usepackage{makecell}
\usepackage{multirow} 
\usepackage{longtable} 
\usepackage{subcaption} 

\definecolor{headingblue}{HTML}{374CA9}
\definecolor{linkgreen}{HTML}{008002}
\hypersetup{colorlinks=true,linkcolor=linkgreen,citecolor=linkgreen,urlcolor=linkgreen}

\titleformat{\section}{\large\bfseries\color{headingblue}}{\thesection}{1em}{}
\titleformat{\subsection}{\normalsize\bfseries\color{headingblue}}{\thesubsection}{1em}{}

\fancypagestyle{plain}{\fancyhf{}\fancyfoot[C]{\thepage/\pageref*{LastPage}}}

\numberwithin{equation}{section}

\newtheorem{lem}{Lemma}[section]
\newtheorem{thm}{Theorem}[section]
\newtheorem{defi}{Definition}[section]
\newtheorem{prop}{Proposition}[section]
\newtheorem{cor}{Corollary}[section]
\newtheorem{rem}{Remark}[section]

\newcommand{\dd}{\,\mathrm{d}}
\newcommand{\R}{\mathbb{R}}

\def\bea{\begin{eqnarray}}
	\def\eea{\end{eqnarray}}
\def\no{\noindent}

\def\Sp{{\mathrm {Sp}}}

\def\a{{\alpha}}
\def\b{{\beta}}

\date{December 15, 2026}
\begin{document}

    \title{Linear Stability of Lagrangian Solutions in the Planar Weak Force Three-Body Problem via Index Theory}
	
	\author{Xijun Hu\textsuperscript{1}
		\quad Zhiwen Qiao\textsuperscript{2,3}
		\quad Shimin Wang\textsuperscript{1}
		\quad Yifan Yang\textsuperscript{1}
		\\ \\
		\textsuperscript{1} School of Mathematics, Shandong University, 27 Shanda Nanlu,\\
		250100 Jinan, P. R. China\\
        \textsuperscript{2} Institute of Artificial Intelligence, Great Bay Institute for Advanced Study,\\ Great Bay University, Dongguan 523000, China\\
         \textsuperscript{3} School of Mathematical Sciences, University of Science and Technology of China,\\ Hefei 230026, China
		\thanks{E-mails: xjhu@sdu.edu.cn, qiaozw@gbu.edu.cn, shmwang@sdu.edu.cn, yangyf@mail.sdu.edu.cn.}
	}
	
	\maketitle
    \begin{abstract}
        We study the linear stability of equilateral triangular homographic solutions in the planar three-body problem under weak force potentials, including homogeneous potentials of degree $-\alpha$ ($0<\alpha<2$) and the logarithmic potential. 
        We first consider the dependence of the apsidal angle on the orbital eccentricity $e$ and $\alpha$ and use this dependence to obtain the normal form for Kepler-type orbits. 
        We adapt the symplectic coordinates of Meyer and Schmidt \cite{MeyerSchmidt2005} to the weak force setting to obtain the essential part of the variational system, showing that, for each fixed $\alpha$, the stability of these solutions depends only on the mass parameter $\beta$ and the eccentricity $e$. 
        Using Maslov-type index theory and symplectic normal forms, we rigorously analyze the stability types in the parameter domain $(\beta,e) \in [0,9] \times [0,1)$.
        Through computing indices and normal forms on the boundaries ($e=0$, $\beta=0$, and $\beta=9$) and showing the non-increasing property of the $\omega$-index in $\beta$ for each fixed $e$, we characterize the curves that divide the full rectangle range into regions of distinct stability.
        We find that these curves are the degeneracy curves and the right envelope curve of the $\omega$-degeneracy curves.
        A key result we find is that for $0\leq\alpha<1$, a $1$-degeneracy curve starts from $(\beta,e)=(0,0)$ and enters the interior of the parameter domain, marking a significant departure from the Newtonian case. 
        Our work generalizes the stability analysis of elliptic Lagrangian solutions in the Newtonian problem to a broader class of weak force potentials.
	\end{abstract}

    \no{\bf Key Words: three-body problem, linear stability,  weak force potential, Lagrangian solution, apsidal angle, Maslov-type index }
    
    \tableofcontents
    
    \section{Introduction}
We consider the planar three-body problem for two types of weak force potentials: the homogeneous potential of degree $-\alpha$ for $\alpha\in(0,2)$ and the logarithmic potential, which can be considered as the limiting case $\alpha=0$. Denote by $q_1,q_2,q_3\in \mathbb{R}^2$ the position vectors of three particles with masses $m_1>0$ and $m_2,m_3\geq 0$ respectively. The equations of motion are
\begin{equation}\label{eq1}
	m_i\ddot q_i =\dfrac{\partial U_\alpha(q)}{\partial q_i},\ \ \text{for}\ i=1,2,3, 
\end{equation}
where $U_\alpha(q)=U_{\a}(q_1,q_2,q_3)$ takes the following form
 \begin{equation*}
 	U_\alpha(q)=
 		\begin{cases}
 			\sum\limits_{1\leq i <j\leq 3} \dfrac{m_im_j}{\alpha\|q_i-q_j\|^{\alpha}}, &\alpha\in(0,2), 		\\[6pt]

\sum\limits_{1\leq i <j\leq 3} -m_im_j\log \|q_i-q_j\|, & \alpha=0.
 		\end{cases}
\end{equation*}
Here, the symbol $\| \cdot \|$ represents the Euclidean norm in $\mathbb{R}^2$. Assuming the center of mass is at the origin, the configuration $q(t)=(q_1(t),q_2(t),q_3(t))$ takes
values in the collision-free configuration space
\begin{equation}
    \hat{\mathcal{X}}=\left\{q=(q_1,q_2,q_3)\in\mathbb{R}^{2\times3} \,\middle| \, \sum_{i=1}^{3}m_iq_i=0, \quad q_i\neq q_j,\forall i\neq j\right\}.
    \end{equation}

The potentials $U_\alpha$ serve as models in various fields. For example, homogeneous potentials arise in astrophysics and quantum mechanics, while the logarithmic potential has significant applications in galactic dynamics. 
Obviously, when $\alpha =1$, it is the classical Newtonian case governed by the law of universal gravitation. 

For the Legendre transformation and the Hamiltonian reduction we take all three masses to be positive. Cases with vanishing masses are understood by continuous extension of the essential system \eqref{redeq3} in $\beta$. The system \eqref{eq1} can then be converted into a Hamiltonian system by a Legendre transformation. Let $p_1,p_2,p_3\in\mathbb{R}^2$ be the momentum vectors of the particles, respectively. The Hamiltonian system corresponding to \eqref{eq1} is
\begin{equation}\label{hameq}
	\dot p_i = -\frac{\partial H}{\partial q_i}, 
	\quad  
	\dot q_i = \frac{\partial H}{\partial p_i},\ \  i=1,2,3,
\end{equation}
with Hamiltonian function
\begin{equation}\label{hamfunction}
	H(p,q)=H(p_1,p_2,p_3;q_1,q_2,q_3)=
	\sum_{i=1}^3 \frac{\|p_i\|^2}{2m_i} - U_{\a}(q).
\end{equation}

For general weak potentials, there is also a special class of solutions to the equation \eqref{eq1} provided by the 
homographic solutions.
Namely, the three bodies maintain a central 
configuration at any time while each body undergoes Kepler-type motion about the center of mass. 
Let $(a_1,a_2,a_3) \in \hat{\mathcal{X}}$ be a central configuration for the three-body problem with the weak force potential. It satisfies the algebraic equations
\begin{equation}\label{cceq}
	-\lambda_{\alpha} m_ia_i=\frac{\partial U_{\alpha}}{\partial a_i},\ \ i=1,2,3,
\end{equation}
for the constant 
\begin{equation*}
	\lambda_{\alpha}=	\begin{cases}
		\alpha U_{\alpha}(a)/I(a), &\alpha\in(0,2),	\\
		\sum\limits_{1\leq i < j\leq 3}m_im_j /I(a), &  \alpha=0,	
	\end{cases}
\end{equation*}
where $I(a)=\sum_{i=1}^{3}m_i\|a_i\|^2$ is the moment of inertia;  in particular, $\lambda_{\alpha}>0$. 
Consider a solution $z(t) \in \mathbb{R}^2$ of the Kepler-type equation with the weak force potential
\begin{equation}\label{Kepler equ}
	\ddot z(t) =
	-\dfrac{\lambda_{\alpha}z(t)}{\|z(t)\|^{\alpha+2}}, \ \ \alpha\in[0,2).
\end{equation}
In polar coordinates $(r,\theta)$, we write $z(t) = r(t) (\cos \theta(t), \sin \theta(t))$. Then $q(t) = r(t) R(\theta(t)) (a_1,a_2,a_3)$ is a homographic solution of \eqref{eq1} where $R(\theta) = \begin{pmatrix}
    \cos \theta & -\sin \theta \\
    \sin \theta & \cos \theta
\end{pmatrix}.$

A fundamental example of a central configuration is Lagrange’s equilateral triangular configuration. 
In the Newtonian case $(\a=1)$, this configuration leads to elliptic relative equilibria. 
In \cite{martinezAnalysisStabilityFamily2006}, the authors showed that for positive masses, up to translation, rotation and scaling, there are exactly three collinear central configurations and two equilateral triangular configurations for the equation \eqref{cceq} when the Newtonian potential is generalized to the weak force potential for $\alpha \in [0,2)$. Consequently, we consider the corresponding homographic solutions in which the three bodies preserve an equilateral triangular shape at all times, and each body travels along a Kepler-type orbit about the center of mass of the system. We refer to these trajectories as \textbf{Lagrangian orbits}.

Crucially, the Kepler-type orbits are generally not periodic for $\alpha \in [0,1) \cup (1,2)$, unlike the classical Newtonian case. This is a consequence of Bertrand's Theorem, which shows that the inverse-square ($\alpha =1$) and linear forces ($\alpha =-2$) are the only smooth central forces such that every bounded orbit is closed \cite{bertrand1873}; see also \cite{santos2009} and \cite{whittaker1959}.
The angle between two successive apses (pericentres and apocentres) of a bounded orbit is called the apsidal angle.
The apsidal angle's dependence on the orbits is fundamental for deriving the normal form of Kepler-type orbits in Section \ref{sec:kepler}. 
So our first result concerns the apsidal angle of Kepler-type motion under the weak force potential. 

It turns out that the apsidal angle, denoted by $\theta(\alpha,e)$, depends only on the potential exponent $\alpha$ and the orbit eccentricity $e$, which is given in Section \ref{sec:alpha-kepler-apsidal-angle}.
For a fixed $\alpha \in (-2,1)$, Castelli \cite{castelli2014,castelli2015} proved that the apsidal angle is strictly monotonically decreasing with eccentricity, including the logarithmic case.  
For $\alpha \in (1,2)$, Rojas \cite{rojas2018} used the theory of potential oscillators to obtain that the apsidal angle is strictly monotonically increasing with eccentricity.
For $\alpha = 1$, it corresponds to the Kepler problem with $\theta(1, e) \equiv \pi$.

By contrast, we consider how the apsidal angle varies with $\alpha$ while $e$ is fixed.  Valluri, Yu, Smith, and Wiegert derived $\theta(N,e)$ for a central force proportional to $r^{-N}$ and studied its derivative with respect to $N$ numerically on $1 \leq N < 3$ in \cite{valluri2005}; in our notation, $N = \alpha + 1$. 
In this work, we rewrite the improper integral for the apsidal angle as a proper integral and show that for each fixed eccentricity $e$, the apsidal angle increases with $\alpha$. This gives a complete characterization of the geometry of these orbits.
So we conclude the monotonicity of the apsidal angle with respect to each of the two parameters $\alpha$ and $e$ in the following theorem.
\begin{thm}\label{thm:two-monotonicities}
  For the Kepler-type problem with the weak force potential, the apsidal angle $\theta(\alpha,e)$
  for $\alpha\in[0,2)$ and $e\in(0,1)$ has the following properties.
  \begin{enumerate}[label=(\roman*)]
    \item
    For fixed $\alpha$, $\theta$ is strictly decreasing in $e$ for $0\leq\alpha<1$, constant for $\alpha=1$, and strictly increasing in $e$ for $1<\alpha<2$.
    That is, $\theta$ is a strictly monotone function of $e$ except when $\alpha=1$, with
    \begin{equation}
      \frac{\partial\theta(\alpha,e)}{\partial e}
      \begin{cases}
        <0, & \text{if }\alpha\in[0,1),\\
        =0, & \text{if }\alpha=1,\\
        >0, & \text{if }\alpha\in(1,2).
      \end{cases}
      \label{eq_e-monotonicity}
    \end{equation}

    \item For fixed $e$, $\theta$ is a strictly monotone increasing function of $\alpha$ and
    \[
      \frac{\partial\theta(\alpha,e)}{\partial\alpha}>0,
      \qquad \alpha\in[0,2).
    \]
  \end{enumerate}
\end{thm}

Next, we mainly focus on the linear stability of these Lagrangian orbits. It turns out that for each fixed potential exponent $\alpha$, their linear
stability depends only on two parameters: the mass parameter $\beta$ and
the orbital eccentricity $e$ of the associated Kepler-type orbit, as shown in Section~\ref{sec:MS red}. The orbital eccentricity
$e\in[0,1)$ is defined in Section~\ref{sec:alpha-kepler-apsidal-angle}, and the mass parameter $\beta$ is given by
$$\beta=\frac{27(m_1m_2+m_1m_3+m_2m_3)}{(m_1+m_2+m_3)^2}\in[0,9].$$

There are many results in the Newtonian planar three-body problem. Danby~\cite{Danby1964}
and Roberts~\cite{Roberts2002} studied how the linear stability of
elliptic Lagrangian solutions depends on the masses and the orbital
eccentricity. A useful reduction for studying this dependence was
given by Meyer and Schmidt~\cite{MeyerSchmidt2005}. In their symplectic
coordinates, the variational equations split into three subsystems,
one of which determines all the nontrivial characteristic multipliers.
This subsystem is also referred to as the essential part.
Based on the reduction, Hu and Sun~\cite{hu2010morse} used Maslov-type index theory to derive stability criteria in terms of the Morse indices of the iterates.
Hu, Long, and Sun~\cite{hu2014linear} subsequently studied the
stability of these solutions throughout the $(\beta,e)$-plane. They
showed that the essential part of the monodromy matrix is
$1$-nondegenerate for every $(\beta,e)\in(0,9]\times[0,1)$.
Recently, Wang and Zhou~\cite{wangZhouBoundaries2026} used a periodic matrix Riccati decomposition to obtain explicit curves separating the HH and CS regions.
Hu and Wu~\cite{huWuDiagram2026} classified the characteristic multipliers of the essential part throughout the stability diagram and determined the normal forms on its interior boundaries.

\begin{figure}[htbp]
    \centering
    \includegraphics[width=\textwidth]{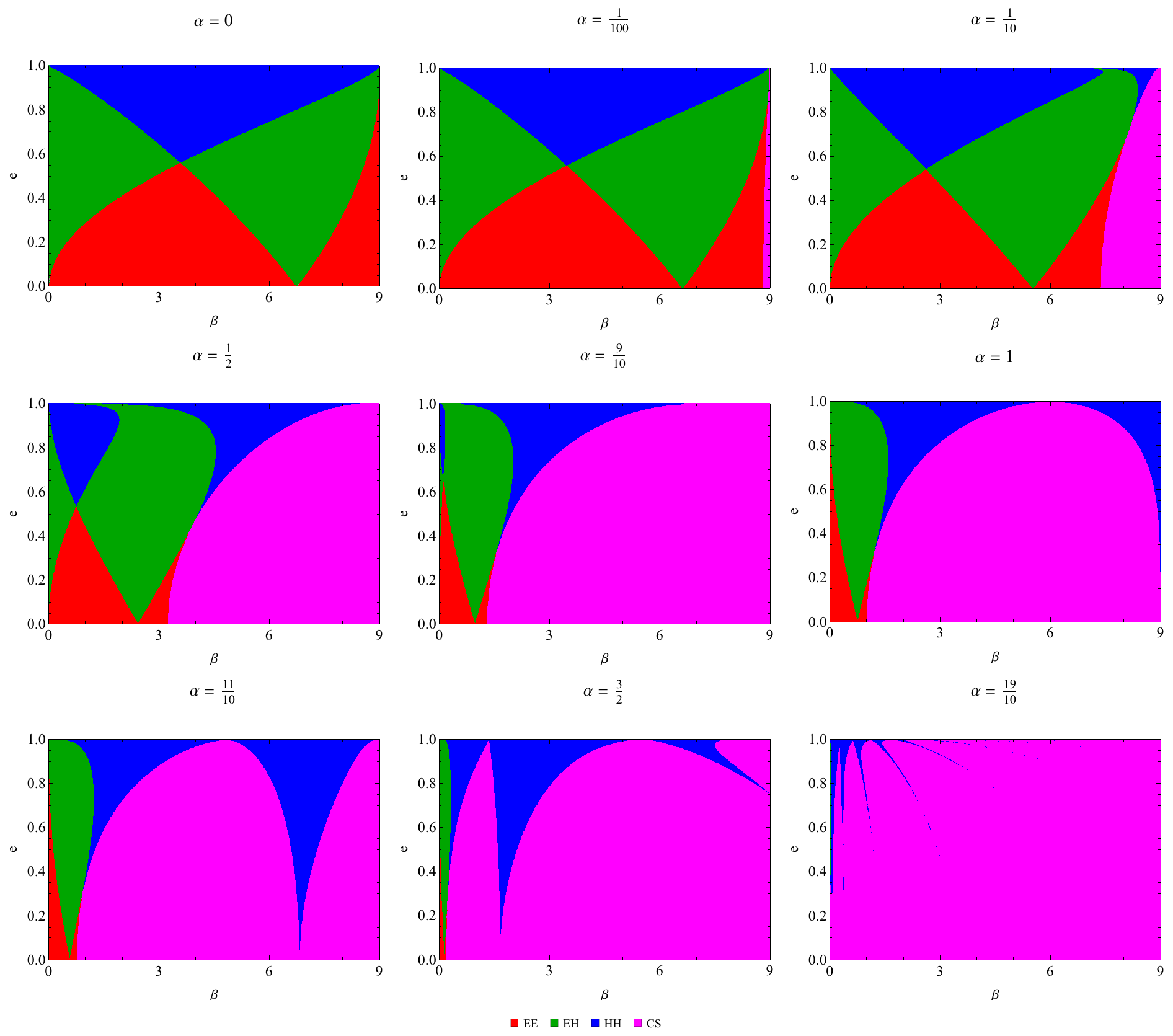}
    \caption{Stability bifurcation diagrams for Lagrangian orbits in
$(\beta,e)\in[0,9]\times[0,1)$ for
$\alpha=0$ (logarithmic), $0.01$, $0.1$, $0.5$, $0.9$,
$1$ (Newtonian), $1.1$, $1.5$, and $1.9$.
Compared with Fig.~6 of \cite{martinezAnalysisStabilityFamily2006},
we include the case $\alpha=0$, plot $\beta$ in place of
$\beta_t=\beta(\alpha+2)^2/9$ on the horizontal axis, and use the orbital eccentricity on the vertical axis.}
    \label{fig:bifurcation diagrams}
\end{figure}

For homogeneous potentials \eqref{eq1} with $0<\alpha<2$,
there are a few results as far as we know.
Mart\'inez, Sam\`a, and Sim\'o \cite{Mart2005,martinezAnalysisStabilityFamily2006,Mart2006} studied both collinear and triangular homographic solutions. They
analyzed bifurcations near the circular and collision limits and
computed the stability diagrams numerically for intermediate
eccentricities. We repeat the diagrams and include the logarithmic potential in Figure \ref{fig:bifurcation diagrams}. 
Barutello, Jadanza, and Portaluri~\cite{barutelloMorseIndexLinear2016} obtained index criteria for circular orbits, i.e., $e=0$. They determined regions of linear stability using the Morse indices of the circular orbit and its iterates.
However, there is no global and rigorously analytical description of the boundaries between different stability regions in the full parameter domain $(\beta,e) \in [0,9] \times [0,1)$ for $\alpha \neq 1$.

In this work, we extend the analytic method of Hu, Long, and Sun~\cite{hu2014linear} to study the linear stability of Lagrangian solutions under the weak-force potential $U_\alpha$ for the full range of eccentricities $0 \leq e<1$. 
As shown in Figure~\ref{fig:bifurcation diagrams}, for $0\leq\alpha<1$ there is an additional curve that separates the regions EE and EH near the origin. We provide a full analytic study of this curve: a $1$-degeneracy curve emanates from $(\beta,e)=(0,0)$ and lies in the region $\beta>0$ for every $e\in(0,1)$.
This feature leads to more complicated stability transitions than those observed in the Newtonian problem.

In contrast to the classical Newtonian case, non-circular bounded Kepler-type orbits need not be periodic for $\alpha\ne1$, as follows from Theorem~\ref{thm:two-monotonicities}.
Let $T$ denote the radial period and $\Theta$ the angle swept out by $z(t)$ over one radial period. Then $z(t+T)=R(\Theta)z(t)$. Thus, the orbit closes after finitely many radial periods if and only if $\Theta/(2\pi)$ is rational. When this ratio is irrational, the
orbit has no period over which to define the usual monodromy matrix.
Therefore, we adopt the following definitions of stability for these relative periodic orbits.   

Following Meyer and Schmidt~\cite{MeyerSchmidt2005}, the four-dimensional symplectic invariant subspace $E_3$ represents the essential perturbations
of the orbit $x(t)$. Let $\Phi_{\mathrm{ess}}(t)$ denote the fundamental
solution matrix of the variational equation on $E_3$, normalized by
$\Phi_{\mathrm{ess}}(0)=I_4$.
We call a Lagrangian orbit $x(t)$ \emph{linearly stable} if
\[
    \sup_{t\geq 0}\|\Phi_{\mathrm{ess}}(t)\|<\infty,
\]
and \emph{spectrally stable} if all Lyapunov exponents on $E_3$
vanish; that is, if
\[
    \limsup_{t\to+\infty}\frac{1}{t}
    \log\frac{\|\Phi_{\mathrm{ess}}(t)v\|}{\|v\|}=0
    \qquad\text{for every }v\in E_3\setminus\{0\}.
\]
In the rotating and pulsating coordinates described in
Section~\ref{sec:MS red}, the essential variational equation is
periodic in the true anomaly $\theta$, with period $\Theta_\alpha(e)$.
Let $\gamma^\alpha_{\beta,e}(\theta)$ be its fundamental solution
normalized at the identity, and let
$\gamma^\alpha_{\beta,e}\bigl(\Theta_\alpha(e)\bigr)$
be its monodromy matrix. In Section~\ref{sec:MS red}, we show that the change from inertial to rotating and pulsating coordinates preserves both spectral and linear stability. Thus, $\Phi_{\mathrm{ess}}(t)$ and
$\gamma^\alpha_{\beta,e}(\theta)$ yield equivalent stability criteria
for $x(t)$. In particular, $x(t)$ is spectrally stable if and only if
all eigenvalues of $\gamma^\alpha_{\beta,e}(\Theta_\alpha(e))$ lie on
the unit circle, and it is linearly stable if and only if, in addition,
all these eigenvalues are semisimple.

In summary, we rigorously prove the stability results as follows.
In the circular case $e=0$, we find that the point dividing the stability region is $\beta_{\alpha}=9\frac{(\a-2)^2}{(\a+2)^2}$. The circular orbit is linearly stable if and only if $0<\b<\b_{\a}$. It is spectrally but not linearly stable at $\beta=0$ and $\beta=\beta_{\a}$, and is linearly unstable for $\beta_{\alpha}<\beta\leq 9$. At $\beta=\frac{3}{4}\beta_{\a}$, one conjugate pair of multipliers meets at $-1$. At $\beta=\beta_{\a}$, the two conjugate pairs collide at $e^{\pm \sqrt{-1}\sqrt{2}\pi}$. For $0<\alpha<2$ and $\beta_{\alpha}<\beta<9$, all four multipliers lie off the unit circle. 
At $\beta=9$, the Floquet multipliers form two real
pairs for certain values of $\alpha$ and two complex conjugate pairs
otherwise.
See Section~\ref{sec:e=0} for details.
A related result on the stability of circular solutions was obtained
in Section~6 of \cite{barutelloMorseIndexLinear2016}. There, the authors compute the fundamental solution of the system \eqref{redeq3} for  $e=0$, together with its Maslov-type index. The distinction from our work is that \cite{barutelloMorseIndexLinear2016} treats the $e=0$ orbits as periodic orbits, for which the rotation angle is $2\pi$-periodic, whereas in our work the rotation angle is taken as the limit $\Theta_{\a}(0)=\frac{2\pi}{\sqrt{2-\a}} = \lim_{e \to 0} \Theta_{\a}(e)$.

When $\beta=0$, the essential part of the linearized system coincides
with the linearized Kepler-type system. Based on the monotonicity of the apsidal angle in $e$, we compute the normal form of its monodromy matrix under the weak force potential and show that it is always $1$-degenerate in Section~\ref{sec:kepler}. 

In the Newtonian case ($\alpha=1$), Hu, Long, and
Sun~\cite{hu2014linear} proved that the essential monodromy matrix
is $1$-nondegenerate throughout $(0,9]\times[0,1)$. For
$0\leq\alpha<1$, however, we show that a $1$-degeneracy curve
emanates from $(\beta,e)=(0,0)$ and enters the interior of the
parameter rectangle. For each fixed $e\in(0,1)$, the $1$-index
drops from $1$ to $0$ as $\beta$ increases across this curve.
The following theorem gives the index values in both ranges
$0\leq\alpha<1$ and $1\leq\alpha<2$. Its proof combines the index
computation at $\beta=0$ with the monotonicity of the index
in $\beta$ established in Section~\ref{sec:index and deg}.
\begin{thm}\label{thm:index 1}
    Let $\alpha\in[0,2)$, and consider the planar three-body problem with
the weak force potential $U_{\alpha}$ and masses $m_1,m_2,m_3$. For the Lagrangian solution $q=(q_1(t),q_2(t),q_3(t))$ with eccentricity $e$ and mass parameter $\beta$, the essential part $\gamma_{\b,e}^{\alpha}(\Theta_{\a}(e))\in \Sp(4)$ is degenerate for $(\b,e)\in\{0\}\times [0,1)$, and the Maslov-type index satisfies 
\begin{enumerate}
    \item[(i)] If $\alpha\in[0,1)$, then $i_1(\gamma_{\beta,0}^{\alpha})=0$ for all
$\beta\in[0,9]$. For each fixed $e\in(0,1)$, the index
$i_1(\gamma_{\beta,e}^{\alpha})$ is nonincreasing in $\beta$, decreasing
from $1$ to $0$ as $\beta$ increases from $0$ to $9$. This shows that there is a $1$-degeneracy curve
emanates from $(\beta,e)=(0,0)$ and enters the interior of the
parameter rectangle.
    \item[(ii)] If $\a\in[1,2)$, $i_{1}(\gamma_{\b,e}^{\alpha})=0$ for all $(\b,e)\in[0,9]\times[0,1)$. 
    \end{enumerate}
\end{thm}

Consider the second-order differential operator $A_{\a}(\b,e)$ (see \eqref{eq:operator_A}) associated with
the essential part of the variational equation. In the equal-mass case ($\beta=9$), we prove that $A_{\alpha}(9,e)$ is positive semi-definite when $\alpha=0$ and strictly positive definite when $\alpha>0$. Using this positivity property, we prove in Section~\ref{sec:index and deg} that, for each fixed $\alpha\in[0,2)$ and $e\in[0,1)$, the Morse index of $A_{\a}(\b,e)$ is  non-increasing in $\beta$. We then obtain the following result.
\begin{thm} \label{thm:index omega}
For each fixed $\alpha\in[0,2)$, the following statements hold for every
$\omega\in\mathbb{U}\setminus\{1\}$ and every $e\in[0,1)$.
\begin{enumerate}
    \item[(i)] The $\omega$-index $i_{\omega}(\beta,e)$ is non-increasing in $\beta\in[0,9]$, and it decreases from $2$ to $0$. 
    \item[(ii)] There exist precisely two curves, counted with multiplicity, in the $(\beta,e)$ rectangle
$[0,9]\times[0,1)$, on which the Maslov-type index
$i_\omega(\gamma_{\beta,e}^{\alpha})$ decreases strictly. These two curves are
given by $\beta=\beta_1(e,\omega)$ and $\beta=\beta_2(e,\omega)$ for
$0\leq e<1$ respectively, where both $\beta_1(e,\omega)$ and
$\beta_2(e,\omega)$ are real analytic functions in $e\in[0,1)$.
    \end{enumerate}
\end{thm}

To characterize analytically the boundary curves in Figure \ref{fig:bifurcation diagrams}, we also introduce several degeneracy curves like in \cite{hu2014linear}. The $1$-degeneracy curves, however, differ from those in
\cite{hu2014linear} when $\alpha\neq1$. For every $e\in(0,1)$,
we have $\beta_2(e,1)>0$ when $0\leq \alpha<1$. For $1<\alpha<2$, as in the Newtonian case ($\alpha=1$), no
$1$-degeneracy curve enters the interior from the origin.
We define
these curves as follows:
\begin{equation*}
    \Gamma_s=\{(\b_{s,-1}(e),e)\mid  e\in[0,1) \}\quad \text{and} \quad \Gamma_m=\{(\b_{m,-1}(e),e)\mid  e\in[0,1) \},
\end{equation*}
where 
\begin{equation*}
	\b_{s,-1}(e)=\min\{\beta_1(e,-1),\beta_2(e,-1)\}\quad \text{and} \quad\b_{m,-1}(e)=\max\{\beta_1(e,-1),\beta_2(e,-1)\}.
\end{equation*}
And $\Gamma_k=\{(\beta_{k}(e),e)\mid  e\in[0,1) \}$, where 
\begin{equation}\label{bk}
	\b_k(e)=\sup\{\b\in[0,9] | \sigma(\gamma_{\b,e}^{\alpha}(\Theta_{\alpha}(e)))\cap \mathbb{U}\neq \emptyset\}.
\end{equation}
The rest of this paper examines the limits of the $-1$-degeneracy and
$1$-degeneracy curves as $e\to1$, the changes in the normal form of
the matrix $\gamma_{\b,e}^{\alpha}(\Theta_{\a}(e))$ as the parameters cross the various degeneracy curves, and the normal forms on these curves.

The limit $e\to1$ requires special care since the operator
$A_{\a}(\beta,1)$ is singular and has a different domain from that of
$A_{\a}(\beta,e)$ for $e<1$. In the Newtonian case ($\alpha=1$),
the authors of \cite{hu2014linear} analyze this limit through the associated
sesquilinear forms and prove that for each fixed $0<\b\leq 9$ the matrix $\gamma_{\b,e}^{1}(2\pi)$ is hyperbolic
for $e$ sufficiently close to $1$. For $\alpha\in(0,2)$,
the authors of \cite{martinezAnalysisStabilityFamily2006} use a blow-up technique to study the same
limit and establish the hyperbolicity of $\gamma_{\b,e}^{\alpha}(\Theta_{\a}(e))$ for $e$ sufficiently
close to $1$ under a suitable nondegeneracy condition (Also see Appendix \ref{Appendix_B} for details).
Building on these results, we obtain the following conclusions
on the limiting behavior of the degeneracy curves as $e\to1$. 
Combining the hyperbolicity of $\gamma_{\b,e}^{\alpha}(\Theta_{\a}(e))$ for $e$
sufficiently close to $1$ with an analysis of the corresponding
Maslov-type indices, we conclude the following result.
\begin{thm}\label{thm: 1 and -1}
	The three curves $\Gamma_s$, $\Gamma_m$, and $\Gamma_k$ satisfy
	\begin{enumerate}
	\item[(i)] When $\alpha\in(0,1)$, 
    \begin{equation*}  \displaystyle\lim_{e\to1}\beta_1(e,1)=\lim_{e\to1}\b_{s,-1}(e)=0 \quad \text{and} \quad \displaystyle\lim_{e\to1}\beta_2(e,1)=\lim_{e\to1}\b_{m,-1}(e)=\lim_{e\to1}\b_{k}(e).
    \end{equation*}	
	\item[(ii)] When $\alpha\in[1,2)$,
	\begin{equation*}
		\lim_{e\to1}\beta_1(e,1)=\lim_{e\to1}\b_{s,-1}(e)=\lim_{e\to1}\b_{m,-1}(e)=\lim_{e\to1}\b_{k}(e)=0.
	\end{equation*}
     \end{enumerate}  
\end{thm}

For the symplectic normal form, there are more classifications involved. For $0\leq\alpha<1$, the additional
$1$-degeneracy curve divides the parameter domain into further
regions, as illustrated in Figure~\ref{fig:bifurcation diagrams}. 
Theorems~\ref{thm:normal form 01inter} and~\ref{thm:normal formal 01curve} classify the normal forms in these regions and on
the degeneracy curves.
Figure~\ref{fig:bifurcation diagrams} also shows that the bifurcation diagrams for $1<\alpha<2$
have a structure similar to that of the Newtonian case ($\alpha=1$).
Since the relevant index values agree, the same analysis applies
throughout $1\leq\alpha<2$.
Theorems~\ref{thm:normal form 12inter}
and~\ref{thm:normal form 12curve} give the classification in this
range. The tables in Section~\ref{sec:normal form} summarize the
results of all four theorems.

The paper is organized as follows. 
In Section~\ref{sec:alpha-kepler-apsidal-angle}, we establish the monotonicity of the apsidal angle in $\alpha\in[0,2)$, thereby completing the proof of Theorem~\ref{thm:two-monotonicities}.
In Section~\ref{sec:MS red}, we use the Meyer--Schmidt transformation to derive the essential part of the variational system along a homographic solution under the weak force potential $U_{\a}$ and compute this system explicitly for the Lagrangian solution.
In Section~\ref{sec:boundary}, we compute the Maslov-type indices and the normal forms of the monodromy matrices along the three boundary segments of the
parameter domain $(\beta,e)\in[0,9]\times[0,1)$. 
In Section~\ref{sec:index and deg}, we prove that the Morse index of $A_\alpha(\beta,e)$ is non-increasing in $\beta$ due to the non-negativity of
$A_\alpha(9,e)$ in the equal-mass case and show that the degeneracy curves are real analytic.
Together, the results of Sections~\ref{sec:boundary} and~\ref{sec:index and deg} yield Theorems~\ref{thm:index 1} and~\ref{thm:index omega}.
In Section~\ref{sec:limiting case}, we determine the limiting behavior of the degeneracy curves as $e\to 1$ to prove Theorem~\ref{thm: 1 and -1}. 
In Section~\ref{sec:normal form}, we provide the normal forms in the regions between the degeneracy curves and on the curves themselves. 
The paper concludes with two appendices. Appendix~\ref{Appendix_A} recalls the
definition of the Maslov-type index and its relation to the Morse
index. Appendix~\ref{Appendix_B} proves that, for each fixed $0<\alpha<2$ and each sufficiently small fixed $\epsilon>0$, there are only finitely many
degenerate parameter values $\beta\in(0,9)$ in the sense of
\cite{martinezAnalysisStabilityFamily2006}, a fact used in the proof of Theorem~\ref{thm: 1 and -1}.

    \section{The Kepler-type problem with the Weak Force Potential }\label{sec:alpha-kepler-apsidal-angle}

This section studies the apsidal angle of the Kepler-type problem with the weak force potential.  The orbit is parameterized by the ratio of its two turning radii, or equivalently by its orbital eccentricity. We will prove that when the eccentricity is fixed, the apsidal angle is strictly increasing with respect to the exponent $\alpha$.

\subsection{The apsidal angle quadrature}

We consider the Kepler-type problem with the weak force potential
\begin{equation}
  \tilde{U}_\alpha(q)=F_\alpha(\lVert q\rVert),
  \qquad
  F_\alpha(r)=
  \begin{cases}
    \dfrac{\lambda}{\alpha r^\alpha}, & \alpha\in(0,2),\\[1ex]
    -\lambda\log r, & \alpha=0,
  \end{cases}
  \label{eq_power_law_potential}
\end{equation}
where $q=(q_1,q_2)\in\R^2\setminus\{0\}$ is the position vector and $\lambda>0$ is a constant.
For $\alpha\neq0$, subtracting the constant $\lambda/\alpha$ from $F_\alpha$ produces
a family of potentials that extends continuously to $F_0(r)$ since $\lim_{\alpha\to0}\frac{\lambda}{\alpha}(r^{-\alpha}-1)=-\lambda\log r$; this renormalization does not change the equation of motion.  In every case, the equation of motion is
\begin{equation}
  \ddot q=\nabla \tilde{U}_\alpha(q)=-\frac{\lambda}{\lVert q\rVert^{\alpha+2}}q.
  \label{eq_force-law-equ}
\end{equation}

\begin{figure}[htbp]
  \centering
  \IfFileExists{img_alpha_Kepler/power_law_orbits.pdf}{%
    \includegraphics[width=\textwidth]{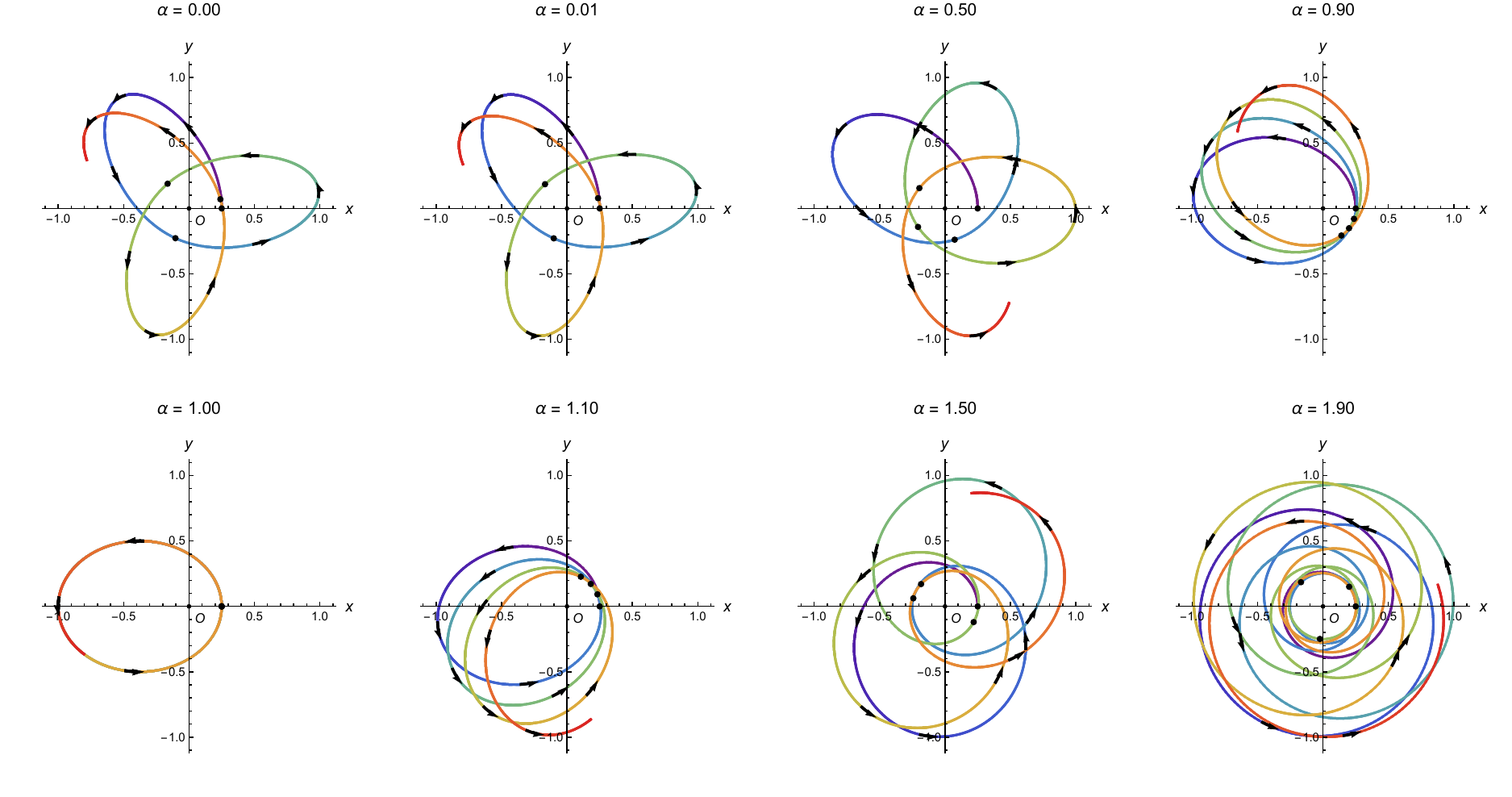}%
  }{%
    \fbox{\parbox[c][0.28\textheight][c]{0.94\textwidth}{\centering
      \texttt{img_alpha_Kepler/power\_law\_orbits.pdf}}}%
  }
  \caption{The orbits of the power-law problem for the exponent $\alpha=$ $0$, $0.01$, $0.5$, $0.9$, $1$, $1.1$, $1.5$, and $1.9$, with $\lambda=1$, $r_{\max}=1$, $r_{\min}=1/4$, i.e., $e=3/5$.  The displayed arcs cover approximately $3.7$ radial periods and black points mark the pericentres.}
  \label{Fig_power-law-orbits}
\end{figure}

This problem is a generalization of the Kepler problem.
When $\alpha=1$, we recover the classical Kepler problem, which describes the motion of a particle under an inverse-square law force.
Figure \ref{Fig_power-law-orbits} illustrates representative orbits for several exponents $\alpha$ at fixed orbital eccentricity, which is given later.

It is well known that the system is integrable with two first integrals: the angular momentum and the energy.
Write $q=r(\cos\theta,\sin\theta)$ in polar coordinates and choose the orientation so that the scalar angular momentum satisfies
\begin{equation}
  \varpi=q_1\dot q_2-q_2\dot q_1=r^2\dot\theta>0.
  \label{eq_angular-momentum}
\end{equation}
The conserved energy is
\[
  h=\frac12\lVert\dot q\rVert^2-\tilde{U}_\alpha(q)
   =\frac12\dot r^2+V_{\alpha,\varpi}(r),
  \qquad
  V_{\alpha,\varpi}(r)=\frac{\varpi^2}{2r^2}-F_\alpha(r),
\]
where $V_{\alpha,\varpi}(r)$ is called the reduced (amended) or effective potential.

For every $0\leq\alpha<2$, the effective potential $V_{\alpha,\varpi}$ has a unique critical point
 $r_{\mathrm{crit}}=\left(\varpi^2/\lambda\right)^{1/(2-\alpha)}$,
which is a strict minimum because $V_{\alpha,\varpi}''(r_{\mathrm{crit}})=(2-\alpha)\lambda r_{\mathrm{crit}}^{-\alpha-2}>0$.
For the energy $h=V_{\alpha,\varpi}(r_{\text{crit}})$, the orbit is circular.
Moreover,
$V_{\alpha,\varpi}(r)\to+\infty$ as $r\to0^+$.  If $0<\alpha<2$, then
$V_{\alpha,\varpi}(r)\to0^-$ as $r\to+\infty$, and every energy
$V_{\alpha,\varpi}(r_{\mathrm{crit}})<h<0$ determines two simple positive turning radii.  If
$\alpha=0$, then $V_{\alpha,\varpi}(r)\to+\infty$ as $r\to+\infty$, and every
$h>V_{\alpha,\varpi}(r_{\mathrm{crit}})$ determines two simple turning radii.
Let $0<r_{\min}<r_{\max}$ denote these radii, which were named by Newton pericentre (inferior apse) and apocentre (superior apse), respectively, or briefly, apses.
The radial coordinate oscillates between two turning radii while the polar angle advances.
The radial period is the time taken for the radial coordinate to oscillate from $r_{\min}$ to $r_{\max}$ and back to $r_{\min}$ again.
The angle between these two successive apses defines the apsidal angle, and twice this quantity is the polar advance from one pericentre to the next.
Let $\theta$ be the apsidal angle, which is given by the integral
\begin{equation}
  \theta(\alpha,h,\varpi)=\int_{r_{\min}}^{r_{\max}}
    \frac{\varpi}{r^2\sqrt{2h-2V_{\alpha,\varpi}}}\dd r.
  \label{eq_aspidal_angle_original}
\end{equation}

We will see that the apsidal angle actually depends only on $\alpha$ and $r_{\max}/r_{\min}$ (or the orbital eccentricity $e$ defined later).
For an admissible choice of energy $h$ and angular momentum $\varpi$ for which the
orbit is bounded, the orbit is normally a precessing rosette for a general exponent, as shown in Figure~\ref{Fig_power-law-orbits}.
Furthermore, $2\theta$ is the polar advance from one pericentre to the next, and the
apsidal precession per radial period is $2\theta-2\pi$.
The following table records the radial period $T_r^\alpha$, the apsidal angle $\theta(\alpha,e)$ and precession for various values of $\alpha$, a fixed orbital eccentricity $e=3/5$ and other parameters consistent with Figure \ref{Fig_power-law-orbits}.

\begin{table}[htbp]
  \centering
  \small
  \begin{tabular}{ccccc}
    \toprule
    $\alpha$ & $T_r^\alpha$ & $\theta(\alpha,e)$ & $2\theta(\alpha,e)$ & $2\theta(\alpha,e)-2\pi$\\
    \midrule
    $0$    & $2.869832134$ & $2.141945026$ & $4.283890053$ & $-1.999295254$\\
    $0.01$ & $2.869849941$ & $2.147679888$ & $4.295359776$ & $-1.987825531$\\
    $0.5$  & $2.911782804$ & $2.506446419$ & $5.012892838$ & $-1.270292469$\\
    $0.9$  & $3.045670512$ & $2.97933157$  & $5.95866314$  & $-0.3245221675$\\
    $1.0$  & $3.104558833$ & $3.141592654$ & $6.283185307$ & $0$\\
    $1.1$  & $3.179250707$ & $3.330564486$ & $6.661128971$ & $0.3779436641$\\
    $1.5$  & $3.783971536$ & $4.587242734$ & $9.174485469$ & $2.891300162$\\
    $1.9$  & $7.454547551$ & $10.5790946$  & $21.15818919$ & $14.87500389$\\
    \bottomrule
  \end{tabular}
  \caption{Numerical orbit data for different values of $\alpha$.}
\end{table}

\begin{figure}[htbp]
    \centering
    \begin{minipage}[c]{0.38\textwidth}
        \centering
        \begin{subfigure}{\linewidth}
            \includegraphics[width=\linewidth]{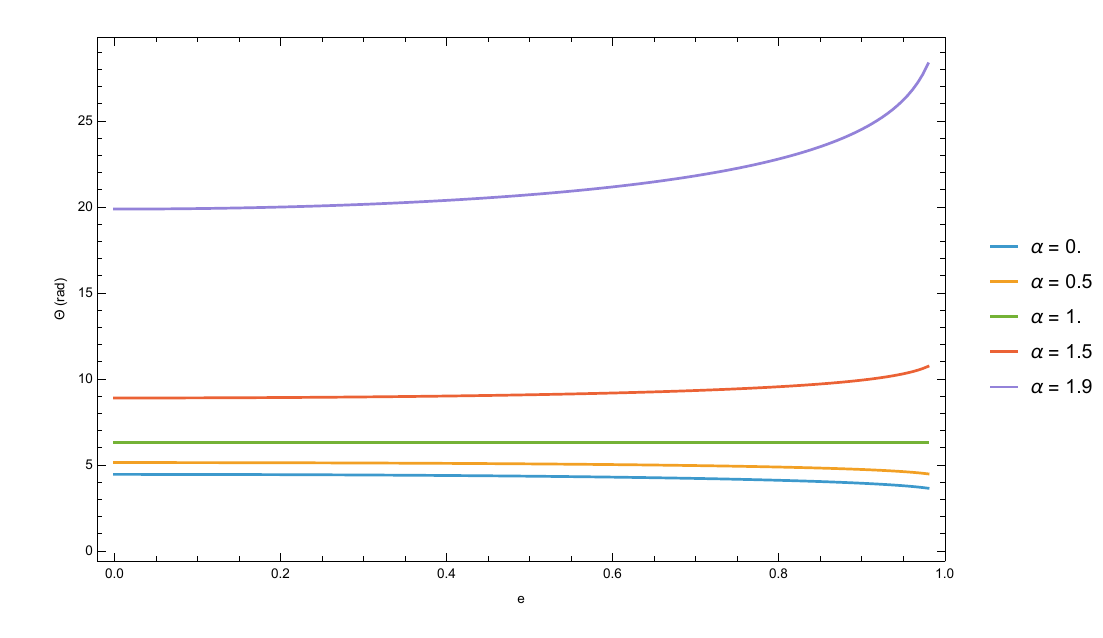}
            \caption{Polar advance $\Theta_\alpha(e)$ versus $e$ for fixed $\alpha$.}
            \label{fig:left_top}
        \end{subfigure}
        
        \begin{subfigure}{\linewidth}
            \includegraphics[width=\linewidth]{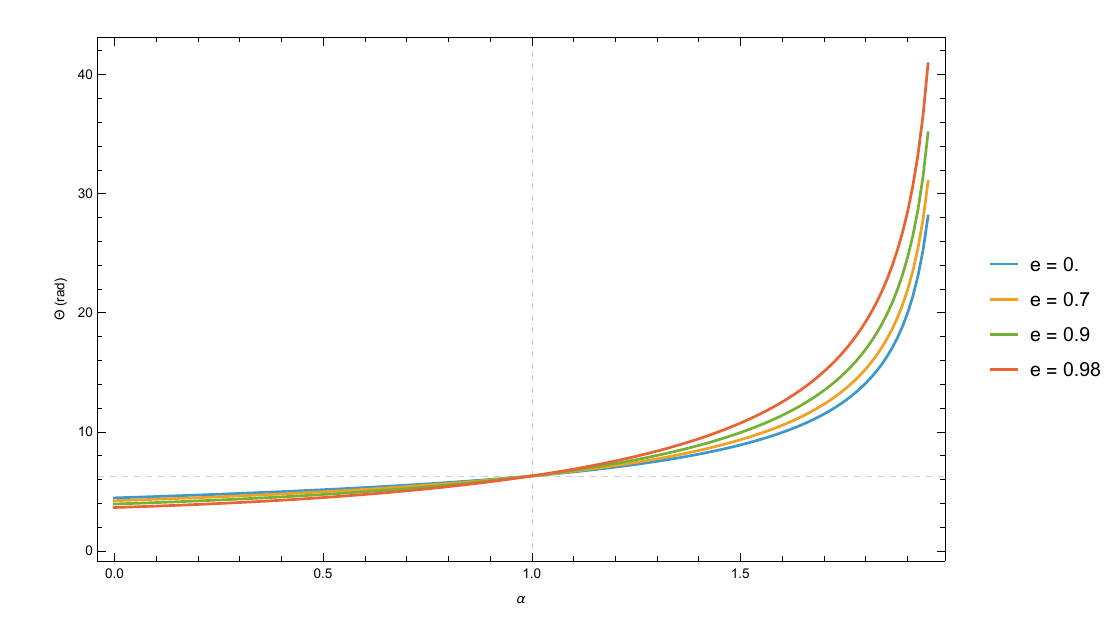}
            \caption{Polar advance $\Theta_\alpha(e)$ versus $\alpha$ for fixed $e$.}
            \label{fig:left_bottom}
        \end{subfigure}
    \end{minipage}\hfill
    \begin{minipage}[c]{0.58\textwidth}
        \centering
        \begin{subfigure}{\linewidth}
            \includegraphics[width=\linewidth]{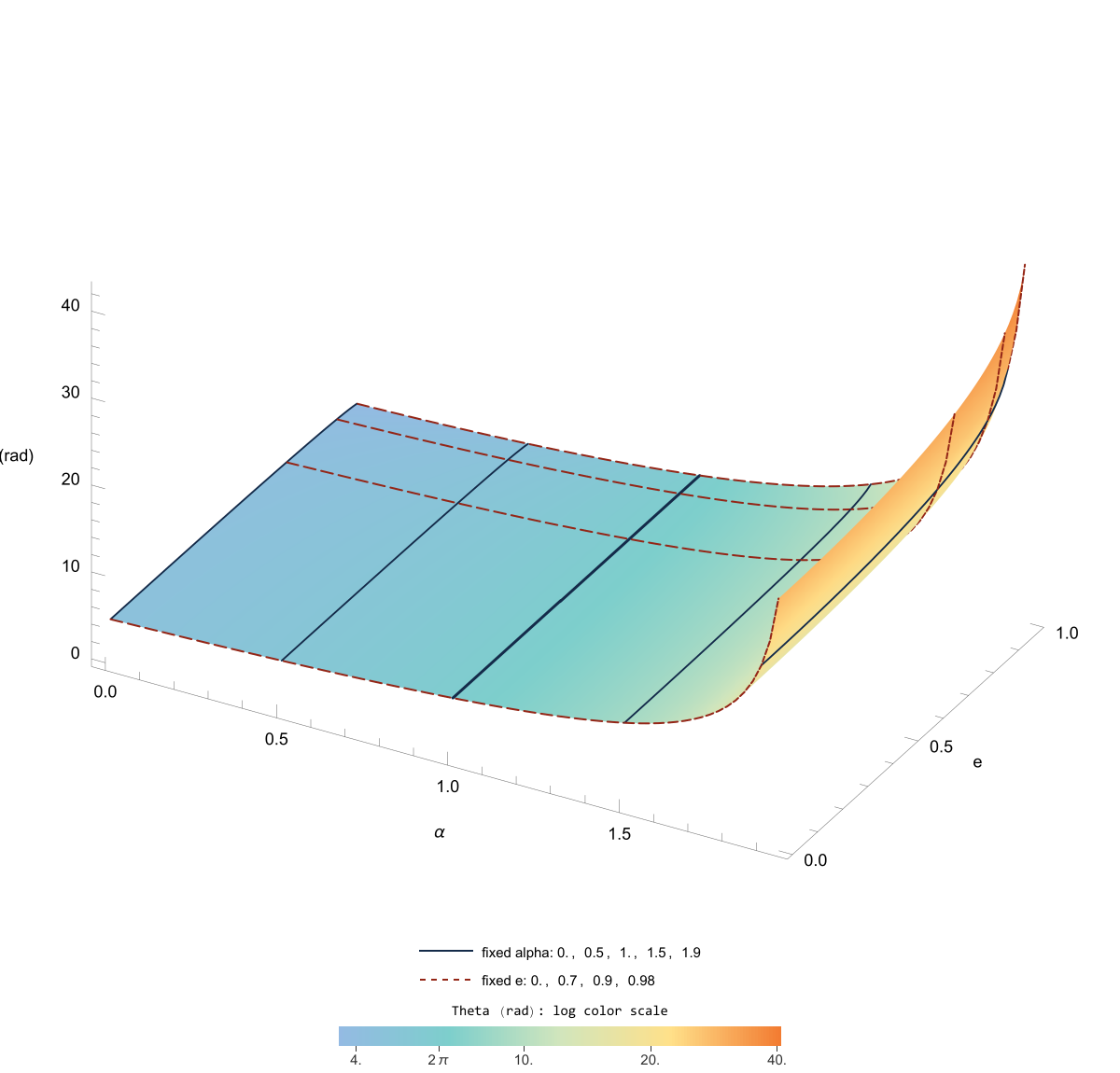}
            \label{fig:right}
        \end{subfigure}
    \end{minipage}
    \caption{The polar advance $\Theta_\alpha(e)=2\theta(\alpha,e)$ as a function of $\alpha$ and $e$.}
    \label{fig:overall}
\end{figure}

In the following figure, we plot the polar advance $\Theta_\alpha(e)=2\theta(\alpha,e)$ over one radial period as a function of $\alpha \in [0,2)$ and $e \in [0,1)$.
Figures~\ref{fig:left_top} and~\ref{fig:left_bottom} illustrate the monotonicity of the apsidal angle with respect to $\alpha$ and $e$ stated in Theorem~\ref{thm:two-monotonicities}.

For a non-circular bounded orbit, define the orbital eccentricity by
\begin{equation}
  e=\frac{r_{\max}-r_{\min}}{r_{\max}+r_{\min}},\qquad 0<e<1.
  \label{eq_eccentricity}
\end{equation}
For a general exponent, $e$ should be regarded as a turning-point parameter rather than as a conic eccentricity.
The limit as $e\to0$ corresponds to the circular orbit. As $e\to1$, $r_{\min}/r_{\max}\to0$, which corresponds to the radial-collision limit when $r_{\max}$ is fixed.
For convenience, let
\begin{equation}
  k=\frac{r_{\max}}{r_{\min}}=\frac{1+e}{1-e}>1.
  \label{eq_k-e}
\end{equation}
Thus $e$ and $k$ are one-to-one, and fixing $e$ is equivalent to fixing $k$.

\begin{rem}\label{remark:eccentricity}
In \cite{martinezAnalysisStabilityFamily2006}, Martínez, Samà, and Simó used a generalized eccentricity defined from the energy and angular momentum for $0<\alpha<2$.
In their normalization, $e=\sqrt{1+\frac{2\alpha}{2-\alpha}E_K\omega^{2\alpha/(2-\alpha)}}$.
With the coefficient $\lambda$ retained, the corresponding eccentricity is $e^2=1+\frac{2\alpha}{2-\alpha}h\varpi^{2\alpha/(2-\alpha)}\lambda^{-2/(2-\alpha)}$.
It can be seen to measure the normalized energy distance from the circular orbit. The turning eccentricity can be seen to measure the relative radial deformation away from circular motion. In the Kepler problem, these two notions coincide with the ordinary conic eccentricity.  For each fixed $\alpha\in(0,2)$, both eccentricities parameterize the scale-free family of bounded orbits, but the change of parameter depends on $\alpha$. The two eccentricities generally differ but are in one-to-one correspondence.
\end{rem}

\subsection{Fixed-endpoint representation of the apsidal angle integral}

We will write \eqref{eq_aspidal_angle_original} as a fixed-endpoint representation.
Fix $e\in(0,1)$, equivalently $k>1$, and introduce the dimensionless reciprocal radius $u=r_{\max}/r$.  Then $u=1$ at apocentre ($r=r_{\max}$) and $u=k$ at pericentre ($r=r_{\min}$). Set $R=r_{\max}$. Then the turning conditions can be expressed by the two equations:
\[
  \begin{cases}
    2h+2F_\alpha(R)-\dfrac{\varpi^2}{R^2}=0,\\[1ex]
    2h+2F_\alpha(R/k)-\dfrac{\varpi^2k^2}{R^2}=0.
  \end{cases}
\]
Solving for $h$ and $\varpi$ from these two equations results in
\begin{equation}
  \varpi^2=
  \begin{cases}
    \dfrac{2\lambda R^{2-\alpha}}{\alpha}\dfrac{k^\alpha-1}{k^2-1}, & \alpha\in(0,2),\\[2ex]
    \dfrac{2\lambda R^2\log k}{k^2-1}, & \alpha=0,
  \end{cases} \qquad h=
  \begin{cases}
    \dfrac{\lambda}{\alpha R^\alpha}\dfrac{k^\alpha-k^2}{k^2-1}, & \alpha\in(0,2),\\[2ex]
    \lambda\log R+\dfrac{\lambda\log k}{k^2-1}, & \alpha=0.
  \end{cases}
  \label{eq_turning-angular-momentum}
\end{equation}

If $\lambda/\alpha$ in the potential is subtracted for $\alpha\neq0$, then the corresponding energy is $h + \lambda/\alpha$.
Moreover, the singularity at $\alpha=0$ in the first equation is removable.
Indeed, one obtains
\[
  \lim_{\alpha\to 0}\varpi^2
    =\frac{2\lambda R^2\log k}{k^2-1},
  \qquad
  \lim_{\alpha\to 0} \left(h+\frac{\lambda}{\alpha}\right)
    =\lambda\log R+\frac{\lambda\log k}{k^2-1},
\]
in agreement with the logarithmic formulas above.
In either case, the apsidal angle is unchanged.

Direct substitution of \eqref{eq_turning-angular-momentum} into \eqref{eq_aspidal_angle_original} gives that the apsidal angle takes the form
\begin{equation}
  \theta(\alpha,e)=\int_1^k\frac{1}{\sqrt{G_\alpha(u;k)}}\dd u,
  \label{eq_fixed-integral}
\end{equation}
where
\begin{equation}
  G_\alpha(u;k)=(k^2-1)Q_\alpha(u;k)-(u^2-1),
  \qquad
  Q_\alpha(u;k)=
  \begin{cases}
    \dfrac{u^\alpha-1}{k^\alpha-1}, & \alpha\in(0,2),\\[2ex]
    \dfrac{\log u}{\log k}, & \alpha=0.
  \end{cases}
  \label{eq_A-F}
\end{equation}
At $\alpha=0$, the singularity of $Q_\alpha(u;k)$ is removable, with continuous extension $Q_0(u;k)$.
Both $\lambda$ and the radial scale $R$ have disappeared.  Thus the apsidal angle depends only on $\alpha$ and $k$, equivalently on $\alpha$ and $e$.

\subsection{Monotonicity of the apsidal angle with respect to the exponent}

Since $G_\alpha(u;k)$ depends on $\alpha$ only via $Q_\alpha(u;k)$, we consider the derivative of $Q_\alpha(u;k)$ with respect to $\alpha$ first. More generally, we have

\begin{lem}\label{lem:power-quotient}
  Fix $k>1$.  For $p\in\R$ set $Q_p(u;k)=(u^p-1)/(k^p-1)$ when $p\neq0$ and $Q_0(u;k)=(\log u)/(\log k)$.  Then, for every $1<u<k$, the map $p\mapsto Q_p(u;k)$ is smooth and strictly decreasing on $\mathbb{R}$ with
    $\frac{\partial Q_p(u;k)}{\partial p}<0$.
\end{lem}
\begin{proof}
  Set $t=\log u$ and $a=\log k$, so $0<t<a$ for $1<u<k$.  For $x>0$, define
  $I_p(x)=\int_0^x e^{py}\dd y$.
  For $p\neq0$, $I_p(x)=(e^{px}-1)/p$, whereas $I_0(x)=x$.  Hence $Q_p(u;k)=I_p(t)/I_p(a)$
  for every $p\in\R$.  This representation also shows smooth dependence on
  $p$ through $p=0$.

  Let
  \[
    m_p(x)=\frac{\frac{\partial I_p}{\partial p}(x)}{I_p(x)}
    =\frac{\displaystyle\int_0^x y e^{py}\dd y}
           {\displaystyle\int_0^x e^{py}\dd y}.
  \]
  Obviously, $0<m_p(x)<x$ for $x>0$.  Moreover, differentiating $m_p$ in $x$ gives
  \[
    m_p'(x)=\frac{e^{px}}{I_p(x)}\bigl(x-m_p(x)\bigr)>0,
    \qquad \forall x>0.
  \]
Differentiating the logarithm of $Q_p(u;k)$ in $p$ gives
  \[
    \frac{\partial\log Q_p(u;k)}{\partial p}=m_p(t)-m_p(a)<0.
  \]
  Since $Q_p(u;k)>0$, it follows that $\frac{\partial Q_p(u;k)}{\partial p}<0$.
\end{proof}

\begin{cor}[positivity and simple endpoints]\label{cor:positivity}
  For every $\alpha<2$
  \[
    G_\alpha(u;k)>0,\qquad \forall u\in(1,k),
  \]
  while $G_\alpha(1;k)=G_\alpha(k;k)=0$. The two endpoint zeros are simple and the improper integral in \eqref{eq_fixed-integral} is convergent.
\end{cor}
\begin{proof}
  Since $\alpha<2$, Lemma~\ref{lem:power-quotient} gives
  \[
    Q_\alpha(u;k)>Q_2(u;k)=\frac{u^2-1}{k^2-1}
  \]
  on the open interval $(1,k)$. This is exactly $G_\alpha(u;k)>0$ for $u\in(1,k)$.
  The endpoint identities follow immediately from the definition in \eqref{eq_A-F}.

  It remains to prove that the endpoint zeros are simple.
  Define the functions
  \[
    g_-(p)=
    \begin{cases}
      \dfrac{p}{k^p-1}, & p\neq0,\\[1ex]
      \dfrac{1}{\log k}, & p=0,
    \end{cases}
    \qquad
    g_+(p)=
    \begin{cases}
      \dfrac{pk^{p-1}}{k^p-1}, & p\neq0,\\[1ex]
      \dfrac{1}{k\log k}, & p=0.
    \end{cases}
  \]
  Let $a=\log k>0$. Then $g_-(p)=\frac1a\varphi(ap)$ where $\varphi(x):=x/(e^x-1)$ for $x\neq0$ and $\varphi(0)=1$. Directly differentiating $\varphi$ gives
  \[
    \varphi'(x)=\frac{e^x(1-x)-1}{(e^x-1)^2}<0,\qquad \forall x\neq0.
  \]
  Hence, the function $g_-$ is strictly decreasing in $p$ for $a>0$.
  Since $g_+(p)=\frac{1}{ae^a}\varphi(-ap)$, the function $g_+$ is strictly increasing in $p$ for $a>0$.

  At the endpoints $u=1$ and $u=k$, for every $\alpha<2$, with the quotients understood by continuity at $\alpha=0$, we have
  \begin{equation}
  \begin{aligned}
    \frac{\partial G_\alpha(1;k)}{\partial u}
      &= (k^2-1)\frac{\alpha}{k^\alpha-1}-2
       = (k^2-1)\bigl(g_-(\alpha)-g_-(2)\bigr)>0,\\
    \frac{\partial G_\alpha(k;k)}{\partial u}
      &= (k^2-1)\frac{\alpha k^{\alpha-1}}{k^\alpha-1}-2k
       = (k^2-1)\bigl(g_+(\alpha)-g_+(2)\bigr)<0.
  \end{aligned}
  \label{eq:right-slope}
  \end{equation}
  Hence both endpoint zeros are simple and $G_\alpha(u;k)$ vanishes linearly at both endpoints.  Therefore, $1/\sqrt{G_\alpha(u;k)}$ has only integrable inverse-square-root singularities.
\end{proof}

This corollary also shows that the turning-point parameters in \eqref{eq_turning-angular-momentum} generate an admissible bounded non-collision orbit.
To obtain differentiability in $\alpha$, we first remove the endpoint singularities in the integrand of \eqref{eq_fixed-integral}.  By the computation in Corollary~\ref{cor:positivity}, define
\begin{equation}
  H_\alpha(u;k)=\frac{G_\alpha(u;k)}{(u-1)(k-u)},\qquad u\in(1,k),
  \label{eq:H-definition}
\end{equation}
and extend it to the endpoints by
\[
  H_\alpha(1;k)=\frac{\partial_uG_\alpha(1;k)}{k-1},
  \qquad
  H_\alpha(k;k)=-\frac{\partial_uG_\alpha(k;k)}{k-1}.
\]
Obviously, $H_\alpha(u;k)$ is strictly positive on $[1,k]$ by Corollary~\ref{cor:positivity}.
And the function $(\alpha,u)\mapsto H_\alpha(u;k)$ belongs to $C^1((-\infty,2)\times[1,k])$.
Indeed, let $\Phi(z)=(e^z-1)/z$ for $z\neq0$ and $\Phi(0)=1$.  Then $\Phi$ is smooth and strictly increasing in $z\in\R$.  Moreover, we have the representation
\[
  Q_\alpha(u;k)
  =\frac{\log u}{\log k}
      \frac{\Phi(\alpha\log u)}{\Phi(\alpha\log k)}.
\]
It follows that $Q_\alpha(u;k)$ and hence $G_\alpha(u;k)$ are smooth in $(\alpha,u)\in(-\infty,2)\times[1,k]$. Since $G_\alpha(1;k)=G_\alpha(k;k)=0$ identically in $\alpha$, division by the two endpoint factors preserves smoothness.

By the change of variable
\[
  u=1+(k-1)\sin^2s,\qquad 0\leq s\leq\pi/2,
\]
the integral \eqref{eq_fixed-integral} is converted into
\begin{equation}
  \theta(\alpha,e)=2\int_0^{\pi/2}
    \bigl(H_\alpha(1+(k-1)\sin^2s;k)\bigr)^{-1/2}\dd s.
  \label{eq_regularized-angle}
\end{equation}
Now the apsidal angle is an ordinary integral with a continuously differentiable integrand on the closed interval $[0,\pi/2]$ rather than an improper integral.

\begin{prop}\label{prop:monotonicity_alpha}
  Let $\lambda>0$ and fix $e\in(0,1)$.  Then $\alpha\mapsto\theta(\alpha,e)$ is strictly monotone increasing with $\frac{\partial\theta(\alpha,e)}{\partial\alpha}>0$ on $(-\infty,2)$.
  For the original family of weak force potentials in \eqref{eq_force-law-equ}, the apsidal angle is a strictly monotone increasing function of $\alpha$ on $[0,2)$.
\end{prop}
\begin{proof}
  For any arbitrary $\alpha_0<2$, choose a compact interval $I\subset(-\infty,2)$ such that its interior contains $\alpha_0$.
  Because $H_\alpha(u;k)$ is continuously differentiable and strictly positive in $(\alpha,u)$ on the compact set $I\times[1,k]$, the apsidal angle $\theta(\alpha,e)$ is differentiable in $\alpha$ on $I$ in \eqref{eq_regularized-angle}. More precisely,
  \[
    \frac{\partial\theta(\alpha,e)}{\partial\alpha}
      =-\int_0^{\pi/2}
      \frac{\dfrac{\partial H_\alpha}{\partial\alpha}
        (1+(k-1)\sin^2s;k)}
      {H_\alpha(1+(k-1)\sin^2s;k)^{3/2}}\dd s.
  \]
  For $0<s<\pi/2$, one has $1<u=1+(k-1)\sin^2s<k$, and therefore
  \[
    \frac{\partial H_\alpha}{\partial\alpha}(u;k)
    =\frac{k^2-1}{(u-1)(k-u)}
      \frac{\partial Q_\alpha}{\partial\alpha}(u;k)<0
  \]
  by Lemma~\ref{lem:power-quotient}.
  Hence, $\frac{\partial\theta(\alpha,e)}{\partial\alpha}>0$ for $\alpha<2$.
  
  Actually, its continuous dependence on $\alpha$ follows from the compact-interval argument, yielding that $\theta(\alpha,e)$ is continuously differentiable in $\alpha$ on $(-\infty,2)$.
\end{proof}

\begin{rem}
  Once differentiation has been justified by the regularized formula, we can get the explicit derivative representations in the original variable $u$:
  \[
    \frac{\partial\theta(\alpha,e)}{\partial\alpha}
    =\frac{k^2-1}{2}\int_1^k
      \frac{k^\alpha\log k\,(u^\alpha-1)-u^\alpha\log u\,(k^\alpha-1)}
      {(k^\alpha-1)^2G_\alpha(u;k)^{3/2}}\dd u>0,
      \qquad 0<\alpha<2,
  \]
  and
  \[
    \left.\frac{\partial\theta(\alpha,e)}{\partial\alpha}\right|_{\alpha=0}
    =\frac{k^2-1}{4\log k}\int_1^k
      \frac{\log u\,(\log k-\log u)}{G_0(u;k)^{3/2}}\dd u>0.
  \]
  Although they are improper integrals, they are convergent.
  Comparing with the derivative representation suggested by the calculation in \cite{valluri2005}, we supplement their calculation with a global pointwise sign and an explicit treatment of the endpoints.
\end{rem}

At $\alpha=1$, this corresponds to the Kepler orbit and $\theta(1,e)=\pi$. By Proposition~\ref{prop:monotonicity_alpha}, for every fixed $e\in(0,1)$,
\begin{equation}
  \theta(\alpha,e)
  \begin{cases}
    <\pi, & \text{if }0\leq\alpha<1,\\
    =\pi, & \text{if }\alpha=1,\\
    >\pi, & \text{if }1<\alpha<2.
  \end{cases}
  \label{eq:precession-sign}
\end{equation}
Consequently, the precession $2\theta(\alpha,e)-2\pi$ is retrograde for $0\leq\alpha<1$,
zero for $\alpha=1$, and prograde for $1<\alpha<2$.

The classical limiting values of the apsidal angle when the eccentricity approaches
zero and 1 are well known. For
example, see \cite{castelli2014} and \cite{castelli2015}. They are
\begin{equation}
  \lim_{e\to0}\theta(\alpha,e)=\frac{\pi}{\sqrt{2-\alpha}},
  \qquad
  \lim_{e\to1}\theta(\alpha,e)=\frac{\pi}{2-\alpha},
  \qquad
  0\leq\alpha<2.
  \label{eq_e-limits}
\end{equation}
Both functions of $\alpha$ in \eqref{eq_e-limits} are strictly monotone increasing, which agrees with Proposition~\ref{prop:monotonicity_alpha}.
There is also divergence at the upper exponent boundary.  For every $1<u<k$, Lemma~\ref{lem:power-quotient} implies that $G_\alpha(u;k)\to G_2(u;k)\equiv0$ monotonically as $\alpha\to2^-$. Hence the integrand in \eqref{eq_fixed-integral} increases pointwise to $+\infty$ on every compact subinterval of $(1,k)$ and
$\lim_{\alpha\to2^-}\theta(\alpha,e)=+\infty$.

For a fixed $\alpha$, the results of \cite{castelli2014}, \cite{castelli2015}, and \cite{rojas2018} have established the monotonicity of the apsidal angle with eccentricity. 
Combining Proposition~\ref{prop:monotonicity_alpha} with these results, we obtain Theorem~\ref{thm:two-monotonicities}.

\begin{rem}
  For force laws with exponent $\alpha\geq 2$, no orbit has a radial
coordinate that oscillates between two distinct positive turning points, so the study of the apsidal angle should be restricted to $\alpha<2$.
\end{rem}

    \section{Meyer--Schmidt Reduction of the Fundamental Solution for Homographic Solutions}\label{sec:MS red}	
In this section we follow the method of \cite{MeyerSchmidt2005} and obtain the
essential part of the fundamental solutions of the homographic solutions
generated by an arbitrary central configuration of the planar $n$-body
problem with the weak force potential $U_{\a}$, and provide explicit examples of homographic solutions formed by Lagrangian central configurations in the three-body problem.

\subsection{Reduction of Homographic Solutions for Arbitrary Central Configurations}
Throughout this subsection,
the index $i$ in \eqref{eq1} and \eqref{cceq} runs over $1,\cdots,n$.
Suppose that $a=(a_1,\cdots,a_n)\in \mathbb{R}^{2n}$ with masses $m_1,\cdots,m_n$ is a central configuration normalized by $I(a)=1$. Let $J_{2n}=\bigl(\begin{smallmatrix}
	0 & -I_n \\ I_n & 0
\end{smallmatrix}\bigr)$, where $I_n$ is the identity matrix on $\mathbb{R}^{n}$. We denote by $\mathbb{J}_n$ and $M$ the $2n\times 2n$ matrices
$\operatorname{diag}(J_2,\cdots,J_2)$ and $\operatorname{diag}(m_1,m_1,\cdots,m_n,m_n)$, respectively. We assume that $t\mapsto x(t)=(p(t),q(t))$ is the homographic solution generated by
the central configuration $a$ under the weak force potential. Then the corresponding fundamental solution matrix satisfies the following equation
\begin{equation}\label{linear equ n}
	\dot{\Phi}(t)=J_{4n}H''(x(t))\Phi(t),\ \ \Phi(0)=I_{4n}.
\end{equation}
Following Meyer and Schmidt~\cite{MeyerSchmidt2005}, we decompose the
space on which the linearized system \eqref{linear equ n} acts into
the direct sum of three invariant subspaces: the center-of-mass subspace $E_1$, the Kepler-type subspace $E_2$, and the subspace
$E_3=(E_1\oplus E_2)^{\perp}$, where $\perp$ denotes the symplectic orthogonal complement. The subspace $E_1$ reflects the
translational invariance of the problem and admits the basis $(0,u)$,
$(Mu,0)$, $(0,v)$, $(Mv,0)$, where $u=(1,0,1,0,\cdots,1,0)$ and
$v=(0,1,0,1,\cdots,0,1)$. The subspace $E_2$ is the space swept out by all
rotations and dilations of the central configuration; it is spanned by
$(0,a)$, $(Ma,0)$, $(0,\mathbb{J}_na)$, $(\mathbb{J}_nMa,0)$. The nontrivial characteristic
multipliers are determined by the restriction to $E_3$.
Iturriaga and Maderna~\cite{iturriagaMadernaJacobi2026} derived the Meyer--Schmidt decomposition from the Jacobi equation and noted that their approach also applies to homogeneous and logarithmic potentials.
 
 By \cite[Theorem~2.1]{MeyerSchmidt2005}, there are symplectic
coordinates $X=(g,z,w)$ and $Y=(G,Z,W)$ adapted to this decomposition.
The pairs $(g,G)$, $(z,Z)$, and $(w,W)$ give coordinates on $E_1$,
$E_2$, and $E_3$, respectively, with $g,G,z,Z\in\mathbb{R}^2$ and
$w,W\in\mathbb{R}^{2n-4}$. The change of coordinates is given by
\begin{equation*}
     q=AX, \qquad p=A^{-T}Y,
\end{equation*}
where $A$ is an invertible $2n\times 2n$ matrix satisfying
$A^{-1}\mathbb{J}_n A=\mathbb{J}_n$ and $A^TMA=I_{2n}$. With the center of mass fixed at the origin, these homographic
solutions become equilibria in the rotating and pulsating coordinates
$(\hat z,\hat Z,\hat w,\hat W)$, obtained from $(z,Z,w,W)$ by a
further change of variables.
\begin{prop}\label{red n}
	For the weak force potential $U_\alpha$ with $\alpha\in[0,2)$,
there exist symplectic coordinates
$\xi=(\hat{W},\hat{w})\in\mathbb{R}^{4n-8}$ in which, with the true anomaly $\theta$ as the independent variable, the restriction of the linearized system \eqref{linear equ n} to $E_3$ takes the form	
	\begin{equation}\label{redeq}
		\xi'(\theta)=J_{2k}B_{\a}(\theta)\xi(\theta)
	\end{equation}
	with 
	\begin{equation}\label{redeq B}
		B_{\a}(\theta)=\begin{pmatrix}
			I_k & -\mathbb{J}_{k/2} \\  \mathbb{J}_{k/2} & I_k-\frac{\lambda_\a r^{2-\alpha}}{\varpi ^{2}}R
		\end{pmatrix},
	\end{equation}
	where $r(\theta(t))$ is the radial coordinate of the Kepler-type solution $z(t)$ of \eqref{Kepler equ}, $k=2n-4$ and
	\begin{equation*}
	R=I_k+\frac{\varpi^{1+\a/2}}{\lambda_{\a}}D_{\hat{w}\hat{w}}U_{\a}(\hat{z},\hat{w})\mid_{P_0},
	\end{equation*}
with $P_0$ the equilibrium point corresponding to the orbit $x(t)$ in the rotating and pulsating coordinate system.
\end{prop}	
\begin{proof}
Setting $g=G=0$ fixes the center of mass at the origin. The reduced
Hamiltonian is
\begin{equation}\label{ham prime}
    H(z,Z,w,W)
    =\frac{1}{2}\left(\|Z\|^2+\sum_{j=1}^{n-2}\|W_j\|^2\right)
    -U_{\alpha}(z,w),
\end{equation}
where $w=(w_1,\cdots,w_{n-2})$ and $W=(W_1,\cdots,W_{n-2})$,
with $w_j,W_j\in\mathbb{R}^2$ for $j=1,\cdots,n-2$.

\emph{Step 1: Rotating coordinates via the matrix $R(\theta(t))$.} Change the coordinates $(z,Z,w,W)$ to $(\tilde z,\tilde{Z},\tilde{w},\tilde{W})$ which rotate with the speed of the true anomaly. The transformation matrix is given by $R(\theta)=\bigl(\begin{smallmatrix}
	\cos\theta&-\sin\theta\\
	\sin\theta&\cos\theta
\end{smallmatrix}\bigr)$. The transformation can be generated by the function 
\begin{equation*}
	F(Z,W,\tilde z,\tilde w)=-Z^TR\tilde z-\sum_{j=1}^{n-2}W_j^TR\tilde w_j
\end{equation*}		
and is given by
\begin{equation}
	\begin{aligned}
		z &= -\frac{\partial F}{\partial Z} = R\tilde{z},
		& \tilde{Z} &= -\frac{\partial F}{\partial \tilde{z}} = R^T Z, \\
		w_j &= -\frac{\partial F}{\partial W_{j}} = R\tilde{w}_{j},
		& \tilde{W}_{j} &= -\frac{\partial F}{\partial \tilde{w}_{j}} = R^T W_{j},\ \ j=1,\cdots,n-2.
	\end{aligned}
\end{equation}
A direct calculation gives the Hamiltonian in new coordinates as
\begin{equation*}
	H=\frac12( \|\tilde Z\|^2+\sum_{j=1}^{n-2}\|\tilde W_j\|^{2})+(\tilde{z}^{T}J_2\tilde{Z}+\sum_{j=1}^{n-2}\tilde{w}_{j}^{T}J_2\tilde{W}_{j})\dot\theta-U_\alpha(\tilde z,\tilde w).	
\end{equation*}

\emph{Step 2: Dilating the coordinates by the polar radius $r$.} This transformation can be generated by the function 
\begin{equation*}
	F(\tilde z,\tilde w,\hat Z,\hat W)=\frac1r(\tilde z\cdot\hat Z+\sum_{j=1}^{n-2}\tilde w_j\cdot\hat W_j)+\frac{\dot r}{2r}( \|\tilde z\|^2+\sum_{j=1}^{n-2}\|\tilde w_j\|^2),
\end{equation*}
and is given by 
\begin{equation*}
	\begin{aligned}
		\hat{z} &= \frac{\partial F}{\partial \hat{Z}} = \frac{1}{r}\tilde z,
		& \tilde{Z} &= \frac{\partial F}{\partial \tilde{z}} =\frac{1}{r}\hat{Z}+\dot r\hat{z}, \\
		\hat{w}_{j} &= \frac{\partial F}{\partial \hat{W}_{j}} = \frac{1}{r}\tilde{w}_{j},
		& \tilde{W}_{j} &= \frac{\partial F}{\partial \tilde{w}_{j}} = \frac{1}{r}\hat{W}_{j}+\dot r\hat{w}_{j},\ \ j=1,\cdots,n-2.
	\end{aligned}
\end{equation*}
For $\alpha=0$, we omit additive terms depending only on time in this and the subsequent Hamiltonians. The transformed Hamiltonian is 
\begin{equation*}
	\begin{aligned}
		H &= \frac{1}{2r^2}\big(\|\hat{Z}\|^2 +\sum_{j=1}^{n-2} \|\hat{W}_j\|^2 \big)
		+ \big(\hat{z}^{T}J_2\hat{Z} + \sum_{j=1}^{n-2}\hat{w}_j^{T}J_2\hat{W}_j \big)\dot{\theta} + \frac{r\ddot{r}}{2}\big(\|\hat{z}\|^2 +\sum_{j=1}^{n-2}\| \hat{w}_j\|^2 \big)
		- \frac{1}{r^{\alpha}}U_{\alpha}(\hat{z},\hat{w}).
	\end{aligned}
\end{equation*}

\emph{Step 3: Coordinates with the true anomaly as the independent variable.} Then 
\begin{equation*}
	\begin{aligned}
		H &= \frac{1}{2\varpi}\big(\|\hat{Z}\|^2 +\sum_{j=1}^{n-2} \|\hat{W}_j\|^2 \big)
		+ \big(\hat{z}^{T}J_2\hat{Z} + \sum_{j=1}^{n-2}\hat{w}_j^{T}J_2\hat{W}_j \big) + \frac{r^{3}\ddot{r}}{2\varpi}\big(\|\hat{z}\|^2 +\sum_{j=1}^{n-2}\| \hat{w}_j\|^2 \big)
		- \frac{r^{2-\a}}{\varpi}U_{\alpha}(\hat{z},\hat{w}).
	\end{aligned}
\end{equation*}

\emph{Step 4: Symplectic scaling.} The last step is to use the scaling $\hat{Z}\to\sqrt{\varpi}\hat{Z},\hat{W}\to\sqrt{\varpi}\hat{W},\hat{z}\to\sqrt{\varpi}^{-1}\hat{z},\hat{w}\to\sqrt{\varpi}^{-1}\hat{w}$, so that finally the Hamiltonian is given by
\begin{equation*}
	\begin{aligned}
		H &= \frac{1}{2}\big(\|\hat{Z}\|^2 +\sum_{j=1}^{n-2} \|\hat{W}_j\|^2 \big)
		+ \big(\hat{z}^{T}J_2\hat{Z} + \sum_{j=1}^{n-2}\hat{w}_j^{T}J_2\hat{W}_j \big)+ \frac{r^{3}\ddot{r}}{2\varpi^{2}}\big(\|\hat{z}\|^2 +\sum_{j=1}^{n-2}\| \hat{w}_j\|^2 \big)
		- \frac{r^{2-\a}}{\varpi^{1-\a/2}}U_{\alpha}(\hat{z},\hat{w}).
	\end{aligned}
\end{equation*}

In the new coordinates $(g,G,\hat z,\hat Z,\hat w,\hat W)$, the homographic orbit is precisely a fixed point $P_0$ with $\hat z_1=\hat Z_2=\sqrt \varpi$, and all other coordinates are zero. The Hessian of $H$ at $P_0$ is given by
\begin{equation*}
	\begin{pmatrix}
		I_2 & 0 & -J_2 & 0\\0 & I_k & 0 & -\mathbb{J}_{k/2}\\J_2 & 0 & D^{2}_{\hat{z}\hat{z}}H & 0\\ 0 & \mathbb{J}_{k/2} & 0 & D^2 _{\hat{w}\hat{w}}H
	\end{pmatrix}.
\end{equation*}
The direct computation shows that
\begin{equation*}
	D^2 _{\hat{w}\hat{w}}H=I_k-\frac{\lambda_{\a}r^{2-\a}}{\varpi^2}\big(I_k+\frac{\varpi^{1+\a/2}}{\lambda_\a}D^2_{\hat{w}\hat{w}}U_{\a}(\hat{z},\hat{w})\mid_{P_0}\big).
\end{equation*}
This completes the proof.
\end{proof}

\begin{rem}
	$R=I_k+\frac{\varpi^{1+\a/2}}{\lambda_{\a}}D_{\hat{w}\hat{w}}U_{\a}(\hat{z},\hat{w})\mid_{P_0}$ can be considered as the regularized Hessian of the central configurations. Let $ \mathcal{E}=\{a=(a_1,\cdots,a_n) \mid \sum_{i=1}^{n}m_i a_i=0, I(a)=1\}$
denote the unit inertia ellipsoid, and let $a_0\in\mathcal{E}$ be a
normalized central configuration.  Then the Hessian of the restriction of the potential to $\mathcal{E}$, with respect to the mass inner product, is given by
	\begin{equation*}
		D^{2}U_{\a}\mid_{\mathcal{E}}(a_0)=\bigl(M^{-1}D^2U_{\a}(a_0)+\lambda_{\a}I_{2n}\bigr)\big|_{T_{a_0}\mathcal E}.
	\end{equation*}
Then we have
\begin{align*}
	R&=I_k+\frac{\varpi^{1+\a/2}}{\lambda_{\a}}D_{\hat{w}\hat{w}}U_{\a}(\hat{z},\hat{w})\mid_{P_0}=I_k+\frac{1}{\lambda_{\a}}A^{T}D^{2}U_{\a}(a_0)A\mid_{w\in\mathbb{R}^k}\\
	&=\frac{1}{\lambda_{\a}}A^{-1}D^{2}U_{\a}\mid_{\mathcal{E}}(a_0)A\mid_{w\in\mathbb{R}^k}.
\end{align*}
\end{rem}

\subsection{Examples of Lagrangian Orbits}

For later use, we normalize the total mass to $m_1+m_2+m_3=1$ and define the mass parameter $\beta=27(m_1m_2+m_1m_3+m_2m_3)\in[0,9]$. For $\beta>0$, we consider the following representation of the equilateral triangular configuration $a=(a_1,a_2,a_3)$:
\begin{equation*}
	\begin{aligned}
		a_1&=\big(\frac{9(m_2+m_3)}{2\sqrt{\beta}},\frac{3\sqrt{3}(m_3-m_2)}{2\sqrt{\beta}}\big),\ a_2=\big(-\frac{9m_1}{2\sqrt{\beta}},\frac{3\sqrt{3}(m_1+2m_3)}{2\sqrt{\beta}}\big), \\
		a_3&=\big(-\frac{9m_1}{2\sqrt{\beta}},-\frac{3\sqrt{3}(m_1+2m_2)}{2\sqrt{\beta}}\big).
	\end{aligned}
\end{equation*}
For this representation, the center of mass is at the origin and $I(a)=\sum_{i=1} ^{3}m_i\|a_i\|^2=1$. The parameter $\lambda_{\alpha}$ in \eqref{cceq} is given by
$$\lambda_{\alpha}=(\frac{\beta}{27})^{\frac{\alpha+2}{2}},\ \ \alpha\in[0,2).$$
Let $t\mapsto x(t)=(p(t),q(t))$ be the Lagrangian orbit. The fundamental solution of the linearized equation along $x(t)$ satisfies
\begin{equation}\label{linear equ}
	\dot{\Phi}(t)=J_{12}H''(x(t))\Phi(t),\ \ \Phi(0)=I_{12},
\end{equation}
where $H$ is given in \eqref{hamfunction}.  If we merely take the true anomaly $\theta$ as the new independent variable, then its subsystem restricted to $E_3$ becomes
\begin{equation}\label{eq3}	\zeta'(\theta)=J_4\,\bar{B}_\alpha(\theta)\,\zeta(\theta),
	\qquad \zeta(0)=I_4,
\end{equation}
where $\bar{B}_\alpha(\theta)=\frac{r^2}{\varpi}H''(x(\theta))\big|_{E_3}$, and $H$ is
given in \eqref{ham prime}. Explicitly,
\begin{equation*}
	\bar{B}_\alpha(\theta)=\frac{r^{2}}{\varpi}\begin{pmatrix}
		I_2 & 0\\
		0 & -D^2_{ww}U_\alpha
	\end{pmatrix}.
\end{equation*}
By Proposition~\ref{red n}, the essential part $\gamma$ of the fundamental solution matrix along the Lagrangian orbit satisfies
\begin{equation}\label{redeq3}
	\gamma'(\theta)=J_{4}B_{\alpha}(\theta)\gamma(\theta),\ \ \gamma(0)=I_4.
\end{equation}
The following lemma establishes the relation
between $\gamma$ and $\zeta$.
\begin{lem}\label{lem relation}
	The symplectic paths $\zeta(\theta)$ and $R_4(\theta)\gamma(\theta)$ are homotopic in $\Sp(4)$ for $\theta\in[0,\Theta_{\alpha}(e)]$. In particular,
	\begin{equation*}
		i_{\omega}(\zeta)=i_{\omega}(R_4(\theta)\gamma),\ \ \nu_{\omega}(\zeta)=\nu_{\omega}(R_4(\theta)\gamma),\ \ \forall\omega\in \mathbb{U}.
	\end{equation*}
\end{lem}
\begin{proof}
	According to the reduction process in Proposition \ref{red n}, the transformation matrix between system \eqref{eq3} and system \eqref{redeq3} is
	\begin{equation*}
		S(\theta)=\begin{pmatrix}
			R(\theta) & 0 \\ 0 & R(\theta)
		\end{pmatrix}\begin{pmatrix}
			\frac{\sqrt{\varpi}}{r}I_2 & \frac{\sqrt{\varpi}r'}{r^2}I_2 \\  0 & \frac{r}{\sqrt{\varpi}}I_2
		\end{pmatrix} :=R_4(\theta)N(\theta),
	\end{equation*}
	where $\theta\in[0,\Theta_{\alpha}(e)]$. The fundamental solutions satisfy $\zeta(\theta)=S(\theta)\gamma(\theta)S^{-1}(0)$. We can construct a homotopy as 
    \begin{equation*}
 h(s,\theta)=R_4(\theta)N(s,\theta)\gamma(\theta)N^{-1}(s,0),
    \end{equation*}
    where
	\begin{equation*}
		N(s,\theta)=\begin{pmatrix}
			(\frac{\sqrt{\varpi}}{r})^{s}I_2 & s(\frac{\sqrt{\varpi}r'}{r^2})I_2 \\  0 & (\frac{r}{\sqrt{\varpi}})^{s}I_2
		\end{pmatrix}.
	\end{equation*}
	  Since $N(s,\Theta_\alpha(e))=N(s,0)$ and $N(s,0)$ commutes with $R_4(\Theta_\alpha(e))$, the endpoints are conjugate for all $s$. Hence $\zeta(\theta)\sim_{\omega}R_4(\theta)\gamma(\theta)$ for all $\omega\in\mathbb{U}$. Due to the homotopy invariance of the Maslov-type index we obtain
	\begin{equation*}
		i_{\omega}(\zeta)=i_{\omega}(R_4(\theta)\gamma),\ \ \nu_{\omega}(\zeta)=\nu_{\omega}(R_4(\theta)\gamma),\ \ \forall\omega\in \mathbb{U}.
	\end{equation*}	
\end{proof}

Since both $S(\theta)$ and $S^{-1}(\theta)$ are uniformly bounded, $\zeta(\theta)$ is uniformly bounded if and only if $\gamma(\theta)$ is, and the two fundamental solutions have the same Lyapunov exponents with respect to $\theta$. Since $\theta(t)/t\to\Theta_\alpha(e)/T>0$, the vanishing of the Lyapunov exponents is preserved under the change of time. Hence, $\zeta(\theta)$ and $\gamma(\theta)$ are equivalent in terms of both linear and spectral stability. In particular, the linear stability of the Lagrangian orbits can be investigated by analyzing the reduced linearized system \eqref{redeq3}. 

By rescaling the radial variable, we may assume that
$\lambda_\alpha/\varpi^2=1$. For each fixed $\alpha\in[0,2)$,
the normalized radial function $ r(\theta)$ is then uniquely
determined by the orbital eccentricity $e$ of the Kepler-type
orbit once the initial phase is fixed. For the equilateral configuration above, a direct calculation using the preceding remark gives $\operatorname{tr}R=\alpha+2$ and $\det R=(\alpha+2)^2\beta/36$.
Choosing an oriented orthonormal eigenbasis in the $w$-plane preserves $J_2$ and gives $R=(\alpha+2)K_\beta$, with $K_\beta$ as below. Hence the essential part $\gamma=\gamma^\alpha_{\beta,e}(\theta)$ of the
fundamental solution matrix along the Lagrangian orbit satisfies
\eqref{redeq3}, with coefficient matrix $B_\alpha(\theta)$ given by
\begin{equation}
	B_{\alpha}(\theta)=\begin{pmatrix}
		I_2 & -J_2 \\  J_2 & I_2-(\alpha+2)r^{2-\alpha}K_{\beta}
	\end{pmatrix},\qquad K_{\beta}=\frac{1}{6}\begin{pmatrix}
		3+\sqrt{9-\beta} & 0 \\ 0 &	3-\sqrt{9-\beta}
	\end{pmatrix},
\end{equation}
where $\alpha\in[0,2)$ and $\theta\in[0,\Theta_{\alpha}(e)]$.

For $(\beta,e)\in[0,9]\times [0,1)$, the first order linear Hamiltonian system \eqref{redeq3} corresponds to the following second order differential operator 
\begin{equation}\label{eq:operator_A}
	A_\alpha(\beta,e)=-\frac{\mathrm{d} ^2}{\mathrm{d} \theta^2}I_2-2J_2\frac{\mathrm{d}}{\mathrm{d}\theta}+(\alpha+2)r^{2-\alpha}K_{\beta},
\end{equation}
defined on the domain $\overline D(\omega,\Theta_{\alpha}(e))=\{y\in W^{2,2}([0,\Theta_{\alpha}(e)],\mathbb{C}^2)|y(\Theta_{\alpha}(e))=\omega y(0),y'(\Theta_{\alpha}(e))=\omega y'(0)\}$. Then it is self-adjoint and depends on the parameters $\beta,e$ and $\alpha$. By Lemma \ref{maslov and morse}, for any $\beta$ and $e$, the Morse index $\phi_{\omega}(A_{
	\alpha}(\beta,e))$ and the nullity $\nu_{\omega}(A_{
	\alpha}(\beta,e))$ of the operator $A_{
	\alpha}(\beta,e)$ on the domain $\overline D(\omega,\Theta_{\alpha}(e))$ satisfy
\begin{equation}\label{morseindex and maslovindex}
	\phi_{\omega}(A_{
		\alpha}(\beta,e))=i_{\omega}(\gamma_{\beta,e}^{\a}),\ \ \nu_{\omega}(A_{
		\alpha}(\beta,e))=\nu_{\omega}(\gamma_{\beta,e}^{\a}),\ \ \forall \omega\in \mathbb{U}.
\end{equation}

    \section{Stability on the three boundary segments of the parameter domain}\label{sec:boundary}
We study the stability of the fundamental solution of the Lagrangian orbit along the three boundary segments of the parameter domain $(\beta,e)\in[0,9]\times [0,1)$.

\subsection{The Boundary Segment $\{0\}\times [0,1)$}\label{sec:kepler}
The limiting case $\beta=0$ corresponds to two bodies of zero mass. Without loss of generality, we may assume $m_2=m_3=0$ and $m_1>0$. The Lagrangian orbit then corresponds to two massless bodies $q_2$ and $q_3$ going along their Kepler-type orbits around a fixed point $q_1$. Hence when $\beta=0$, the fundamental solution of the essential part \eqref{redeq3}
coincides with that of the Kepler-type orbits. 

The analysis proceeds in three parts. In the first two parts, we
determine the normal forms for the circular case $e=0$ and the
noncircular case $0<e<1$, respectively. In the third part, we use
these normal forms to compute the Maslov-type indices.
\begin{itemize}
	\item []\textbf{(A) The case of $e=0$.}
\end{itemize}
\par When $e=0$, a direct calculation yields $r^{2-\alpha}=1$, so the fundamental solution $\gamma_{0,0}^{\alpha}(\theta)=\exp(JB_\a\theta)$ is given explicitly by
\begin{equation}
	\gamma_{0,0}^{\alpha}(\theta)=
\begin{pmatrix}
	\dfrac{2-\alpha\cos\omega \theta}{\omega^2}
	& \theta+\dfrac{2\alpha(\omega \theta-\sin\omega \theta)}{\omega^3}
	& (\alpha+1)\theta+\dfrac{\alpha^2(\omega \theta-\sin\omega \theta)}{\omega^3}
	& \dfrac{\alpha(1-\cos\omega \theta)}{\omega^2}
	\\[8pt]
	-\dfrac{\sin\omega \theta}{\omega}
	& \dfrac{2\cos\omega \theta-\alpha}{\omega^2}
	& -\dfrac{\alpha(1-\cos\omega \theta)}{\omega^2}
	& -\dfrac{\sin\omega \theta}{\omega}
	\\[8pt]
	\dfrac{\sin\omega \theta}{\omega}
	& \dfrac{2(1-\cos\omega \theta)}{\omega^2}
	& \dfrac{2-\alpha\cos\omega \theta}{\omega^2}
	& \dfrac{\sin\omega \theta}{\omega}
	\\[8pt]
	-\dfrac{2(1-\cos\omega \theta)}{\omega^2}
	& \theta-\dfrac{4(\omega \theta-\sin\omega \theta)}{\omega^3}
	& -\theta-\dfrac{2\alpha(\omega \theta-\sin\omega \theta)}{\omega^3}
	& \dfrac{2\cos\omega \theta-\alpha}{\omega^2}
\end{pmatrix},\quad
\end{equation}
with $\omega=\sqrt{2-\alpha}$.
Following \cite{hu2014linear}, let
\begin{equation*}
	P=\begin{pmatrix}
		1&0&0&6\pi \\ 0&-1/(6\pi) & -1 &0 \\0&0&1&0\\0&0&0&-6\pi
	\end{pmatrix},
\end{equation*}
then we obtain
\begin{equation*}
	\check{\gamma}(\theta)=P^{-1}\gamma_{0,0}^{\alpha}P=
	\begin{pmatrix}
		\cos(\omega\theta) & -\dfrac{\sin(\omega\theta)}{3\pi\omega} & -\omega\sin(\omega\theta) & 0 \\[8pt]
		0 & 1 & 0 & 0 \\[8pt]
		\dfrac{\sin(\omega\theta)}{\omega} & \dfrac{\cos(\omega\theta)-1}{3\pi\omega^2} & \cos(\omega\theta) & 0 \\[8pt]
		\dfrac{1-\cos(\omega\theta)}{3\pi\omega^2} & \dfrac{\omega^3 \theta - 4\omega\theta + 4\sin(\omega\theta)}{36\pi^2 \omega^3} & \dfrac{\sin(\omega\theta)}{3\pi\omega} & 1
	\end{pmatrix}.	
\end{equation*}
Next for $\epsilon \in[0,1]$ we consider the following homotopy path
\begin{equation*}
	\check{\gamma}_{\epsilon}(\theta)=
	\begin{pmatrix}
		\cos(\omega\theta) & -\epsilon\dfrac{\sin(\omega\theta)}{3\pi\omega} & -\omega\sin(\omega\theta) & 0 \\[8pt]
		0 & 1 & 0 & 0 \\[8pt]
		\dfrac{\sin(\omega\theta)}{\omega} & \epsilon\dfrac{\cos(\omega\theta)-1}{3\pi\omega^2} & \cos(\omega\theta) & 0 \\[8pt]
		\epsilon\dfrac{1-\cos(\omega\theta)}{3\pi\omega^2} & \dfrac{\omega^3 \theta - 4\omega\theta + 4\sin(\omega\theta)}{36\pi^2 \omega^3} & \epsilon\dfrac{\sin(\omega\theta)}{3\pi\omega} & 1
	\end{pmatrix}.
\end{equation*}
Then $\check{\gamma}_{\epsilon}(\theta)\in \Sp(4)$ with
$\check{\gamma}_{\epsilon}(0)=I_4$ for every $\epsilon\in[0,1]$, and $\check{\gamma}_{1}=\check{\gamma}$. Moreover
\begin{equation}\label{path0,0}
	\begin{aligned}
		\check{\gamma}_{0}(\theta)&=\begin{pmatrix}
		\cos(\omega\theta) & 0 & -\omega\sin(\omega\theta) & 0 \\[8pt]
		0 & 1 & 0 & 0 \\[8pt]
		\dfrac{\sin(\omega\theta)}{\omega} & 0 & \cos(\omega\theta) & 0 \\[8pt]
		0 & \dfrac{\omega^3 \theta - 4\omega\theta + 4\sin(\omega\theta)}{36\pi^2 \omega^3} & 0 & 1
	\end{pmatrix}\approx R(\omega\theta)\diamond	\begin{pmatrix}
	1 & 0\\ \dfrac{\omega^3 \theta - 4\omega\theta + 4\sin(\omega\theta)}{36\pi^2 \omega^3} & 1
\end{pmatrix}.
\end{aligned}
\end{equation}
Recall that $\Theta_{\alpha}(0)=\frac{2\pi}{\sqrt{2-\alpha}}$; hence, for every $\alpha\in[0,2)$ we obtain 
\begin{equation}\label{nf00}
	\gamma_{0,0}^{\alpha}(\Theta_{\alpha}(0))\approx I_2 \diamond N_1(1,1)
\end{equation}
\begin{itemize}
	\item []\textbf{(B) The case of $e\in(0,1)$.}
\end{itemize}

We now consider the normal form of $\gamma_{0,e}^{\a}(\Theta_{\a}(e))$, the monodromy matrix of the linearized system along any
non-circular bounded orbit of the Kepler-type problem in a rotating frame.

Setting $Z=\dot z$, equation \eqref{Kepler equ} is equivalent to the
first-order system
\begin{equation}\label{eq:KH}
  \dot z=Z,\qquad \dot Z=-\dfrac{\lambda_{\alpha}z(t)}{\|z(t)\|^{\alpha+2}} ,
\end{equation}
with Hamiltonian function
\begin{equation}\label{kepler ham}
    H_K(Z,z)=\begin{cases}
    \frac12\|Z\|^2-\frac{\lambda_{\a}}{\alpha\|z\|^\alpha}, & \alpha\in(0,2),   \\
    \frac12\|Z\|^2 +\lambda_{0}\log \|z\|,  &\alpha=0  .       \end{cases}
\end{equation}

Suppose $x(t)=(Z(t),z(t))\in\mathbb R^2\times\mathbb R^2$ is a non-circular bounded solution of \eqref{eq:KH} with $\lambda_\alpha>0$, energy $h_0$ ($h_0<0$ for $\alpha>0$), and angular momentum $\varpi_0>0$. Denote its radial period by $T_\alpha(e)=T(\alpha,h_0,\varpi_0)$ and the polar advance from one pericentre to the next by $\Theta_{\a}(e)=\Theta(\alpha,h_0,\varpi_0)=2\theta(\a,e)$. In this case, we write $T_{\a}$ and $\Theta_{\a}$ for notational convenience.

Writing $H=H_K$ in this subsection, we now consider the linearized system
\begin{equation}\label{linear kepler}
    \dot y=J_4 H''(x(t))y,
\end{equation}
along $x(t)$ where $H''$ is the Hessian matrix of the Hamiltonian $H$ defined
in \eqref{kepler ham}, given by
\[
H''(z)=\begin{pmatrix}
I_2 & 0 \\
0 & \dfrac{\lambda_{\alpha}}{\|z\|^{\alpha+2}}I_2-\dfrac{\lambda_{\alpha}(\alpha+2)}{\|z\|^{\alpha+4}}zz^T
\end{pmatrix}. 
\]
Let $\gamma_1(t)$ be the fundamental matrix of \eqref{linear kepler} normalized by $\gamma_1(0)=I_4$. By the change of variables in the proof of Lemma~\ref{lem relation}, the normal form of the matrix $\gamma_{0,e}^{\a}(\Theta_{\a})$
is the same as that of the matrix $\tilde{M}:=R_{4}(-\Theta_{\a})\gamma_{1}(T_{\a})$. We have the following proposition.

\begin{prop}
	\label{thm:reduced-normal-form}
	For the Kepler-type problem, when $\a\in(0,2)$, if \(x \left(t\right)\) is a non-circular bounded solution with \(h_0 < 0\) and \(\varpi_0 > 0\), then there exists a symplectic matrix \(P\) such that
	\begin{equation}
		\label{eq_main-normal-form}
		P^{- 1} \tilde{M} P = \begin{cases}
			N_{1} \left(1 , 1\right) \diamond N_{1} \left(1 , - 1\right) , \quad & \text{if } \alpha \in \left(0 , 1\right) , \\
			N_{1} \left(1 , 1\right) \diamond I_{2} , \quad                      & \text{if } \alpha = 1 ,                    \\
			N_{1} \left(1 , 1\right) \diamond N_{1} \left(1 , 1\right) , \quad   & \text{if } \alpha \in \left(1 , 2\right) .
		\end{cases}
	\end{equation}
	In particular, all four Floquet multipliers of the reduced system are
	equal to \(1\).
\end{prop}
\begin{proof}
	The proof is given in the following three steps.
	In the first step, we find four (generalized) eigenvectors belonging to the eigenvalue \(1\) of \(\tilde{M}\).
	In the second step, we use these four vectors to construct a symplectic basis of \(\mathbb{R}^{4}\).
	In the final step, we give the symplectic similarity transformation to obtain the normal form of the monodromy matrix.

	\emph{Step 1: Four (generalized) eigenvectors belonging to eigenvalue \(1\) of \(\tilde{M}\).
	}

	\textbf{(i) Time translation invariance. }
	For the solution $x(t) = (Z(t), z(t))$, since the period of $r,\dot r$ is $T_\alpha$, the identity $\theta(t+T_\alpha)=\theta(t)+\Theta_{\a}$ implies both $z(t+T_\alpha)=R(\Theta_{\a})z(t)$ and $Z(t+T_\alpha)=R(\Theta_{\a})Z(t)$. Consequently,
	\(
	x(t+T_\alpha)=R_4(\Theta_{\a})x(t).
	\)
	The time translates \(x_{s} \left(t\right) \mathrel{:=} x \left(t + s\right)\) are solutions of \eqref{eq:KH} and satisfy
	\begin{equation}
		\label{eq_z-s}
		R_{4} \left(\Theta_{\a}\right) x_{s} \left(t\right) = x_{s} \left(t + T_{\alpha}\right) .
	\end{equation}

	Set \(v \left(t\right) = \dot{x} \left(t\right)\). Then \(v \left(t\right)\) is a solution to \eqref{linear kepler}. 
	Hence, \(v \left(t\right) = \gamma_{1} \left(t\right) v \left(0\right)\).  Differentiating \eqref{eq_z-s} in \(s\) at \(s = 0\) yields $R_{4} \left(\Theta_{\a}\right) v \left(t\right) = v \left(t + T_{\alpha}\right)$.
	Hence,  $R_{4} \left(\Theta_{\a}\right) v \left(0\right) = v \left(T_{\alpha}\right) = \gamma_{1} \left(T_{\alpha}\right) v \left(0\right)$.
	Multiply both sides by \(R_{4} \left(- \Theta_{\a}\right)\) to get $\tilde{M} v \left(0\right) = R_{4} \left(- \Theta_{\a}\right) \gamma_{1} \left(T_{\alpha}\right) v \left(0\right) = v \left(0\right)$.
	Thus, \(v \left(0\right)\) is an eigenvector belonging to the eigenvalue \(1\) of \(\tilde{M}\).

	Moreover, it follows from the definition of the Hamiltonian vector field that
	\begin{equation}
		\label{eq_symp-airings}
		\omega \left(v , w\right) = - \mathrm{d} H \left(w\right),
	\end{equation}
	for any vector \(w\) in the tangent space of the phase space.
	Throughout this section, the symplectic form is $\omega(x,y) = (J_4 x)^T y$ for the vectors $x,y \in \mathbb{R}^4$.

	\textbf{(ii) Homogeneous scaling and the energy Jordan chain.}
	By direct computation, we can find another family of solutions \(x_{\rho} \left(t\right)\) parameterized by \(\rho > 0\) given by
	\begin{equation}
		\label{eq_z-rho}
		x_{\rho} \left(t\right) = \left(\rho^{\frac{\alpha}{\alpha + 2}} Z\left(\rho t\right) , \rho^{- \frac{2}{\alpha + 2}} z \left(\rho t\right)\right) .
	\end{equation}
	Obviously, the homogeneity of the energy function gives
	\begin{equation}
		\label{eq_z-rho-invariance}
		H \left(x_{\rho} \left(t\right)\right) = \rho^{\frac{2 \alpha}{\alpha + 2}} H \left(x \left(t\right)\right) = \rho^{\frac{2 \alpha}{\alpha + 2}} h_0 , \quad R_{4} \left(\Theta_{\a}\right) x_{\rho} \left(t\right) = x_{\rho} \left(t + T_{\alpha}^{\rho}\right) ,
	\end{equation}
	where \(T_{\alpha}^{\rho} = \frac{T_{\alpha}}{\rho}\) is the radial period of \(x_{\rho}\) and the polar advance of \(x_{\rho}\) is the same as that of \(x \left(t\right)\).

	Let $w_{H} \left(t\right) = \frac{\partial x_{\rho} \left(t\right)}{\partial \rho} \vert_{\rho = 1}$.
	Differentiating the second equation in \eqref{eq_z-rho-invariance} with respect to \(\rho\) at \(t = 0\) and \(\rho = 1\) gives $R_{4} \left(\Theta_{\a}\right) w_{H} \left(0\right) = w_{H} \left(T_{\alpha}\right) - T_{\alpha} v \left(T_{\alpha}\right)$.
	Consequently, we have
	\begin{equation*}
		R_{4} \left(- \Theta_{\a}\right) \gamma_{1} \left(T_{\alpha}\right) w_{H} \left(0\right) - w_{H} \left(0\right)  
        = R_{4} \left(- \Theta_{\a}\right) \gamma_{1} \left(T_{\alpha}\right) \left(T_{\alpha} v \left(0\right)\right) = T_{\alpha} v \left(0\right) .
	\end{equation*}
	Hence, by \(\tilde{M} = R_{4} \big(- \Theta_{\a}\big) \gamma_{1} \left(T_{\alpha}\right)\), we have $\big(\tilde{M} - I_{4}\big)^{2} w_{H} \big(0\big) = \big(\tilde{M} - I_{4}\big) \big(T_{\alpha} v \left(0\right)\big) = 0$.
	Hence \(w_{H} \left(0\right)\) is a generalized eigenvector belonging to the eigenvalue \(1\) of \(\tilde{M}\).

	From \eqref{eq_symp-airings} and the first equation in \eqref{eq_z-rho-invariance}, we have
	\begin{equation}
		\label{eq_a-v-wH}
		\omega \left(v \left(0\right) , w_{H} \left(0\right)\right) = - \mathrm{d} H \left(w_{H} \left(0\right)\right) = - \frac{2 \alpha}{\alpha + 2} h_0 = : a > 0 ,
	\end{equation}
	since \(h_0 < 0\) and \(\alpha > 0\).  Hence, \(v \left(0\right)\) and \(w_{H} \left(0\right)\) are linearly independent.

	\textbf{(iii) Rotation invariance.}
	Consider \(x_{\beta} \left(t\right) = R_{4} \left(\beta\right) x \left(t + b \beta\right)\) where \(b = \frac{\left(2 - \alpha\right) \varpi_0}{2 \alpha h_0}\).
	Time translation invariance and rotation invariance of the system imply that \(x_{\beta} \left(t\right)\) is a family of solutions to \eqref{eq:KH} parameterized by \(\beta\).

	Let \(u_{\beta} \left(t\right) = \frac{\partial x_{\beta}}{\partial \beta} \vert_{\beta = 0} \left(t\right)\). Then
	by the same argument as in the previous step, \(u_{\beta} \left(t\right)\) is a solution to \eqref{linear kepler}.
	Differentiating \(x_{\beta} \left(t\right)\) at \(\beta = 0\) yields $u_{\beta} \left(0\right) = \mathbb{J}_{2} x \left(0\right) + b v \left(0\right)$,
	and \(\tilde{M} u_{\beta} \left(0\right) = u_{\beta} \left(0\right)\). Hence, \(u_{\beta} \left(0\right)\) is also an eigenvector belonging to the eigenvalue \(1\) of \(\tilde{M}\).

	By the definition of the angular momentum in \eqref{eq_angular-momentum}, we have $\nabla \varpi = \left(J_{2} z , - J_{2} Z\right) $ and $J_{4} \nabla \varpi = \mathbb{J}_{2} x$.
	Hence,
	\begin{equation}
		\label{eq_symp-angular-momentum}
		\omega \left(\mathbb{J}_{2} x \left(0\right) , w\right) = - \mathrm{d} \varpi \left(w\right)
	\end{equation}
	for every vector \(w\).  In particular, for \(x_{\rho} \left(t\right)\), we have
	\(\varpi \left(x_{\rho} \left(t\right)\right) = \rho^{\frac{\alpha - 2}{\alpha + 2}} \varpi\).
	Hence, we have
	\begin{equation}
		\label{eq_Jz-wH}
		\omega \left(\mathbb{J}_{2} x \left(0\right) , w_{H} \left(0\right)\right) = \frac{2 - \alpha}{\alpha + 2} \varpi_{0} .
	\end{equation}
	Combining \eqref{eq_a-v-wH}, \eqref{eq_Jz-wH} and the choice of \(b\), we have $\omega \left(u_{\beta} \left(0\right) , w_{H} \left(0\right)\right) = 0 $.

	\textbf{(iv) Radial action and the angular-momentum Jordan chain.}
	Now choose a smooth local family of solutions \(x_{\varpi} \left(t\right)\) on the fixed energy surface \(H \left(x_{\varpi} \left(t\right)\right) = h_0\), parameterized by its angular momentum \(\varpi\) and based at \(\varpi = \varpi_{0}\). 
	Since the orbit is non-circular, $\mathrm{d} H$ and $\mathrm{d} \varpi$ are independent. This means such a local family exists.
	Then
	\begin{equation}
		\label{eq_z-pi}
		R_4 \left(\Theta_{\a}(h_0,\varpi)\right) x_{\varpi} \left(t\right) = x_{\varpi} \left(t + T_{\alpha}(h_0,\varpi)\right) .
	\end{equation}

	Define \(w_{\varpi} \left(t\right) = \frac{\partial x_{\varpi}}{\partial \varpi} \vert_{\varpi = \varpi_{0}} \left(t\right) .\) Then by the same argument as for \(x_{\rho}\) and \(x_{s}\), \(w_{\varpi} \left(t\right)\) solves \eqref{linear kepler} and
	\begin{equation}
		\label{eq_w-pi-equ}
		w_{\varpi} \left(t\right) = \gamma_{1} \left(t\right) w_{\varpi} \left(0\right) , \quad \mathrm{d} H \left(w_{\varpi} \left(0\right)\right) = 0 , \quad \mathrm{d} \varpi \left(w_{\varpi} \left(0\right)\right) = 1 .
	\end{equation}
	Differentiating \eqref{eq_z-pi} in \(\varpi\) at \(\varpi = \varpi_{0}\), we have
	\begin{equation*}
		R_4 \left(\Theta_{\a}\right) w_{\varpi} \left(t\right) + \frac{\mathrm{d} \Theta_{\a}}{\mathrm{d} \varpi} \left(\varpi_{0}\right) A_{\alpha} \left(\varpi_{0}\right) x \left(t\right) = w_{\varpi} \left(t + T_{\alpha} \right) + \dot{x} \left(t + T_{\alpha} \right) \frac{\mathrm{d} T_{\alpha}}{\mathrm{d} \varpi} \left(\varpi_{0}\right) ,
	\end{equation*}
	where \(A_{\alpha} \left(\varpi\right) = \begin{pmatrix}
		R \left(\Theta_{\a} \right) J_{2} & O_{2}                                                    \\
		O_{2}                                                    & R \left(\Theta_{\a} \right) J_{2}
	\end{pmatrix}\).
	After multiplication by \(R_4 \left(- \Theta_{\a}\right)\) and evaluation at \(t = 0\),
	\begin{equation*}
		R_4 \left(- \Theta_{\a}\right) w_{\varpi} \left(T_{\alpha}\right) = w_{\varpi} \left(0\right) + \frac{\mathrm{d} \Theta_{\a}}{\mathrm{d} \varpi} \left(\varpi_{0}\right) \mathbb{J}_{2} x \left(0\right) - \frac{\mathrm{d} T_{\alpha}}{\mathrm{d} \varpi} \left(\varpi_{0}\right) R_4 \left(- \Theta_{\a}\right) v \left(T_{\alpha}\right) .
	\end{equation*}
	For the left hand term, by the first equation in \eqref{eq_w-pi-equ}, we have
	\begin{equation}
		\label{eq_dif-z-pi}
		\begin{aligned}
			R_4 \left(- \Theta_{\a}\right) \gamma_{1} \left(T_{\alpha}\right) w_{\varpi} \left(0\right) - w_{\varpi} \left(0\right) = & \frac{\mathrm{d} \Theta_{\a}}{\mathrm{d} \varpi} \left(\varpi_{0}\right) \left(\mathbb{J}_{2} x \left(0\right) + b v \left(0\right)\right)                                            \\
			                                                                                                                              & - \left(\frac{\mathrm{d} T_{\alpha}}{\mathrm{d} \varpi} \left(\varpi_{0}\right) + b \frac{\mathrm{d} \Theta_{\a}}{\mathrm{d} \varpi} \left(\varpi_{0}\right)\right) v \left(0\right) .
		\end{aligned}
	\end{equation}

	We claim that \(\frac{\mathrm{d} T_{\alpha}}{\mathrm{d} \varpi} \left(\varpi_{0}\right) + b \frac{\mathrm{d} \Theta_{\a}}{\mathrm{d} \varpi} \left(\varpi_{0}\right) = 0\).
	Indeed, for the energy and angular momentum parameters \(\left(h , \varpi\right)\) near \(\left(h_0 , \varpi_{0}\right)\), define the radial action by
	\begin{equation}
		\label{eq_radial-action}
		\mathcal{A} \left(h , \varpi\right) = 2 \int_{r_{\min}}^{r_{\max}} \sqrt{F \left(r ; h , \varpi\right)} \mathrm{d} r ,
	\end{equation}
	where \(r_{\min}\) and \(r_{\max}\) are the turning radii which are the simple roots of \(F \left(r ; h , \varpi\right) = 2 h - \frac{\varpi^{2}}{r^{2}} + \frac{2 \lambda_{\alpha}}{\alpha r^{\alpha}}\).
	So the implicit-function theorem implies they are smooth near $(h_0, \varpi_0)$. Write
	\begin{equation*}
		F \left(r ; h , \varpi\right) = \left(r - r_{\min}\right) \left(r_{\max} - r\right) G \left(r ; h , \varpi\right) ,
	\end{equation*}
	then $G$ is positive for $r\in [r_{\min}, r_{\max}]$.
	By the change of variable \(r = r_{\min} + \left(r_{\max} - r_{\min}\right) \sin^{2} \left(s\right)\) for \(s \in \left[0 , \frac{\pi}{2}\right]\), we have
	\begin{equation*}
		\mathcal{A} = 4 \left(r_{\max} - r_{\min}\right)^{2} \int_{0}^{\pi / 2} \sin^{2} s \cos^{2} s \sqrt{G \left(r \left(s\right) ; h , \varpi\right)} \, \mathrm{d} s .
	\end{equation*}
	This removes the singularities at the endpoints, and the integrand depends smoothly on parameters on a fixed interval. Thus \(\mathcal{A}\) is locally \(C^{2}\) in \(h\) and \(\varpi\).
	Therefore, by \eqref{eq_aspidal_angle_original}, differentiating \(\mathcal{A}\) under the integral sign yields
	\begin{equation*}
		\frac{\partial \mathcal{A}}{\partial h}      = 2 \int_{r_{\min}}^{r_{\max}} \frac{1}{\sqrt{F \left(r ; h , \varpi\right)}} \mathrm{d} r = T_{\alpha}  , \quad               
		\frac{\partial \mathcal{A}}{\partial \varpi} = - 2 \int_{r_{\min}}^{r_{\max}} \frac{\varpi}{r^{2} \sqrt{F \left(r ; h , \varpi\right)}} \mathrm{d} r = - \Theta_{\a}  .
	\end{equation*}
	Hence, the equality of the mixed partial derivatives of \(\mathcal{A}\) gives
	\begin{equation}
		\label{eq_dif-T-Theta}
		\begin{aligned}
			\frac{\partial T_{\alpha}}{\partial \varpi} &= \frac{\partial^{2} \mathcal{A}}{\partial \varpi \partial h} = - \frac{\partial \Theta_{\a}}{\partial h}.
		\end{aligned}
	\end{equation}
	Since the scaling in \eqref{eq_z-rho} does not affect the apsidal angle, we have $\Theta_{\a} \left(\rho^{\frac{2 \alpha}{\alpha + 2}} h , \rho^{\frac{\alpha - 2}{\alpha + 2}} \varpi\right) = \Theta_{\a} \left(h , \varpi\right) $ from \eqref{eq_z-rho-invariance}.
	Differentiating this equality in \(\rho\) at \(\rho = 1\) yields
	\begin{equation*}
		2 \alpha h \frac{\partial \Theta_{\a}}{\partial h} + \left(\alpha - 2\right) \varpi \frac{\partial \Theta_{\a}}{\partial \varpi} = 0 .
	\end{equation*}
	Hence, we have $\frac{\partial \Theta_{\a}}{\partial h} (h_0, \varpi_0) = b \frac{\partial \Theta_{\a}}{\partial \varpi} (h_0, \varpi_0)$ with \(b\) as in Step~1 (iii).
	So, we have proved the claim from \eqref{eq_dif-T-Theta}.

	From \eqref{eq_dif-z-pi}, we have
	\begin{equation*}
		\left(\tilde{M} - I_{4}\right) w_{\varpi} \left(0\right) = \frac{\mathrm{d} \Theta_{\a}}{\mathrm{d} \varpi} \left(\varpi_{0}\right) u_{\beta} \left(0\right) .
	\end{equation*}
	This means \(w_{\varpi} \left(0\right)\) is a generalized eigenvector belonging to the eigenvalue \(1\) for \(\alpha \ne 1\) and an eigenvector for \(\alpha = 1\).
	Moreover, \eqref{eq_symp-airings}, \eqref{eq_symp-angular-momentum} and \eqref{eq_w-pi-equ} yield
	\begin{equation*}
		\omega \left(u_{\beta} \left(0\right) , w_{\varpi} \left(0\right)\right) = - 1 \ne 0 .
	\end{equation*}

	\emph{Step 2: To construct a symplectic basis. }
	For convenience, write \(v = v(0)\), \(w_H = w_{H} \left(0\right)\), \(u = u_{\beta} \left(0\right)\) and \(w_{\varpi} = w_{\varpi} \left(0\right)\).
	Then we have
	\begin{equation}
		\label{eq_principal-pairings}
		\omega \left(v , w_{H}\right) = a > 0 , \quad \omega \left(u , w_{H}\right) = 0 , \quad \omega \left(v , w_{\varpi}\right) = 0 , \quad \omega \left(u , w_{\varpi}\right) = - 1 .
	\end{equation}
	Furthermore \(\omega \left(v , u\right) = 0\), because \(H\) and \(\varpi\) are first integrals in
	involution. The only remaining pairing is \(\omega \left(w_{H} , w_{\varpi}\right)\).
	Set $\hat{w}_{\varpi} = w_{\varpi} + \kappa v $, $\kappa = \omega \left(w_{H} , w_{\varpi}\right)/{a}$.
	Then $\omega \left(w_{H} , \hat{w}_{\varpi}\right) = 0$,
	while all the other pairings in \eqref{eq_principal-pairings} remain unchanged when we replace \(w_{\varpi}\) with \(\hat{w}_{\varpi}\).
	These relations show that \(v , w_{H} , u , \hat{w}_{\varpi}\) are linearly independent.
	Thus the planes $\text{span} \left\{v , w_{H}\right\}$ and $\text{span} \left\{u , \hat{w}_{\varpi}\right\}$
	are symplectic subspaces and symplectically orthogonal.

By suitably normalizing $v$, $w_H$, $u$, and $\hat{w}_{\varpi}$,
we obtain a symplectic basis $(e_1,e_2,f_1,f_2)$ of $\mathbb{R}^4$.
	In this basis, we have
	\begin{equation}
		\label{eq_normal-form}
		P^{- 1} \tilde{M} P = N_{1} \left(1 , 1\right) \diamond N_{1} \left(1 , - \text{sign} \left(\Theta_{\varpi}\right)\right),
	\end{equation}
	where $P= (e_1 \,\,  e_2 \,\, f_1 \,\, f_2)$ and $\Theta_{\varpi}=\partial_{\varpi}\Theta_{\a}(h_0,\varpi_0)$.

	\emph{Step 3: To give the normal form of \(\tilde{M}\).}
	In Theorem~\ref{thm:two-monotonicities}, we have considered the sign of \(\frac{\mathrm{d} \Theta_{\a}}{\mathrm{d} e}\).
	At fixed energy, \(e\) decreases with the angular momentum \(\varpi\), as noted in \cite{castelli2015} and proved in Lemma~\ref{lem:e-pi.alt-sign} below.

	For \(\Theta \left(h , \varpi\right)\), we have $\frac{\partial \Theta}{\partial \varpi} = 2 \frac{\partial \theta(\a,e)}{\partial e} \frac{\partial e}{\partial \varpi}$.
	Therefore, by Lemma~\ref{lem:e-pi.alt-sign} and \eqref{eq_e-monotonicity}, we have
	\begin{equation*}
		\text{sign} \left(\Theta_{\varpi}\right) = \begin{cases}
			1 ,   & \quad 0 < \alpha < 1 , \\
			0 ,   & \quad \alpha = 1 ,     \\
			- 1 , & \quad 1 < \alpha < 2 .
		\end{cases}
	\end{equation*}
	So \eqref{eq_normal-form} gives the normal form of \(\tilde{M}\).
	We have completed the proof of Proposition~\ref{thm:reduced-normal-form}.
\end{proof}
\begin{prop}
	\label{thm:reduced-normal-form 0}
	When \(\a=0\), there exists a symplectic matrix \(P\) such that \(P^{-1}\tilde{M}P=N_1(1,1)\diamond N_1(1,-1)\). 
\end{prop}
\begin{proof}
    For $\a=0$, the solution $x_\rho(t)=(Z(\rho t),\rho^{-1}z(\rho t))$ has energy $h_0-\lambda_0\log\rho$ and angular momentum $\rho^{-1}\varpi_0$. Thus $a=\lambda_0>0$ and $b=-\varpi_0/\lambda_0$ in Step~1 of the proof of Proposition~\ref{thm:reduced-normal-form}. Differentiating $\Theta_0(h_0-\lambda_0\log\rho,\rho^{-1}\varpi_0)=\Theta_0(h_0,\varpi_0)$ at $\rho=1$ gives $\partial_h\Theta_0=b\,\partial_{\varpi}\Theta_0$ at $(h_0,\varpi_0)$. The radial action argument applies with $F(r;h,\varpi)=2h-\varpi^2/r^2-2\lambda_0\log r$. The remaining steps proceed analogously.
\end{proof}

\begin{lem}[Eccentricity decreases with angular momentum at fixed energy]
	\label{lem:e-pi.alt-sign}
	Along a non-circular bounded family with fixed admissible energy \(h\) and \(\varpi>0\), we have
	\(\frac{\partial e}{\partial \varpi} < 0 .\)
\end{lem}

\begin{proof}
	The turning radii \(r_{\min}\) and \(r_{\max}\) solve \(F \left(r ; h , \varpi\right) = 0\). The unique critical radius of the effective potential
	is
	\(r_{\text{crit}} = \left(\varpi^{2} /\lambda_{\alpha}\right)^{1 / (2 - \alpha)} ,\)
	and \(r_{\min} < r_{\text{crit}} < r_{\max}\).
	Differentiating the two equations
	\(F \left(r_{\min} ; h , \varpi\right) = 0\) and \(F \left(r_{\max} ; h , \varpi\right) = 0\) at fixed \(h\) gives
	\begin{equation*}
		\begin{aligned}
			\frac{\partial r_{\min}}{\partial \varpi} = \frac{\varpi r_{\min}}{\varpi^{2} - \lambda_{\alpha} r_{\min}^{2 - \alpha}} , \qquad
			\frac{\partial r_{\max}}{\partial \varpi} = \frac{\varpi r_{\max}}{\varpi^{2} - \lambda_{\alpha} r_{\max}^{2 - \alpha}} .
		\end{aligned}
	\end{equation*}
	Since \(2 - \alpha > 0\), the denominator is positive at \(r_{\min}\) and negative at
	\(r_{\max}\). Thus $\frac{\partial r_{\min}}{\partial \varpi} > 0$ and $\frac{\partial r_{\max}}{\partial \varpi} < 0$.
	Differentiating \(e = \frac{r_{\max} - r_{\min}}{r_{\max} + r_{\min}}\) now gives
	\begin{equation*}
		\frac{\partial e}{\partial \varpi} = \frac{2 \left(r_{\min} \partial_{\varpi} r_{\max} - r_{\max} \partial_{\varpi} r_{\min}\right)}{\left(r_{\max} + r_{\min}\right)^{2}} < 0 .
	\end{equation*}
\end{proof}

The results in Proposition~\ref{thm:reduced-normal-form} and Proposition~\ref{thm:reduced-normal-form 0} are proved over one radial period and some inertial orbits may be closed. If $\Theta_\alpha/(2\pi)$ is rational, the inertial monodromy matrix over one minimal period is $\tilde M$ raised to the denominator of this ratio in lowest terms.
\begin{rem}
  At a circular orbit the turning radii coincide and $dH$ and $d\varpi$
 are linearly dependent. The two-parameter construction in
 Proposition~\ref{thm:reduced-normal-form} therefore breaks down. Over the limiting radial period, the reduced monodromy matrix is symplectically similar to
 $I_2\diamond N_1(1,1)$, as shown in \eqref{nf00}.
\end{rem}

\begin{rem}

	In the proof, we do not require the initial position $z(0)$ to be
at the pericentre. The initial point can be chosen arbitrarily along
the orbit, since the corresponding reduced monodromy matrices are
symplectically conjugate and hence have the same normal form.
\end{rem}

\begin{rem}

	At \(\alpha = 1\), the normal form of the monodromy matrix reduces to \(N_{1} \left(1 , 1\right) \diamond I_{2}\).  This agrees with the additional degeneracy of Kepler ellipses: the apsidal angle is independent of eccentricity or angular momentum, so the angular-momentum Jordan coefficient vanishes.
\end{rem}

Combining Propositions~\ref{thm:reduced-normal-form} and~\ref{thm:reduced-normal-form 0}, we obtain that for $\alpha \in [0,2)$ and $0<e<1$,
$\gamma_{0,e}^{\alpha}(\Theta_{\alpha}(e))$ has the following normal form:
\begin{equation}\label{nf0e}
    \begin{cases}
		N_1(1,1)\diamond N_1(1,-1), & \alpha\in [0,1), \\
		N_1(1,1) \diamond I_2, & \alpha=1, \\
		N_1(1,1)\diamond N_1(1,1), & \alpha\in(1,2).
	\end{cases}
\end{equation}

\begin{itemize}
	\item []\textbf{(C) The indices $i_{\omega}(\gamma_{0,e}^{\a})$ for $\omega\in \mathbb{U}$.}
\end{itemize}
\par From the path given in \eqref{path0,0} of case~(A), the Maslov-type index and the nullity of $\gamma_{0,0}^{\alpha}$ can now be computed directly: 
\begin{equation}\label{index00}
	i_{1}(\gamma_{0,0}^{\alpha})=0,\ \ \nu_{1}(\gamma_{0,0}^{\alpha})=3,\qquad \forall \a\in[0,2).
\end{equation}
By \eqref{nf00}, \eqref{index00} and the splitting numbers at $1$, $i_\omega(\gamma_{0,0}^{\a})=2$ for every $\omega\in\mathbb{U}\setminus\{1\}$. By \eqref{nf00} and \eqref{nf0e}, the endpoint remains $\omega$-nondegenerate for each such $\omega$ as $e$ varies. After rescaling the time interval, homotopy invariance gives $i_\omega(\gamma_{0,e}^{\a})=2$. Using the splitting numbers at $1$ in \eqref{nf0e}, we obtain for $0<e<1$
\begin{equation}\label{1index0e}
i_{1}(\gamma_{0,e}^{\a})=\begin{cases}
	1, & \alpha\in[0,1),\\
	0, & \alpha\in[1,2) ,
\end{cases}\qquad	\nu_{1}(\gamma_{0,e}^{\a})=\begin{cases}
		2, & \alpha\in[0,1)\cup (1,2),\\
		3, & \alpha=1 .
	\end{cases}
\end{equation}
By the properties of splitting numbers in \cite[Chapter 9]{long2002index}, for
$\omega\in\mathbb{U}\setminus\{1\}$ and $M=\gamma_{0,e}^{\a}(\Theta_{\alpha}(e))$ we obtain
\begin{equation}
	\begin{aligned}
		i_{\omega}(\gamma_{0,e}^{\a})&=i_1(\gamma_{0,e}^{\a})+S^{+}_M(1)-S^{-}_M(\omega) \\
		&=i_1(\gamma_{0,e}^{\a})+S^{+}_M(1),
	\end{aligned}
\end{equation}
combining \eqref{nf00}, \eqref{nf0e} and \eqref{1index0e}, for all $e\in[0,1)$ we obtain 
\begin{equation}\label{index0e}
i_{\omega}(\gamma_{0,e}^{\a})=2,\ \ \forall \alpha\in[0,2),\omega\in \mathbb{U}\setminus\{1\}.
\end{equation}

\subsection{The Boundary Segment $\{9\}\times[0,1)$}\label{9,e}
When $\beta=9$, which corresponds to the equal-mass case, we have
\begin{equation}
	A_{\a}(9,e)=-\frac{\mathrm{d} ^2}{\mathrm{d} \theta^2}I_2-2J_2\frac{\mathrm{d}}{\mathrm{d}\theta}+\frac{(\alpha+2)}{2}r^{2-\alpha}I_2.
\end{equation}

For $u=1/r$, the normalized equation $u''+u=u^{\a-1}$ gives $r^{2-\a}=u''/u+1$.
For any $x\in\overline D(\omega,\Theta_{\a}(e))$ and $\omega\in\mathbb{U}$, we have
\begin{equation*}
	(A_{\a}(9,e)x,x)_{L^2}
	= \int_{0}^{\Theta_{\a}(e)} \big|x'+J_{2}x\big|^2 \mathrm{d}\theta
	+ \int_{0}^{\Theta_{\a}(e)} \frac{u''}{u}|x|^2\,\mathrm{d}\theta+\frac{\a}{2}\int_{0}^{\Theta_{\a}(e)}r^{2-\a}|x|^2 \,\mathrm{d}\theta.
\end{equation*}
Let $a=\frac{u'}{u}$, which yields $\frac{u''}{u}=a'+a^2$. In view of the identity
\begin{equation*}
	\begin{aligned}
		\int_{0}^{\Theta_{\a}(e)}\left\langle x'+J_2x-ax,\;x'+J_2x-ax\right\rangle \mathrm{d}\theta
		&=\int_{0}^{\Theta_{\a}(e)} \big|x'+J_{2}x\big|^2 + a^2|x|^2+a'|x|^2 \,\mathrm{d}\theta\\
		&=\int_{0}^{\Theta_{\a}(e)} \big|x'+J_{2}x\big|^2 + \Big(\frac{u''}{u}\Big)|x|^2 \,\mathrm{d}\theta,
	\end{aligned}	
\end{equation*}
we finally obtain
\begin{equation}\label{equ:positive}
			(A_\a(9,e)x,x)_{L^2}=\int_{0}^{\Theta_{\a}(e)} \big|x'+J_2x-\frac{u'}{u}x\big|^2 \,\mathrm{d}\theta +\frac{\a}{2}\int_{0}^{\Theta_{\a}(e)}r^{2-\a}|x|^2\,\mathrm{d}\theta.
	\end{equation}

\begin{prop}\label{09positive}
Fix $e\in[0,1)$ and $\omega\in\mathbb{U}$. For each $\alpha\in[0,2)$,
consider the operator $A_{\alpha}(9,e)$ on its domain
$\overline{D}(\omega,\Theta_{\alpha}(e))$.
\begin{enumerate}
    \item[(i)] If $\alpha=0$, then $A_0(9,e)$ is positive semi-definite.
    Furthermore, $\ker(A_{0}(9,e))$ is nontrivial if $\omega=e^{\pm \sqrt{-1}\Theta_{0}(e)}$ and equals $\{0\}$ otherwise.

    \item[(ii)] If $0<\alpha<2$, then $A_{\alpha}(9,e)$ is
    positive definite.
\end{enumerate}
\end{prop}
\begin{proof}
(i)
When $\a=0$, we have
\begin{equation}
	(A_0(9,e)x,x)_{L^2}=\int_{0}^{\Theta_{0}(e)} \big|x'+J_2x-\frac{u'}{u}x\big|^2 \,\mathrm{d}\theta \geq0.
\end{equation}

To determine the kernel of $A_0(9,e)$, set $x=uy$. The substitution $x=uy$ reduces the equation to $y'+J_2y=0$, and hence
\[
    x(\theta)=u(\theta)\left[
        c_+e^{\sqrt{-1}\theta}\binom{1}{\sqrt{-1}}
        +c_-e^{-\sqrt{-1}\theta}\binom{1}{-\sqrt{-1}}
    \right], \qquad c_+,c_-\in\mathbb C.
\]
Since $u$ is $\Theta_0(e)$-periodic and $\Theta_0(e)\notin\pi\mathbb Z$,
the two solutions have distinct boundary multipliers
$e^{\sqrt{-1}\Theta_0(e)}$ and $e^{-\sqrt{-1}\Theta_0(e)}$. Hence, under the
$\omega$-boundary conditions, $\ker A_0(9,e)$ is one-dimensional
over $\mathbb C$ if $\omega=e^{\pm \sqrt{-1}\Theta_0(e)}$ and is trivial otherwise.

(ii) It follows immediately from \eqref{equ:positive}.
\end{proof}

When $\a=0$, it follows from Proposition~\ref{09positive} (i) that the operator $A_0(9,e)$ is positive semi-definite. For $x=R(-\theta)y$, the equation $A_0(9,e)x=0$ becomes $-y''+(u''/u)y=0$, with scalar solutions $u$ and $u\int_0^\theta u(s)^{-2}\,\mathrm{d}s$. Since $u$ is periodic and the integral increases by a positive constant over each period, the matrix $\gamma_{9,e}^{\alpha}(\Theta_{0}(e))$ has the eigenvalues $e^{\pm \sqrt{-1}\Theta_{0}(e)}$ lying on the unit circle, each with algebraic multiplicity $2$ and geometric multiplicity $1$. In this case, for all $e\in[0,1)$ and $\omega\in\mathbb{U}$
\begin{equation}\label{index09e}
	i_{\omega}(\gamma_{9,e}^{\alpha})=0,\qquad\nu_{\omega}(\gamma_{9,e}^{\alpha})=\begin{cases}
		1, & \omega=e^{\pm \sqrt{-1}\Theta_{0}(e)},\\
		0, & \omega\in\mathbb{U}\setminus \{e^{\pm \sqrt{-1}\Theta_{0}(e)}\}.
	\end{cases}
\end{equation}

When $\a\in(0,2)$, it follows from Proposition~\ref{09positive} (ii) that the operator $A_{\a}(9,e)$ is strictly positive definite for all $e\in[0,1)$ and $\omega\in\mathbb{U}$. Thus the matrix $\gamma_{9,e}^{\alpha}(\Theta_{\a}(e))$ has no eigenvalues on the unit circle. In this case, for all $e\in[0,1)$ and $\omega\in\mathbb{U}$
\begin{equation}\label{index9e}
	i_{\omega}(\gamma_{9,e}^{\alpha})=0,\ \ \nu_{\omega}(\gamma_{9,e}^{\alpha})=0.
\end{equation}
In particular, in the case $\a=1$, the result in \cite[Section 3.2]{hu2014linear} implies that the matrix $\gamma_{9,e}^{1}(2\pi)$ possesses a pair of double positive real hyperbolic eigenvalues.

\subsection{The Boundary Segment $[0,9]\times \{0\}$}\label{sec:e=0}

In this case, the essential part \eqref{redeq3} becomes a differential equation with constant coefficients, where
\begin{equation}
	B_{\a}=\begin{pmatrix}
		1&0&0&1\\0&1&-1&0\\0&-1&-\frac{\alpha}{2}-\frac{\alpha+2}{6}\sqrt{9-\beta}&0\\1&0&0&-\frac{\alpha}{2}+\frac{\alpha+2}{6}\sqrt{9-\beta}
	\end{pmatrix}.
\end{equation}
The eigenvalues of $JB_{\a}$ are given by
\begin{align}
	\mu_{1,\a}^\pm &:= \pm \sqrt{-1}\sqrt{\frac{1}{2}(2-\a) - \frac{1}{2}\sqrt{(\alpha-2)^2 - \frac{\beta}{9}(\alpha+2)^2}}, \\
	\mu_{2,\a}^\pm &:= \pm \sqrt{-1}\sqrt{\frac{1}{2}(2-\a) + \frac{1}{2}\sqrt{(\alpha-2)^2 - \frac{\beta}{9}(\alpha+2)^2}}.
\end{align}

 For $\alpha=1$, the case $e=0$ has been studied in detail in  \cite[Section 3.3]{hu2014linear}. For $0\leq\alpha<2$,
Barutello, Jadanza, and Portaluri~\cite{barutelloMorseIndexLinear2016}
determined the stability boundary in the $(\alpha,\beta)$-plane and computed the Morse indices of the Lagrangian circular orbit and its iterates. Following the approach of Hu, Long, and Sun, we obtain the following results for the essential part of the linearized system for each fixed $\alpha\in[0,2)$.

\begin{itemize}
	\item []\textbf{(A) The Eigenvalues of $\gamma_{\beta,0}^{\alpha}(\Theta_{\alpha}(0))$ for $\beta\in[0,9]$.}
\end{itemize}
\par Recall that $\Theta_{\alpha}(0)=\frac{2\pi}{\sqrt{2-\a}}$. When $\b\in[0,\b_{\a}]$, we get the four characteristic multipliers of the matrix $\gamma_{\beta,0}^{\alpha}\big(\frac{2\pi}{\sqrt{2-\a}}\big)$
\begin{equation}\label{chara circle}
	\rho_{i,\a} ^{\pm}(\b)=e^{\frac{2\pi}{\sqrt{2-\a}}\mu_{i,\a}^{\pm}}=e^{\pm 2\pi \sqrt{-1}\theta_{i,\a}(\b)},\ \ \text{for}\ i=1,2,
\end{equation}
where 
\begin{equation}
	\theta_{1,\a}(\b)=\sqrt{\frac{1}{2}\big(1-\sqrt{1-\b/\b_{\a}}\big)},\ \ \theta_{2,\a}(\b)=\sqrt{\frac{1}{2}\big(1+\sqrt{1-\b/\b_{\a}}\big)},
\end{equation}
with $\b_{\a}=9\frac{(\a-2)^2}{(\a+2)^2}$.

When $\b\in(\b_{\a},9]$, the four characteristic multipliers of the matrix $\gamma_{\beta,0}^{\alpha}\big(\frac{2\pi}{\sqrt{2-\a}}\big)$ are given by 
\begin{equation}\label{chara}
	\rho_{\pm,\pm} = e^{\pm\pi\sqrt{\sqrt{\b/\b_{\a}}-1} }e^{\pm\pi\sqrt{-1}\sqrt{\sqrt{\b/\b_{\a}}+1}} .
\end{equation}

In particular, we obtain the following results:

When $\b=0$, the matrix $\gamma_{\beta,0}^{\alpha}(\frac{2\pi}{\sqrt{2-\a}})$ reduces to \eqref{nf00}, so the eigenvalue $1$ has algebraic multiplicity $4$.

When $\b\in(0,\frac{3}{4}\b_{\a})$, as $\b$ increases from 0 to $\frac{3}{4}\b_{\a}$, the angle $\theta_{1,\a}(\beta)$ increases strictly from $0$ to $\tfrac12$, so $\rho_{1,\a}^+(\beta)$ runs counterclockwise along $\mathbb{U}$ from $1$ to $-1$, while $\rho_{1,\a}^-(\beta)$ runs clockwise from $1$ to $-1$.
Meanwhile, the angle $\theta_{2,\a}(\beta)$ decreases strictly from $1$ to $\tfrac{\sqrt3}{2}$, so $\rho_{2,\a}^+(\beta)$ runs clockwise along $\mathbb{U}$ from $1$ to $e^{\sqrt{-1}\,\sqrt{3}\pi}$, while $\rho_{2,\a}^-(\beta)$ runs counterclockwise from $1$ to $e^{-\sqrt{-1}\,\sqrt{3}\pi}$. Thus we obtain $\sigma(\gamma_{\beta,0}^{\alpha}(\Theta_{\alpha}(0)))\subset \mathbb{U}\setminus \mathbb{R}$ for all $\b\in(0,\frac{3}{4}\b_{\a})$.

When $\b=\frac{3}{4}\b_{\a}$, we have $\rho_{1,\a}^{\pm}=-1$ and $\rho_{2,\a}^{\pm}=e^{\pm \sqrt{-1}\sqrt{3}\pi}$.

When $\b\in(\frac{3}{4}\b_{\a},\b_{\a})$, as $\b$ increases from $\frac{3}{4}\b_{\a}$ to $\b_{\a}$, the angle $\theta_{1,\a}(\beta)$ increases strictly from $\tfrac12$ to $\frac{\sqrt{2}}{2}$, so $\rho_{1,\a}^+(\beta)$ runs counterclockwise along $\mathbb{U}$ from $-1$ to $e^{\sqrt{-1}\,\sqrt{2}\pi}$, while $\rho_{1,\a}^-(\beta)$ runs clockwise from $-1$ to $e^{-\sqrt{-1}\,\sqrt{2}\pi}$. Meanwhile, the angle $\theta_{2,\a}(\beta)$ decreases strictly from $\frac{\sqrt{3}}{2}$ to $\frac{\sqrt{2}}{2}$, so $\rho_{2,\a}^+(\beta)$ runs clockwise along $\mathbb{U}$ from $e^{\sqrt{-1}\,\sqrt{3}\pi}$ to $e^{\sqrt{-1}\,\sqrt{2}\pi}$, while $\rho_{2,\a}^-(\beta)$ runs counterclockwise from $e^{-\sqrt{-1}\,\sqrt{3}\pi}$ to $e^{-\sqrt{-1}\,\sqrt{2}\pi}$. Thus we obtain $\sigma(\gamma_{\beta,0}^{\alpha}(\Theta_{\alpha}(0)))\subset \mathbb{U}\setminus \mathbb{R}$ for all $\b\in(\frac{3}{4}\b_{\a},\b_{\a})$.

When $\b=\b_{\a}$, we have double eigenvalues $\rho_{1,\a}^{\pm}(\b_{\a})=\rho_{2,\a}^{\pm}(\b_{\a})=e^{\pm \sqrt{-1}\sqrt{2}\pi}$. 

When $\b\in(\b_{\a},9)$, this case occurs only for $\a\in(0,2)$. By \eqref{chara}, the four characteristic multipliers of $\gamma_{\beta,0}^{\alpha}(\Theta_{\alpha}(0))$ satisfy $\sigma(\gamma_{\beta,0}^{\alpha}(\Theta_{\alpha}(0)))\subset \mathbb{C}\setminus \mathbb{U}$ for all $\b\in(\b_{\a},9)$.

When $\b=9$, let $A=\{2-\frac{4}{k^2}|k\in\mathbb{Z}^{+}\setminus\{1\}\}$. By \eqref{chara}, if $\a\in A$,  we get two double characteristic multipliers of $\gamma_{\beta,0}^{\alpha}(\Theta_{\alpha}(0))$ given by $\rho_{\pm,\pm}=(-1)^{k}e^{\pm \sqrt{k^2-2}\pi}\in \mathbb{R}$. And if $\a\in(0,2)\setminus A$, then $\sigma(\gamma_{\beta,0}^{\alpha}(\Theta_{\alpha}(0)))\subset \mathbb{C}\setminus (\mathbb{U}\cup \mathbb{R})$.

\begin{itemize}
	\item []\textbf{(B) Normal forms of $\gamma_{\beta,0}^{\alpha}(\Theta_{\alpha}(0))$ for $\beta\in[0,9]$.}
\end{itemize}
\par From the analysis in case~(A), the matrix $\gamma_{\beta,0}^{\alpha}(\frac{2\pi}{\sqrt{2-\a}})$ has no eigenvalues $\pm 1$ when $\b\in (\frac{3}{4}\b_{\a},9]$. Moreover, after crossing the Krein collision point $\b=\b_{\a}$, it is hyperbolic when $\b\in (\b_{\a},9]$. Therefore we have 
\begin{equation}\label{homo}
	\gamma_{\beta,0}^{\alpha}\sim_{\pm1} \gamma_{\beta_0,0}^{\alpha},\ \ \forall\b\in[\b_{\a},9]\ \text{and}\ \b_0\in(\frac{3}{4}\b_{\a},\b_{\a}).
\end{equation}

 As in \cite{hu2014linear}, we construct a family of continuous curves $f_{\b}^{\a}(\theta)$ in $\Sp(4)$ for $\b\in[0,\b_{\a})$ and $\theta\in[0,\frac{2\pi}{\sqrt{2-\a}}]$ satisfying $f_{\b}^{\a}(0)=I_4$ such that $\gamma_{\beta,0}^{\alpha} \sim_{\pm1} f_{\b}^{\a}$ for all $\b\in[0,\b_{\a})$, and $\gamma_{\beta,0}^{\alpha}(\frac{2\pi}{\sqrt{2-\a}}) \approx f_{\b}^{\a}(\frac{2\pi}{\sqrt{2-\a}})$. After that we shall study the normal forms of $\gamma_{\beta,0}^{\alpha}(\frac{2\pi}{\sqrt{2-\a}})$ for $\b\in[\b_{\a},9]$.

(i) Normal forms of $\gamma_{\beta,0}^{\alpha}(\frac{2\pi}{\sqrt{2-\a}})$ when $\beta\in[0,\frac{3}{4}\b_{\a}]$.

We split $f_{\b}^{\a}$ into a symplectic sum of two $\mathrm{Sp}(2)$-paths:
\begin{equation}\label{sum}
	f_{\b}^{\a}=f_\b^{\a,+}\diamond f_\b^{\a,-},\quad f_\b^{\a,\pm}\in\mathrm{Sp}(2).
\end{equation}
Using the cylindrical coordinate representation of $\mathrm{Sp}(2)$ \cite[p.~48-50]{long2002index},
let
\begin{equation}\label{eq:3.18}
	M_0 = D(2)R\big(2\pi-\arcsin(3/5)\big)
	=\begin{pmatrix}
		8/5 & 6/5\\
		-3/10 & 2/5
	\end{pmatrix}.
\end{equation}
Then $M_0\approx N_1(1,1)$. By \eqref{nf00} and our discussions in case~(A), we define
\begin{equation}\label{eq:3.19}
	f_0^{\a,+}(\frac{2\pi}{\sqrt{2-\a}})=I_2,\quad\text{and}\quad f_0^{\a,-}(\frac{2\pi}{\sqrt{2-\a}})=M_0.
\end{equation}
For the path $f_{\b}^{\a,-}$, choose $\beta_1\in(0,\frac34\b_{\a})$ such that $\theta_{2,\a}(\beta_1)=9/10$. As a preliminary interpolation, set
\begin{equation}
	f_{\b}^{\a,-}(\frac{2\pi}{\sqrt{2-\a}})
	= D\left(2-\frac{\beta}{\beta_1}\right)
	R\big((2\pi-\arcsin(3/5))\left(1-\b/\b_1\right)
	+\frac{\beta}{\b_1}\frac{9\pi}{5}\big),\quad \text{for } \beta\in[0,\beta_1],
\end{equation}
and
\begin{equation}\label{eq:3.22}
f_{\b}^{\a,-}(\frac{2\pi}{\sqrt{2-\a}})
	= R\left(
	\sqrt{3}\pi - \frac{\frac{3}{4}\b_{\a}-\beta}{\frac{3}{4}\b_{\a}-\beta_1}\left(\sqrt{3}-\frac{9}{5}\right)\pi
	\right),\quad \text{for } \beta\in[\beta_1,\frac{3}{4}\b_{\a}].
\end{equation}
For the path $f_{\b}^{\a,+}$, it follows from Corollary \ref{index 1 decreas} that for fixed $e\in[0,1)$ the index $i_1(\gamma_{\beta,e}^{\a})$ is non-increasing as $\b$ increases from 0 to 9; accordingly, the preliminary interpolation for $f_{\b}^{\a,+}$ is as follows: 
\begin{equation}
	f_{\b}^{\a,+}(\frac{2\pi}{\sqrt{2-\a}})=R\big(2\pi-\frac{4}{3}\b^{-1}_{\a}\pi\b\big),\ \ \text{for}\ \b\in[0,\frac{3}{4}\b_{\a}].
\end{equation}

To match \eqref{chara circle}, we now adjust the rotation angles. For $0<\beta<\b_\a$ and $JB_\a v=\mu_{i,\a}^{+}v$ with $|v_3|^2+|v_4|^2=1$, direct calculation gives
\[
 -\sqrt{-1}\,\bar v^TJ_4v
 =\frac{2(2-\a)^{3/2}\theta_{i,\a}(2\theta_{i,\a}^2-1)}
 {2(2-\a)\theta_{i,\a}^2+\a+2}.
\]
The sign is negative for $i=1$ and positive for $i=2$. Thus, for $\beta\in[0,\frac34\b_\a]$, take the angle of $f_\b^{\a,+}$ to be $2\pi(1-\theta_{1,\a})$. For $f_\b^{\a,-}$ retain the diagonal factor and choose the angle in $(\pi,2\pi)$ so that the trace of the product is $2\cos(2\pi\theta_{2,\a})$. On $[\beta_1,\frac34\b_\a]$ this angle is $2\pi\theta_{2,\a}$. With these adjustments we have
\begin{equation}\label{path homo}
	f_\b ^{\a}(\frac{2\pi}{\sqrt{2-\a}})=f_\b^{\a,+}(\frac{2\pi}{\sqrt{2-\a}})\diamond f_\b^{\a,-}(\frac{2\pi}{\sqrt{2-\a}})\approx \gamma_{\beta,0}^{\alpha}(\frac{2\pi}{\sqrt{2-\a}}).
\end{equation}

Especially when $\beta=\frac{3}{4}\b_{\a}$, we have
\begin{equation}
	f_\b ^{\a}(\frac{2\pi}{\sqrt{2-\a}}) = -I_2\diamond R(\sqrt{3}\pi).
\end{equation}

(ii) Normal forms of $\gamma_{\beta,0}^{\alpha}(\frac{2\pi}{\sqrt{2-\a}})$ when $\beta\in[\frac{3}{4}\b_{\a},\b_{\a})$.

For $\beta\in[\frac{3}{4}\b_{\a},\b_{\a})$, following case~(A), we first interpolate the angles as follows
\begin{align}
	f_\b^{\a,+}(\frac{2\pi}{\sqrt{2-\a}}) &= R\big(4\b^{-1}_{\a}(1-\sqrt{2})\pi\beta + (3\sqrt{2}-2)\pi\big),\\
	f_\b^{\a,-}(\frac{2\pi}{\sqrt{2-\a}}) &= R\big(4\b^{-1}_{\a}(\sqrt{2}-\sqrt{3})\pi\beta + (4\sqrt{3}-3\sqrt{2})\pi\big).
\end{align}
Replacing the two interpolated angles by $2\pi(1-\theta_{1,\a})$ and $2\pi\theta_{2,\a}$, respectively, we again obtain \eqref{path homo}.
For $0<\beta<\b_\a$, take $f_\b^{\a,+}$ and $f_\b^{\a,-}$ to be symplectic conjugates of the rotation paths with angles $2\pi(1-\theta_{1,\a})\theta/\Theta_\a(0)$ and $2\pi(\theta_{2,\a}-1)\theta/\Theta_\a(0)$, respectively, with the prescribed endpoints. Relative to the two rotations of the original system, these paths add and subtract one full turn, so their symplectic sum is homotopic to $\gamma_{\beta,0}^{\alpha}$ up to symplectic conjugacy. At $\beta=0$ use the full positive rotation and $I_2+\frac{\theta}{\Theta_\a(0)}(M_0-I_2)$, which, by \eqref{path0,0}, give the same homotopy class up to conjugacy.

(iii) The normal form of $\gamma_{\beta,0}^{\alpha}(\frac{2\pi}{\sqrt{2-\a}})$ when $\beta=\b_{\a}$.
\par By case~A, $\beta=\b_{\a}$ is the Krein collision point of the matrix path $\gamma_{\beta,0}^{\alpha}(\frac{2\pi}{\sqrt{2-\a}})$ for $\b\in[0,9]$ with $\sigma(\gamma_{\beta_{\a},0}^{\alpha}(\frac{2\pi}{\sqrt{2-\a}}))=\{\omega_0,\overline{\omega}_0,\omega_0,\overline{\omega}_0\}$ for $\omega_0=e^{\sqrt{-1}\sqrt{2}\pi}$. By Proposition~\ref{omega deg} (ii) below, the total $\omega_0$-degenerate multiplicity on $[0,9]$ is $2$, including the endpoint $\beta=9$ when $\a=0$. By \eqref{chara circle}, $\rho_{1,\a}^{-}(\beta)=\omega_0$ at exactly one $\beta\in(0,\frac34\b_\a)$, with multiplicity $1$. Hence $\nu_{\omega_0}(\gamma_{\beta_{\a},0}^{\alpha}(\frac{2\pi}{\sqrt{2-\a}}))=1$. Then we obtain
\begin{equation}
	\gamma_{\beta_{\a},0}^{\alpha}(\frac{2\pi}{\sqrt{2-\a}})\approx N_2(\omega_0,b)=\begin{pmatrix}
		R(\sqrt{2}\pi) & b \\ 0 & R(\sqrt{2}\pi),
	\end{pmatrix}\ \ \text{with}\ b=\begin{pmatrix}
	b_1 &b_2 \\b_3 & b_4
\end{pmatrix},
\end{equation}
satisfying $b_2-b_3\neq0$.

(iv)Normal forms of $\gamma_{\beta,0}^{\alpha}(\frac{2\pi}{\sqrt{2-\a}})$ when $\beta\in(\b_{\a},9)$.
\par In this case, by case (A), we have
\begin{equation}\label{nf90}
	\gamma_{\beta,0}^{\alpha}(\frac{2\pi}{\sqrt{2-\a}})\approx \begin{pmatrix}
		e^{\pi\sqrt{\sqrt{\b/\b_{\a}}-1}}R\Bigg(\pi\sqrt{\sqrt{\b/\b_{\a}}+1}\Bigg) & b \\ 0 & e^{-\pi\sqrt{\sqrt{\b/\b_{\a}}-1}}R\Bigg(\pi\sqrt{\sqrt{\b/\b_{\a}}+1}\Bigg)
	\end{pmatrix},
\end{equation}
for some matrix $b=b(\b)$. The monodromy matrix is hyperbolic throughout this interval. By \eqref{chara}, it is CS-hyperbolic except at $\beta=(k^2-1)^2\b_\a$ with $k\in\mathbb{Z}^+$, $k\geq2$. At each such point in the interval the two real multipliers $(-1)^k e^{\pm\pi\sqrt{k^2-2}}$ each have algebraic multiplicity $2$.

(v)The normal form of $\gamma_{\beta,0}^{\alpha}(\frac{2\pi}{\sqrt{2-\a}})$ when $\beta=9$.
\par Recall from part (A) that $A=\{2-\frac{4}{k^2}|k\in\mathbb{Z}^{+}\setminus\{1\}\}$. When $\a\in A$, we have
\begin{equation}
	\gamma_{\beta,0}^{\alpha}(\frac{2\pi}{\sqrt{2-\a}})\approx D((-1)^{k}e^{ \sqrt{k^2-2}\pi})\diamond D((-1)^{k}e^{ \sqrt{k^2-2}\pi}).
\end{equation}
And when $\a\in (0,2)\setminus A$, the normal form of $\gamma_{\beta,0}^{\alpha}(\frac{2\pi}{\sqrt{2-\a}})$ is similar to \eqref{nf90}, which is CS-hyperbolic.

\begin{itemize}
	\item []\textbf{(C) Indices of $\gamma_{\beta,0}^{\alpha}(\Theta_{\alpha}(0))$ for $\beta\in[0,9]$.}
\end{itemize}
\par From the above discussion, for any $\a\in[0,2)$ we have
\begin{align}
	i_1(f_\b^{\a,+}) &= 1, \forall \beta\in[0,\beta_{\alpha}),\quad 
	\nu_1(f_\b^{\a,+}) =
	\begin{cases}
		2, & \text{if } \beta=0,\\
		0, & \text{if } \beta\in(0,\beta_{\alpha}),
	\end{cases}
\\
	i_1(f_\b^{\a,-}) &= -1, \forall \beta\in[0,\beta_{\alpha}),\quad 
	\nu_1(f_\b^{\a,-}) =
	\begin{cases}
		1, & \text{if } \beta=0,\\
		0, & \text{if } \beta\in(0,\beta_{\alpha}).
	\end{cases}
\end{align}
Therefore by \eqref{homo} and \eqref{sum} we obtain
\begin{align}
	i_1(\gamma_{\beta,0}^{\alpha}) &= 0, \forall \beta\in[0,9], \quad
	\nu_1(\gamma_{\beta,0}^{\alpha}) =
	\begin{cases}
		3, & \text{if } \beta=0,\\
		0, & \text{if } \beta\in(0,9].
	\end{cases}
\end{align}
Similarly, from the two paths chosen above, we obtain the $-1$-indices
\begin{align}
	i_{-1}(f_\b^{\a,+})&=
\begin{cases}
	2, & \text{if } \beta\in[0,\frac{3}{4}\b_{\a}),\\[4pt]
	0, & \text{if } \beta\in[\frac{3}{4}\b_{\a},\beta_{\alpha}),
\end{cases}\quad
\nu_{-1}(f_\b^{\a,+})=
\begin{cases}
	0, & \text{if } \beta\in[0,\beta_{\alpha})\setminus\{\frac{3}{4}\b_{\a}\},\\[4pt]
	2, & \text{if } \beta=\frac{3}{4}\b_{\a}.
\end{cases}
\end{align}
\begin{equation}
    i_{-1}(f_\b^{\a,-})=0,\qquad \nu_{-1}(f_\b^{\a,-})=0,\quad \text{if } \beta\in[0,\beta_{\alpha}).
\end{equation}
Therefore by \eqref{homo}, \eqref{sum}, we get
\begin{align}
	i_{-1}(\gamma_{\beta,0}^{\alpha})&=
\begin{cases}
	2, & \text{if } \beta\in[0,\frac{3}{4}\b_{\a}),\\[4pt]
	0, & \text{if } \beta\in[\frac{3}{4}\b_{\a},9],
\end{cases}\quad
\nu_{-1}(\gamma_{\beta,0}^{\alpha})=
\begin{cases}
	0, & \text{if } \beta\in[0,9]\setminus\{\frac{3}{4}\b_{\a}\},\\[4pt]
	2, & \text{if } \beta=\frac{3}{4}\b_{\a}.
\end{cases}
\end{align}
The other $\omega$-indices of $\gamma_{\beta,0}^{\alpha}$ can be computed similarly.

    \section{Index and Degenerate Curves}\label{sec:index and deg}
\subsection{Non‑increasing Behavior of the Index in $\b\in[0,9]$}
\par Recall that for $\a\in[0,2)$ and $(\b,e)\in[0,9)\times[0,1)$, $A_\alpha(\beta,e)=-\frac{\mathrm{d} ^2}{\mathrm{d} \theta^2}I_2-2J_2\frac{\mathrm{d}}{\mathrm{d}\theta}+(\alpha+2)r^{2-\alpha}K_{\beta}$. Let $\bar A_\alpha(\beta,e)=\frac{A_\alpha(\beta,e)}{\sqrt{9-\b}}$, $N=\bigl(\begin{smallmatrix}
		1&0\\0&-1
\end{smallmatrix}\bigr)$, then we can rewrite $A_\alpha(\beta,e)$ as follows
\begin{equation}\label{rewrite}
	\begin{aligned}
	A_\alpha(\beta,e)&=\sqrt{9-\b}\left(\frac{A_\alpha(9,e)}{\sqrt{9-\b}}+\frac{(\a+2)r^{2-\a}}{6}N\right)=\sqrt{9-\b}\bar A_\alpha(\beta,e).
\end{aligned}	
\end{equation}
Therefore,
\begin{equation}
	\phi_{\omega}(A_\alpha(\beta,e))=\phi_{\omega}(\bar A_\alpha(\beta,e)),\ \ \nu_{\omega}(A_\alpha(\beta,e))=\nu_{\omega}(\bar A_\alpha(\beta,e)).
\end{equation}

From the non‑negativity of the operator $A_\alpha(9,e)$ established in Section~\ref{9,e}, we draw the following conclusion:
\begin{lem}\label{operator increas}
	\begin{enumerate}
	    \item[(i)] For each fixed $\alpha\in[0,2)$ and $e\in[0,1)$, the operator $\bar A_\a(\beta,e)$ is increasing with respect to $\b\in[0,9)$ for any fixed $\omega\in\mathbb{U}$. Especially
	\begin{equation}\label{diff b}
		\frac{\partial}{\partial \b}\bar A_\alpha(\beta,e)|_{\b=\b_0}=\frac{1}{2(9-\b_0)^{3/2}} A_\alpha(9,e).
	\end{equation}

\item[(ii)] For every eigenvalue $\lambda_{\a}(\beta_0)=0$ of $\bar{A}_{\a}(\beta_0,e_0)$ with $\omega\in\mathbb{U}$ for some $(\b_0,e_0)\in[0,9)\times[0,1)$, there holds
\begin{equation}\label{chara diff}
	\frac{d}{d\beta}\lambda_{\a}(\b)|_{\beta=\beta_0}
		>0, \ \  \a\in[0,2). 
\end{equation}
	\end{enumerate}
\end{lem}
\begin{proof}
	This proof is similar to \cite[Lemma 4.4]{hu2014linear}.
	
	(i) Since $r$ is independent of $\b$, direct differentiation yields \eqref{diff b}. When $\a=0$, the operator $A_0(9,e)$ is positive semi-definite by Proposition~\ref{09positive} (i); for $\a\in(0,2)$, $A_\a(9,e)$ is strictly positive by Proposition~\ref{09positive} (ii). This completes the proof of (i). In particular, for $\a\in(0,2)$, the operator $\bar A_\a(\beta,e)$ is strictly increasing with respect to $\b$.
	
	(ii) Fix $\a\in[0,2)$ and $e_0\in[0,1)$. Consider any normalized analytic eigenvector branch $x_\a(\b)$ whose eigenvalue vanishes at $\b_0$, so that
	\begin{equation}\label{kernel vector}
		\bar{A}_{\a}(\beta_0,e_0)x_\a(\b_0) = 0. 
	\end{equation}	
	Such branches exist by Kato \cite[p.~387]{katoPerturbationTheoryLinear1995}, since $\bar{A}_{\a}(\beta,e_0)$ is an analytic family of self-adjoint operators on $\overline{D}(\omega,\Theta_{\alpha}(e_0))$. For sufficiently small $|\beta-\beta_0|$, we have
\begin{equation}\label{kato}
		\bar{A}_{\a}(\beta,e_0)x_\a(\b) = \lambda_\a(\b) x_\a(\b), 
\end{equation}
where $\lambda_\a(\b_0)=0$. Taking the inner product with $x_\a(\b)$ on both sides of \eqref{kato} and then differentiating it with respect to $\beta$ at $\beta_0$, we get
\begin{align*}
		\frac{\partial}{\partial\beta}\lambda_\a(\beta)|_{\beta=\beta_0}
		&=\left\langle\left.\bigl(\partial_\beta\bar{A}_{\a}(\beta,e_0)\bigr)x_\a(\b),x_\a(\b)\right\rangle\right|_{\beta=\beta_0}+2\operatorname{Re}\left\langle\left.\bar{A}_{\a}(\beta,e_0)x_\a(\b),\frac{\partial}{\partial\beta}x_\a(\b)\right\rangle\right|_{\beta=\beta_0}\\
		&= \frac{1}{2(9-\beta_0)^{3/2}}\big\langle A_\a(9,e_0)x_\a(\b_0),x_\a(\b_0)\big\rangle .
\end{align*}
When $\a=0$, suppose that $x_0(\b_0)\in\ker A_0(9,e_0)$ with $x_0(\b_0)\neq 0$. Combining \eqref{rewrite} and \eqref{kernel vector} yields $Nx_0(\b_0)=0$, a contradiction. Hence, for all $\a\in[0,2)$, $\big\langle A_\a(9,e_0)x_\a(\b_0),x_\a(\b_0)\big\rangle>0$, which proves \eqref{chara diff}. 
\end{proof}

This leads to the following corollary.
\begin{cor}\label{index omega decreas}
	For every fixed $\a\in[0,2)$, $e\in[0,1)$, and $\omega\in \mathbb{U}$, the index function $\phi_\omega(A_\a(\beta,e))$ and consequently $i_\omega(\gamma_{\beta,e}^{\alpha})$ are non-increasing in $\beta\in[0,9]$. When $\omega\in \mathbb{U}\setminus\{1\}$, both decrease from $2$ to $0$.
\end{cor}
\begin{proof}
	For $0\leq\b_1<\b_2<9$, Lemma~\ref{operator increas} (i) and the min--max principle imply that each eigenvalue of $\bar A_\a(\b_1,e)$, counted in nondecreasing order with multiplicity, is at most the corresponding eigenvalue of $\bar A_\a(\b_2,e)$. Therefore $i_\omega(\gamma_{\beta,e}^{\alpha})$ is non-increasing in $\beta\in[0,9)$. The endpoint value at $\beta=9$ and the second claim follow from \eqref{index0e}, \eqref{index09e} and \eqref{index9e}.
\end{proof}

\begin{cor}\label{index 1 decreas}
	If $\a\in[0,1)$, then $i_1(\gamma_{\beta,0}^{\alpha})=0$ for all $\beta\in[0,9]$ when $e=0$, while for every fixed $e\in(0,1)$, $i_1(\gamma_{\beta,e}^{\alpha})$ decreases from $1$ to $0$ as $\b$ increases from $0$ to $9$. If $\a\in[1,2)$, then $i_1(\gamma_{\beta,e}^{\alpha})=0$ for all $(\b,e)\in[0,9]\times[0,1)$.	
\end{cor}
\begin{proof}
	These follow from \eqref{index00}, \eqref{1index0e}, \eqref{index09e} and \eqref{index9e}.
\end{proof}

\subsection{The $\omega$-Degenerate Curves of the Lagrangian Orbit}
\begin{prop}\label{omega deg}
	For all $\a\in[0,2)$, we have 
\begin{enumerate}
    \item[(i)]  For every $(\beta,e)\in(0,9)\times[0,1)$ and $\omega\in \mathbb{U}$, there exists $\varepsilon_0=\varepsilon_0(\alpha,\beta,e,\omega)>0$ sufficiently small such that for all $\varepsilon\in(0,\varepsilon_0]$ there holds
	\begin{equation*}
		i_{\omega}(\gamma_{\beta-\varepsilon,e}^{\alpha})-i_{\omega}(\gamma_{\beta,e}^{\alpha})=\nu_{\omega}(\gamma_{\beta,e}^{\alpha}).
	\end{equation*}

	\item[(ii)] For every $e\in[0,1)$ and $\omega\in \mathbb{U}\setminus\{1\}$, the total multiplicity of $\omega$ degeneracy of $\gamma_{\beta,e}^{\alpha}(\Theta_{\alpha}(e))$ for $\beta\in[0,9]$ is always precisely $2$, that is,
	\[
	\sum_{\beta\in[0,9]} \nu_{\omega}(\gamma_{\beta,e}^{\alpha}(\Theta_{\alpha}(e))) = 2,\quad \forall\,\omega\in \mathbb{U}\setminus\{1\}.
	\] 
\end{enumerate}
\end{prop}
\begin{proof}
	Fix $\a\in[0,2)$ and $(\b,e)\in[0,9)\times[0,1)$. The operator $\bar{A}_{\a}(\beta,e)$ is a bounded self-adjoint perturbation of the operator $(-\mathrm{d}^2/\mathrm{d}\theta^2-2J_2\mathrm{d}/\mathrm{d}\theta)/\sqrt{9-\beta}$. Hence, its spectrum consists of isolated eigenvalues of finite multiplicity, with $+\infty$ as the only accumulation point. In particular, $\bar A_{\alpha}(\beta,e)$ has finite Morse index.
	
	(i) Recall that the Morse index $\phi_{\omega}(\bar{A}_{\a}(\b_0,e))$ is defined as the total multiplicity of the negative eigenvalues of the operator $\bar{A}_{\a}(\b_0,e)$. Since the operator $\bar{A}_{\a}(\b,e)$ is analytic with respect to $\b$, we may choose sufficiently small $\epsilon$ such that for all $\b\in[\b_0-2\epsilon,\b_0+2\epsilon]$, all negative eigenvalues of the operator $\bar{A}_{\a}(\b,e)$ arise from perturbations of the negative eigenvalues and zero eigenvalue of $\bar{A}_{\a}(\b_0,e)$, rather than perturbations of any positive eigenvalues of $\bar{A}_{\a}(\b_0,e)$. By Lemma~\ref{operator increas} (ii), every eigenvalue branch vanishing at $\b_0$ is negative immediately to its left. Hence we have 
	\begin{equation}
		\phi_{\omega}(\bar{A}_{\a}(\b_0-\epsilon,e))-\phi_{\omega}(\bar{A}_{\a}(\b_0,e))=\dim\ker(\bar{A}_{\a}(\b_0,e)).
	\end{equation}
Combining this with \eqref{morseindex and maslovindex}, we arrive at (i).

(ii) 
Fix $e\in[0,1)$ and $\omega\in\mathbb U\setminus\{1\}$.
By \eqref{index0e}, \eqref{index09e}, and \eqref{index9e},
the $\omega$-index is $2$ at $\beta=0$ and $0$ at $\beta=9$,
and $\beta=0$ is $\omega$-nondegenerate.
By \textup{(i)} and its proof, the $\omega$-index is constant
between consecutive $\omega$-degenerate points in $(0,9)$ and
drops at each such point by its nullity. It remains to account
for a possible degeneracy at $\beta=9$.

By Proposition~\ref{09positive}, $A_\alpha(9,e)$ is strictly positive unless
$\alpha=0$ and $\omega=e^{\pm \sqrt{-1}\Theta_0(e)}$. In the strictly
positive case, $A_\alpha(\beta,e)$ remains strictly positive for
$\beta$ sufficiently close to $9$. Thus the endpoint contributes neither an index drop nor a nullity.

Suppose now that $\alpha=0$ and $\omega=e^{\pm \sqrt{-1}\Theta_0(e)}$.
For the fixed $\omega$, the kernel of $A_0(9,e)$ is spanned by
 $v(\theta)=u(\theta)e^{\pm \sqrt{-1}\theta}(1,\pm \sqrt{-1})^T$,
where the sign is chosen to match $\omega$. The two components of
$v$ have equal modulus, so $v^*Nv=0$ pointwise. It follows that,
for $0\leq\beta<9$,
\[
    \langle A_0(\beta,e)v,v\rangle=0,
    \qquad
    A_0(\beta,e)v
    =\frac{\sqrt{9-\beta}}{3}\,r^2Nv\ne0.
\]
Since the quadratic form of a nonnegative self-adjoint operator
vanishes only on its kernel, $A_0(\beta,e)$ has at least one
negative eigenvalue.

On the other hand, $A_0(9,e)$ is nonnegative and has a
one-dimensional kernel, so its second eigenvalue, counted with
multiplicity, is strictly positive. Since
$\|A_0(\beta,e)-A_0(9,e)\|\to0$ as $\beta\to 9^{-}$, the min--max
principle implies that the second eigenvalue of $A_0(\beta,e)$
remains positive for $\beta$ sufficiently close to $9$.
Thus $A_0(\beta,e)$ has exactly one negative eigenvalue for such
$\beta<9$. By \eqref{morseindex and maslovindex}, the
$\omega$-index therefore drops from $1$ to $0$ at $\beta=9$,
and this drop equals the endpoint nullity.

Summing the index drops in $(0,9)$ and at $\beta=9$, we obtain
\[
    \sum_{\beta\in[0,9]}
    \nu_\omega\!\left(
        \gamma_{\beta,e}^{\alpha}(\Theta_\alpha(e))
    \right)
    =
    i_\omega(\gamma_{0,e}^{\alpha})
    -i_\omega(\gamma_{9,e}^{\alpha})
    =2.
\]
Hence, for each fixed $e$, the $\omega$-degenerate parameter values
can be listed, with multiplicity, as
$0<\beta_1(e,\omega)\leq\beta_2(e,\omega)\leq9$. This ordering is pointwise. In the analytic parametrization below, the labels may be interchanged at crossings.
\end{proof}

Recall that for fixed $\a\in[0,2)$, the true anomaly $\Theta_{\alpha}(e)$ varies with $e\in[0,1)$. Consequently, the domain $\overline D(\omega,\Theta_{\alpha}(e))$ of the operator $A_{\a}(\b,e)$ depends on $e$. However, we can unify the domain by means of a scaling transformation. Fix $\a\in[0,2)$ and $e\in[0,1)$ and let $x\in\overline D(\omega,2\pi)$. Then $\hat{x}(\theta)=x(\frac{2\pi}{\Theta_{\alpha}(e)}\theta)\in \overline D(\omega,\Theta_{\alpha}(e))$. Consider 
\begin{align*}
	(A_{\a}(\b,e)\hat{x},\hat{x})_{L^2}=\int_0^{\Theta_{\alpha}(e)} \left\langle -\hat{x}''-2J_2\hat{x}'+(\a+2)r^{2-\a}K_{\b}\hat{x},\;\hat{x}\right\rangle \mathrm{d}\theta,
\end{align*}
and set $s=\frac{2\pi}{\Theta_{\alpha}(e)}\theta$. Differentiation with respect to $s$ is still denoted by $'$. Then we have 
\begin{align*}
	(A_{\a}(\b,e)\hat{x},\hat{x})_{L^2}&=\frac{\Theta_{\alpha}(e)}{2\pi}\int_{0}^{2\pi} \Big\langle -\Big(\frac{2\pi}{\Theta_{\alpha}(e)}\Big)^{2}x''-2\Big(\frac{2\pi}{\Theta_{\alpha}(e)}\Big)J_2x'+(\a+2)\hat{r}^{2-\a}K_{\b}x,\;x\Big\rangle \mathrm{d}s \\
	&=(\hat{A}_{\a}(\b,e)x,x)_{L^2},
\end{align*}
where $\hat{A}_{\a}(\b,e)=-\frac{2\pi}{\Theta_{\alpha}(e)}\frac{\mathrm{d} ^2}{\mathrm{d} s^2}I_2-2J_2\frac{\mathrm{d}}{\mathrm{d}s}+(\alpha+2)\frac{\Theta_{\alpha}(e)}{2\pi}\hat{r}^{2-\alpha}K_{\beta}$, and $\hat{r}(s)=r(\frac{\Theta_{\alpha}(e)}{2\pi}s)$.

To establish the analyticity of the degeneracy curves, we consider the cases $\a=0$ and $0<\a<2$ separately.

Set $c(e):=\frac{2\pi}{\Theta_{\alpha}(e)}$, $\hat{u}=\hat{r}^{-1}$ and $H(e,\omega)=-c^2(2\hat{u}\hat{u}'\frac{\mathrm{d}}{\mathrm{d}s}+\hat{u}^2\frac{\mathrm{d} ^2}{\mathrm{d} s^2})I_2$. We then have the following lemma.
\begin{lem}\label{eigenvalue 0}
    When $\a=0$, for any $\omega$ boundary condition, $e\in[0,1)$, and $\b\in[0,9]$, $\hat{A}_{0}(\b,e)$ is $\omega$ degenerate if and only if at least one of $1-\frac{\sqrt{9-\b}}{3}$ and $1+\frac{\sqrt{9-\b}}{3}$ is an eigenvalue of $H(e,\omega)$.
\end{lem}

\begin{proof}
A direct computation shows that $\hat{u}$ satisfies the following equation:
\begin{equation}\label{normal kpeq}
    c(e)^2\hat{u}''+\hat{u}=\hat{u}^{-1}.
\end{equation}
   Let $P=c(e)\frac{\mathrm{d}}{\mathrm{d}s}+J_2$, $T=\hat{u}P$ and $B_{\b}=c(e)\hat{u}\hat{A}_{0}(\b,e)\hat{u}$. Using \eqref{normal kpeq}, a direct calculation yields $ B_{\b}=T^{*}T+\frac{\sqrt{9-\b}}{3}N$.
And $\ker\hat{A}_{0}(\b,e)\cong \ker B_{\b}$. Let $f\in\overline D(\omega,2\pi)$. Using \eqref{normal kpeq} again, we obtain 
\begin{equation}\label{H I}
    (H(e,\omega)-I_2)f=-\hat{u}(c^2(\hat{u}f)''+\hat{u}f).
\end{equation}
Moreover, $J_2 N=-N J_2$ and $J_2 NJ_2=N$, so 
    $P NP=N\left(c^2\frac{\mathrm{d} ^2}{\mathrm{d} s^2}+I_2\right)$. 
Thus, we have 
\begin{equation}\label{relat}
    TNT^{*}=-\hat{u}PNP\hat{u}=N(H(e,\omega)- I_2).
\end{equation}
 Suppose first that $0\leq \b<9$. If $0\neq z\in\ker B_{\b}$, then  $T^{*}Tz=-\frac{\sqrt{9-\b}}{3}Nz$. Set $f=Tz$. Applying $TN$ and using \eqref{relat}, we find 
\begin{equation}\label{chara equation H}
    (H(e,\omega)-I_2)f=-\frac{\sqrt{9-\b}}{3}Nf.
\end{equation}
At least one component of $f$ is nonzero. Therefore, at least one of $1-\frac{\sqrt{9-\b}}{3}$ and $1+\frac{\sqrt{9-\b}}{3}$ is an eigenvalue of $H(e,\omega)$. Conversely, placing a scalar eigenfunction for the minus sign in the first component or one for the plus sign in the second, with the other component zero, gives a nonzero $f$ satisfying \eqref{chara equation H}. Then $z=-\frac{3}{\sqrt{9-\b}}NT^{*}f$ satisfies $Tz=f\neq 0$ and $B_{\b}z=0$.

It remains to consider $\b=9$. Then $\ker B_9=\ker T=\ker P$. The equation $Pz=0$ is equivalent to
\begin{equation*}
    z_2=cz_1',\ \ c^2z_1''+z_1=0.
\end{equation*}
For a nonzero solution $z$, take $f=\hat{u}^{-1}z$. Then \eqref{H I} gives $H(e,\omega)f=f$. Conversely, suppose that $H(e,\omega)f=f$ for some $f\neq 0$. Choose a nonzero component $f_j$ of $f$ and set $v=\hat{u}f_j$.
By \eqref{H I}, we have $c^2v''+v=0$.
Thus, $z=(v,cv')^T$ is a nonzero solution of $Pz=0$
satisfying the same $\omega$-boundary conditions.
\end{proof}

When $\a\in(0,2)$, set
\begin{equation*}
	B_{\a}(e,\omega)=\hat{A}_{\a}(9,e)^{-\frac{1}{2}}\left(\frac{(\alpha+2)}{6}\frac{\Theta_{\alpha}(e)}{2\pi}\hat{r}^{2-\alpha}\begin{pmatrix}
	1&0\\0&-1
\end{pmatrix}\right)\hat{A}_{\a}(9,e)^{-\frac{1}{2}}.
\end{equation*}
We have

\begin{lem}\label{eigenvalue}
	Fix $\a\in(0,2)$. For any $\omega$ boundary condition, $e\in[0,1)$ and $\b\in[0,9)$, $\hat{A}_{\a}(\b,e)$ is $\omega$ degenerate if and only if $-\frac{1}{\sqrt{9-\b}}$ is an eigenvalue of $B_{\a}(e,\omega)$.
\end{lem}
\begin{proof}
	The proof here is similar to \cite[ Lemma~6.2]{hu2014linear}, so we omit it.
\end{proof}

\begin{thm}\label{thm:analyticity}
	For any $\a\in[0,2)$ and $\omega\in\mathbb{U}\setminus\{1\}$, there exist two analytic $\omega$-degenerate curves, counted with multiplicity, $(\b_i(e,\omega),e)$ with $e\in[0,1)$, $i=1,2$. In particular, each $\b_i(e,\omega)$ is a real analytic function in $e\in[0,1)$ and satisfies $0\leq\b_i(e,\omega)\leq9$ (when $\a\neq 0$, $0\leq\b_i(e,\omega)<9 $), and $\gamma^\alpha_{\b_i(e,\omega),e}(\Theta_{\alpha}(e))$ is $\omega$ degenerate for $\omega\in\mathbb{U}\setminus\{1\}$ and $i=1\ \text{or}\ 2$.
\end{thm}
\begin{proof}

	Take the pericentre as the initial point. By \eqref{eq_turning-angular-momentum} and the normalization in Section~\ref{sec:MS red}, $u=1/r$ has analytic initial data with $u(0)=1+e+O(e^2)$ and $u'(0)=0$. By analytic dependence in $u''+u=u^{\alpha-1}$, $u'/e$ extends analytically to $e=0$ with value $-\sqrt{2-\alpha}\sin(\sqrt{2-\alpha}\,\theta)$. Its zero at $\Theta_\alpha(0)$ is simple. Thus the implicit function theorem gives analytic dependence of $\Theta_\alpha(e)$ and $\hat r$ on $e$ also at $e=0$.

    Suppose first that $\a=0$ and $\omega\in\mathbb U\setminus\{1\}$. The scalar operator in either component of $H(e,\omega)$ is self-adjoint with compact resolvent and depends analytically on $e$. Neither $0$ nor $2$ is an eigenvalue by Lemma~\ref{eigenvalue 0} and the $\omega$-nondegeneracy at $\beta=0$. At $e=0$ this scalar operator is $-2\mathrm d^2/\mathrm ds^2$ and has exactly two eigenvalues in $(0,2)$, counted with multiplicity, by Fourier expansion. This count is therefore constant. By \cite[Theorem~3.9, p.~392]{katoPerturbationTheoryLinear1995}, these eigenvalues can be chosen real analytic in $e$. By Lemma~\ref{eigenvalue 0}, each such eigenvalue $\lambda$ gives $\beta=9(1-(\lambda-1)^2)$. Hence both $\beta_1(e,\omega)$ and $\beta_2(e,\omega)$ can be chosen real analytic, including at $\beta=9$.
       
    When $\a\in(0,2)$, since $\b=9$ is $\omega$-non-degenerate for any $\omega\in\mathbb{U}\setminus\{1\}$, we must have $\b_i(e,\omega)\neq9$ for $i=1$ and $2$.
    By Lemma \ref{eigenvalue}, $-\frac{1}{\sqrt{9-\b_{i}(e,\omega)}}$ is an eigenvalue of $B_{\a}(e,\omega)$. Note that $B_{\a}(e,\omega)$ is a compact operator and self-adjoint when $e\in[0,1)$. Moreover, it depends analytically on $e$. Then by \cite[Remark~3.11]{katoPerturbationTheoryLinear1995}, we similarly conclude that  both $\beta_1(e,\omega)$ and $\beta_2(e,\omega)$ are real analytic functions of $e$.
\end{proof}

\begin{rem}
    Suppose $\omega=1$. The $1$-degeneracy branches in $[0,9]\times[0,1)$ are real analytic in $e$. Here the labels do not indicate the nullities. For every $\alpha\in[0,2)$, the first branch
satisfies $\beta_1(e,1)=0$ for all $e\in[0,1)$.
For $0\leq\alpha<1$, the second branch satisfies $\beta_2(0,1)=0$
and $0<\beta_2(e,1)<9$ for every $e\in(0,1)$.
For $\alpha=1$, the two branches coincide along $\beta=0$, where the nullity is three by \eqref{index00} and \eqref{1index0e}.
For $1<\alpha<2$, the $1$-degenerate set in the parameter rectangle
$[0,9]\times[0,1)$ consists precisely of its left edge
$\{0\}\times[0,1)$. Thus, no $1$-degeneracy curve extends into
the interior of the rectangle.

For $0\leq\alpha<1$ and $0<e<1$, Corollary~\ref{index 1 decreas} and Proposition~\ref{omega deg} (i) give a unique interior $1$-degenerate point of nullity one. By Lemma~\ref{operator increas} (ii) and the analytic implicit function theorem, $\beta_2(e,1)$ is real analytic for $0<e<1$. It tends to zero as $e\to0$ since there is no $1$-degeneracy at $e=0$ for $0<\beta\leq9$.

Near $(0,0)$, restrict $\hat A_\alpha(\beta,e)$ with periodic boundary conditions to the analytic spectral subspace associated with the three eigenvalues near zero. By \eqref{index00} and \eqref{1index0e}, this restriction has rank at most one at $\beta=0$. Thus its determinant and its $\beta$-derivative vanish there, so the determinant is divisible by $\beta^2$.
At $e=0$ the determinant has a zero of order exactly three in $\beta$ by Lemma~\ref{operator increas} (ii), since the eigenvalues of $\hat A_\alpha(\beta,e)$ are those of $\bar A_\alpha(\beta,e)$ multiplied by $\Theta_\alpha(e)\sqrt{9-\beta}/(2\pi)$. After division by $\beta^2$, the zero is simple. The analytic implicit function theorem now gives the analyticity of $\beta_2(e,1)$ at $e=0$.
\end{rem}

\section{The Limiting case $e\to1$}\label{sec:limiting case}

When $e=1$, the operator $A_{\a}(\b,e)$ is singular and its domain is different from that of $A_{\a}(\b,e)$ with $e<1$. For $\alpha=1$, the limit $e\to1$ was investigated in \cite{hu2014linear} via the associated sesquilinear forms, and the following result was obtained there.
\begin{thm}[\cite{hu2014linear} Theorem 1.7]
	When $\a=1$, for any $0<\b\leq 9$, the matrix $\gamma_{\beta,e}^{1}(2\pi)$ is hyperbolic when $1-e$ is small enough.
\end{thm}

For $\a\in(0,2)$, analogous results were obtained in \cite{martinezAnalysisStabilityFamily2006} under nondegenerate assumptions.

\begin{thm}[\cite{martinezAnalysisStabilityFamily2006} Theorem 1]
When $\a\in(0,2),\b\in(0,9)$, suppose that the nondegenerate condition holds. Let the eigenvalues of the matrix $\gamma_{\beta,e}^{\alpha}(\Theta_{\alpha}(e))$ be $\mu_1(\b,e)$, $\mu_1 ^{-1}(\b,e)$, $\mu_2(\b,e)$, $\mu_2^{-1}(\b,e)$, and set $tr_1(\b,e)=\mu_1(\b,e)+\mu_1 ^{-1}(\b,e)$, $tr_2(\b,e)=\mu_2(\b,e)+\mu_2^{-1}(\b,e)$. Then both $\log|tr_1(\b,e)|$ and $\log|tr_2(\b,e)|$ tend to $+\infty$ as $e\to1^-$.
\end{thm}

\begin{rem}
In \cite[Theorem 1]{martinezAnalysisStabilityFamily2006}, the authors establish the asymptotic expressions for $\log|tr_1(\b,e)|$ and $\log|tr_2(\b,e)|$. By applying a blow-up transformation, the original singular system is converted into a limiting system with hyperbolic saddle points. The exponential growth and decay rates near these limiting equilibria determine the asymptotic behavior of the stability parameters. The non-degeneracy condition, expressed as $d_g,e_g\neq0$, ensures that no special cancellation occurs during the evolution of the system, so that the leading-order terms in the asymptotic expansions remain effective. Therefore, the derived asymptotic formulas accurately describe the behavior of the stability parameters near the collision limit.
\end{rem}

Using the preceding results on the limit as $e\to1^{-}$, we now
prove Theorem~\ref{thm: 1 and -1}.
\begin{proof}[Proof of Theorem~\ref{thm: 1 and -1}]
	In the notation of Appendix~B, $g_{\min}/g_{\max}=(1-e)/(1+e)\to0$ as $e\to1^-$. Since $g_{\max}\leq z_a$, we have $g_{\min}\to0$ and hence $E=\mathcal{U}(g_{\min})\to0^-$. For $0<\beta<9$, the relation $\beta_t=(\alpha+2)^2\beta/9$ and \eqref{eq_mu_beta_t} give $\lambda_1>\lambda_2>0>\hat\lambda$. By \cite[Theorem~1]{martinezAnalysisStabilityFamily2006}, if the nondegeneracy condition is satisfied, then the matrix $\gamma_{\beta,e}^{\alpha}(\Theta_{\alpha}(e))$ is hyperbolic for all $e$ sufficiently close to $1$. By Proposition~\ref{prop:finitez_zeros} in Appendix~B, for fixed $\a\in(0,2)$ and each sufficiently small fixed $\epsilon>0$, only finitely many values of $\beta$ fail the nondegeneracy condition at that section.
Take a sequence of such sections with $\epsilon\to0$. The union of their exceptional sets is at most countable. Its complement is dense in $(0,9)$, and for each $\beta$ in this complement we may take the section sufficiently small for the cited theorem to apply.
	
	(i) When $\alpha\in(0,1)$ and the matrix $\gamma_{\beta,e}^{\alpha}(\Theta_{\alpha}(e))$ is hyperbolic, we claim that there are only two admissible cases for $i_{1}(\gamma_{\beta,e}^{\alpha})$ and $i_{-1}(\gamma_{\beta,e}^{\alpha})$: $i_1(\gamma_{\beta,e}^{\alpha})=i_{-1}(\gamma_{\beta,e}^{\alpha})=1$, or $i_1(\gamma_{\beta,e}^{\alpha})=i_{-1}(\gamma_{\beta,e}^{\alpha})=0$. From Corollaries \ref{index 1 decreas} and \ref{index omega decreas}, for every fixed $e\in(0,1)$, $i_1(\gamma_{\beta,e}^{\alpha})$ decreases from $1$ to $0$ as $\b$ increases from $0$ to $9$ and $i_{-1}(\gamma_{\beta,e}^{\alpha})$ decreases from $2$ to $0$. Therefore, $i_1(\gamma_{\beta,e}^{\alpha})$ can be either $0$ or $1$, while $i_{-1}(\gamma_{\beta,e}^{\alpha})$ may take the values $2$, $1$ and $0$.
	Set $M=\gamma_{\beta,e}^{\alpha}(\Theta_{\alpha}(e))$. By definition of splitting numbers,
	\begin{equation*}
		i_{-1}(\gamma_{\beta,e}^{\alpha})-i_{1}(\gamma_{\beta,e}^{\alpha})=S^{+}_M(1)+\sum_{\omega_0}\big(S^{+}_M(\omega_0)-S^{-}_M(\omega_0)\big)-S^{-}_M(-1),
	\end{equation*}
	where the sum is taken over all the eigenvalues $\omega_0$ of $M$ on $\mathbb{U}$ on the open arc from $1$ to $-1$ along the upper semicircle. If $M$ is hyperbolic, then clearly $i_{-1}(\gamma_{\beta,e}^{\alpha})-i_{1}(\gamma_{\beta,e}^{\alpha})=0$. Hence, the claim is verified.
	
	Next, choose $\b_1\in(0,9)$ outside this union. All subsequent choices of $\beta$ in this proof are also made outside it. By the cited theorem, there exists $e_1\in[0,1)$
such that $\gamma^\alpha_{\b_1,e}(\Theta_\alpha(e))$ is hyperbolic
for every $e\in(e_1,1)$. In this range, the two indices are constant by nondegeneracy at $1$ and $-1$ and satisfy
\[
    i_{-1}(\gamma^\alpha_{\b_1,e})
    = i_1(\gamma^\alpha_{\b_1,e}) \in \{0,1\}.
\]
	
	Case 1. Suppose $i_{-1}(\gamma_{\b_1,e}^{\alpha})=i_{1}(\gamma_{\b_1,e}^{\alpha})=1$. Then $0<\b_{s,-1}(e)<\b_1$ and $\b_1<\beta_2(e,1)<9$ hold for all $e>e_1$. We next select $\b_2\in(0,\b_1/2)$. Likewise, there exists $e_2$ for which the matrix $\gamma_{\b_2,e}^{\alpha}(\Theta_{\alpha}(e))$ is hyperbolic for all $e>e_2$. Without loss of generality, we can take $e_2>(1+e_1)/2$. Note that for $e>e_2$, only the case $i_{-1}(\gamma_{\b_2,e}^{\alpha})=i_{1}(\gamma_{\b_2,e}^{\alpha})=1$ is possible, as $\beta_2(e,1)>\b_1>\b_2$. Similarly, we deduce that $0<\b_{s,-1}(e)<\b_2$ holds for all $e>e_2$. Continuing in this way, we can select a sequence $\b_k\in(0,\b_{k-1}/2)$ and $e_k\in ((1+e_{k-1})/2,1)$ with the property that whenever $e>e_k$, the matrix $\gamma_{\b_k,e}^{\alpha}(\Theta_{\alpha}(e))$ is hyperbolic, $i_{-1}(\gamma_{\b_k,e}^{\alpha})=i_{1}(\gamma_{\b_k,e}^{\alpha})=1$, and $0<\b_{s,-1}(e)<\b_k$. Passing to the limit, we therefore obtain $\displaystyle\lim_{e\to1}\b_{s,-1}(e)=0$. In addition, $\displaystyle\lim_{e\to1}\beta_1(e,1)=0$ is obviously true. Hence, the first conclusion in (i) holds.
	
	Case 2. Suppose $i_{-1}(\gamma_{\b_1,e}^{\alpha})=i_{1}(\gamma_{\b_1,e}^{\alpha})=0$. Likewise, we can select $0<\b_2<\b_1/2$ and $e_2>(1+e_1)/2$ so that the matrix $\gamma_{\b_2,e}^{\alpha}(\Theta_{\alpha}(e))$ is hyperbolic for all $e>e_2$. If $i_{-1}(\gamma_{\b_2,e}^{\alpha})=i_{1}(\gamma_{\b_2,e}^{\alpha})=1$, repeating the steps in Case 1 yields the desired conclusion. Otherwise, we can select a sequence $\b_k\to 0$ and $e_k\to 1$ with the property that for all $e>e_k$, the matrix $\gamma_{\b_k,e}^{\alpha}(\Theta_{\alpha}(e))$ is hyperbolic and $i_{-1}(\gamma_{\b_k,e}^{\alpha})=i_{1}(\gamma_{\b_k,e}^{\alpha})=0$. This implies $\displaystyle\lim_{e\to1}\beta_1(e,1)=\lim_{e\to1}\b_{s,-1}(e)=\displaystyle\lim_{e\to1}\beta_2(e,1)=\lim_{e\to1}\b_{m,-1}(e)=0$. This also implies that the first conclusion in (i) holds.
	
	We now turn to the proof of the second conclusion in (i).
	
Set $l_0=0$ and $r_0=9$. For each $n\geq 1$, choose
\begin{equation*}
    \b_n\in\left(l_{n-1}+\frac{r_{n-1}-l_{n-1}}{3},
        r_{n-1}-\frac{r_{n-1}-l_{n-1}}{3}\right).
\end{equation*}
By the preceding result, there exists $e_n<1$ such that
either $i_{-1}(\gamma_{\b_n,e}^{\alpha})=i_1(\gamma_{\b_n,e}^{\alpha})=1$ or $i_{-1}(\gamma_{\b_n,e}^{\alpha})=i_1(\gamma_{\b_n,e}^{\alpha})=0$ for all $e\in(e_n,1)$. In the first case, set $l_n=\b_n$ and $r_n=r_{n-1}$;
in the second case, set $l_n=l_{n-1}$ and $r_n=\b_n$.
By the characterization of the two curves in terms of these
indices, we can choose $e_n\to 1$ such that $\beta_2(e,1),\ \b_{m,-1}(e)\in[l_n,r_n]$ for all $e\in(e_n,1)$.
The resulting intervals satisfy $r_n-l_n
    \leq \frac{2}{3}(r_{n-1}-l_{n-1})
    \leq 9\left(\frac{2}{3}\right)^n$.
Hence, we obtain
\begin{equation*}
    \lim_{e\to1^-}\beta_2(e,1)=\lim_{e\to1^-}\b_{m,-1}(e).
\end{equation*}

We now prove the second equality in the second conclusion of part~(i).
Let $L:=\lim_{e\to1^-}\beta_2(e,1)=\lim_{e\to1^-}\b_{m,-1}(e)$. The definition of $\beta_k(e)$ gives $L\leq \liminf_{e\to1^-}\beta_k(e)$.
Suppose that $L<\limsup_{e\to1^-}\beta_k(e)$. By the density established above, we may fix $\beta_*\in(L,\limsup_{e\to1^-}\beta_k(e))$ satisfying the
nondegeneracy condition. There are values of $e$ arbitrarily close to $1$ for which $\beta_*<\beta_k(e)$. Since both curves on the left below tend to $L$, for such $e$ sufficiently close to $1$ we have
\begin{equation*}
    \max\{\beta_2(e,1),\beta_{m,-1}(e)\}
    <\beta_*<\beta_k(e).
\end{equation*}
By Theorem~\ref{thm:normal form 01inter} (v), the matrix $\gamma_{\b_*,e}^{\alpha}(\Theta_{\alpha}(e))$ is elliptic for all such $e$. However, since $\beta_*$ satisfies the nondegeneracy condition, the same matrix is hyperbolic for all $e$
sufficiently close to $1$. This contradiction proves that $L=\lim_{e\to1^-}\beta_k(e)$.

(ii) When $\a\in[1,2)$,	from Corollaries \ref{index 1 decreas} and \ref{index omega decreas}, for every fixed $e\in(0,1)$, $i_1(\gamma_{\beta,e}^{\alpha})=0$ for all $\b\in[0,9]$ and $i_{-1}(\gamma_{\beta,e}^{\alpha})$ decreases from $2$ to $0$. In this setting, when the matrix $\gamma_{\b,e}^{\alpha}(\Theta_{\alpha}(e))$ is hyperbolic, only the case $i_{-1}(\gamma_{\b,e}^{\alpha})=i_{1}(\gamma_{\b,e}^{\alpha})=0$ is possible. By arguments similar to those in (i), we obtain 
\begin{equation*}
	\lim_{e\to1}\beta_1(e,1)=\lim_{e\to1}\b_{s,-1}(e)=\lim_{e\to1}\b_{m,-1}(e)=\lim_{e\to1^-}\beta_k(e)=0.
\end{equation*}		
\end{proof}
    \section{Stability in the interior of the parameter domain}\label{sec:normal form}
In this section, we focus on the normal form of the matrix $\gamma_{\b,e}^{\alpha}(\Theta_{\alpha}(e))$ for $(\b,e)\in(0,9)\times(0,1)$. As the situations $\a\in[0,1)$ and $\a\in[1,2)$ differ from one another, we discuss them separately. For simplicity, in the tables below we write $\beta_i=\beta_i(e,1)$ for $i=1,2$,
$\beta_s=\beta_{s,-1}(e)$, $\beta_m=\beta_{m,-1}(e)$ and $\beta_k=\beta_{k}(e)$. By \eqref{bk}, for $\b_k(e)<\b<9$ the matrix $\gamma_{\b,e}^{\alpha}(\Theta_{\alpha}(e))$ is hyperbolic and the Lagrangian orbit is linearly unstable.
\subsection{The case $0\leq \a<1$}

\begin{thm}\label{thm:normal form 01inter}
	When $\a\in[0,1)$, for the normal forms of $\gamma_{\b,e}^{\alpha}(\Theta_{\alpha}(e))$, we have the following results:
	\par\vspace{6pt}
\noindent
	\begin{tabular}{|c|c|c|c|}
	\hline
	&Parameter range & Normal form & Stability \\
	\hline
	(i)&$0<\b<\beta_2$, $\b<\b_{s}$& \makecell{$D(\lambda)\diamond R(\theta)$\\$0<\lambda\neq1$ and $\theta\in(\pi,2\pi)$} &   linearly unstable \\
	\hline
	(ii)&$\beta_2<\b<\b_{s}$& \makecell{$R(\theta_{1})\diamond R(\theta_2)$\\$\theta_1,\theta_2\in(\pi,2\pi)$} & linearly stable \\
	\hline
	(iii)&$\b_{s}<\b<\b_{m}$, $\b<\beta_2$& \makecell{$D(\lambda_1)\diamond D(\lambda_2)$\\$0<\lambda_1\neq1,0>\lambda_2\neq -1$} &  linearly unstable \\
	\hline	
	(iv)&$\b_{s}<\b<\b_{m}$, $\b>\beta_2$ & \makecell{$D(\lambda)\diamond R(\theta)$\\$0>\lambda\neq-1$ and $\theta\in(\pi,2\pi)$} &  linearly unstable \\
	\hline	
	(v)&$\b_{m}<\b<\beta_{k}$, $\b>\beta_2$& \makecell{$R(\theta_{1})\diamond R(\theta_2)$ \\ $\theta_1\in(0,\pi) $ and $\theta_2\in(\pi,2\pi)$\\ with $2\pi-\theta_{2}<\theta_1$} &  linearly stable \\
	\hline	
		(vi)&$\b_{m}<\b<\beta_2$& \makecell{$ D(\lambda)\diamond R(\theta)$ \\ $0<\lambda\neq1$ and $\theta\in(0,\pi)$} &  linearly unstable \\
	\hline	
\end{tabular}	
\end{thm}
\begin{proof}
(i) Note that $i_{-1}(\gamma_{\b,e}^{\alpha})=2,i_{1}(\gamma_{\b,e}^{\alpha})=1$. Since 
	\begin{align*}
		1&=i_{-1}(\gamma_{\beta,e}^{\alpha})-i_{1}(\gamma_{\beta,e}^{\alpha})\\&=S^{+}_{\gamma_{\b,e}^{\alpha}(\Theta_{\alpha}(e))}(1)+\sum_{\omega_i}\big(S^{+}_{\gamma_{\b,e}^{\alpha}(\Theta_{\alpha}(e))}(\omega_i)-S^{-}_{\gamma_{\b,e}^{\alpha}(\Theta_{\alpha}(e))}(\omega_i)\big)-S^{-}_{\gamma_{\b,e}^{\alpha}(\Theta_{\alpha}(e))}(-1),
	\end{align*}
there exists only one eigenvalue $\omega_0=e^{\sqrt{-1}\theta_0},\theta_0\in(0,\pi)$ with splitting number $(1,0)$. By checking the basic normal forms, this shows that $\omega_0$ must be semi-simple, so $\gamma_{\b,e}^{\alpha}(\Theta_{\alpha}(e))\approx D(\lambda)\diamond R(\theta)$, where $\theta\in(\pi,2\pi)$. On the other hand, since $i_{1}(\gamma_{\b,e}^{\alpha})=1$ which is odd, there must hold $\det(\gamma_{\b,e}^{\alpha}(\Theta_{\alpha}(e))-I_4)<0$ by the definition of the index, which in turn implies $\lambda>0$.

(ii) In this case, $i_{-1}(\gamma_{\b,e}^{\alpha})=2,i_{1}(\gamma_{\b,e}^{\alpha})=0$. By \cite[Lemma~2.8]{hu2010morse}, we obtain $$\frac{e(\gamma_{\b,e}^{\alpha}(\Theta_{\alpha}(e)))}{2}\geq |i_{1}(\gamma_{\b,e}^{\alpha})-i_{-1}(\gamma_{\b,e}^{\alpha})|=2.$$
Therefore, all eigenvalues of the matrix $\gamma_{\b,e}^{\alpha}(\Theta_{\alpha}(e))$ must lie on the unit circle.
 By the splitting number formula in (i), the two eigenvalues of $\gamma_{\b,e}^{\alpha}(\Theta_{\alpha}(e))$ in the open upper semicircle, counted with multiplicity, each contribute $(1,0)$ to the splitting numbers. If they coincide, the splitting numbers at the common eigenvalue are $(2,0)$. Hence we have the form as stated.

(iii) In this case, $i_{-1}(\gamma_{\b,e}^{\alpha})=1$, $i_{1}(\gamma_{\b,e}^{\alpha})=1$. Since neither $1$ nor $-1$ is an eigenvalue, the parity of the two indices gives
$$\det(\gamma_{\b,e}^{\alpha}(\Theta_{\alpha}(e))-I_4)<0,\qquad
\det(\gamma_{\b,e}^{\alpha}(\Theta_{\alpha}(e))+I_4)<0.$$
The first inequality implies the existence of a positive real reciprocal pair and the second implies the existence of a negative real reciprocal pair. These account for all four eigenvalues.

(iv) In this case, $i_{-1}(\gamma_{\b,e}^{\alpha})=1$, $i_{1}(\gamma_{\b,e}^{\alpha})=0$. The situation is similar to that in (i). Since $i_{1}(\gamma_{\b,e}^{\alpha})=0$ is even, we have $\gamma_{\b,e}^{\alpha}(\Theta_{\alpha}(e))\approx D(\lambda)\diamond R(\theta)$ for some $\lambda<0$.

(v) In this case, $i_{-1}(\gamma_{\b,e}^{\alpha})=0$, $i_{1}(\gamma_{\b,e}^{\alpha})=0$. When $\max \{\beta_{2}(e,1),\beta_{m,-1}(e)\}<\b<\b_k(e)$, by \eqref{bk} there is a larger value of $\b$ at which the matrix has an eigenvalue in the open upper semicircle. By the index drop at that value, including the endpoint case in the proof of Proposition \ref{omega deg}, and Corollary \ref{index omega decreas}, there exists some $\omega_0=e^{\sqrt{-1}\theta_{0}}, \theta_{0}\in(0,\pi)$ such that $i_{\omega_0}(\gamma_{\b,e}^{\alpha})>0$. Using the formula in \cite[Lemma~2.8]{hu2010morse} once again, we obtain
$$\frac{e(\gamma_{\b,e}^{\alpha}(\Theta_{\alpha}(e)))}{2}\geq |i_{1}(\gamma_{\b,e}^{\alpha})-i_{\omega_0}(\gamma_{\b,e}^{\alpha})|+|i_{\omega_0}(\gamma_{\b,e}^{\alpha})-i_{-1}(\gamma_{\b,e}^{\alpha})|\geq2.$$
Therefore, all eigenvalues of the matrix $\gamma_{\b,e}^{\alpha}(\Theta_{\alpha}(e))$ must lie on the unit circle. If $\omega_0$ is not an eigenvalue of $\gamma_{\b,e}^{\alpha}(\Theta_{\alpha}(e))$, by an argument similar to that in (i), there exist $\omega_1=e^{\sqrt{-1}\theta_{1}}$, $\theta_{1}\in(\theta_{0},\pi)$ and $\omega_2=e^{\sqrt{-1}\theta_{2}}$, $\theta_{2}\in(0,\theta_0)$ such that
\begin{equation*}
	(S^{+}_{\gamma_{\beta,e}^{\alpha}(\Theta_{\alpha}(e))}(\omega_1),S^{-}_{\gamma_{\beta,e}^{\alpha}(\Theta_{\alpha}(e))}(\omega_1))=(0,1),
\quad
(S^{+}_{\gamma_{\beta,e}^{\alpha}(\Theta_{\alpha}(e))}(\omega_2),S^{-}_{\gamma_{\beta,e}^{\alpha}(\Theta_{\alpha}(e))}(\omega_2))=(1,0).
\end{equation*}
Therefore we have $\gamma_{\b,e}^{\alpha}(\Theta_{\alpha}(e))\approx R(\theta_1)\diamond R(2\pi-\theta_2)$. If $\omega_0$ is an eigenvalue, then by the lower semicontinuity of $i_{\omega}(\gamma_{\b,e}^{\alpha})$, there exists $\hat{\omega}_0$ near $\omega_0$ which is not an eigenvalue of $\gamma_{\b,e}^{\alpha}(\Theta_{\alpha}(e))$ such that $i_{\hat{\omega}_0}(\gamma_{\b,e}^{\alpha})>0$. This proves the statement.

(vi) In this case, $i_{-1}(\gamma_{\b,e}^{\alpha})=0$, $i_{1}(\gamma_{\b,e}^{\alpha})=1$. And the analysis is analogous to case (i).
\end{proof}
\begin{thm}\label{thm:normal formal 01curve}
	The normal forms of the matrix $\gamma_{\b,e}^{\alpha}(\Theta_{\alpha}(e))$ along the degenerate curves give the following results:

\begin{longtable}{|c|c|c|c|}
\hline
&Parameter range & Normal form & Stability \\
\hline
\endfirsthead

\hline
&Parameter range & Normal form & Stability \\
\hline
\endhead

	(\romannumeral1)&$\b=\beta_2<\beta_{s}$ & \makecell{$N_1(1,1)\diamond R(\theta)$ \\ $\theta\in(\pi,2\pi)$} & \makecell {spectrally stable \\ and  linearly unstable} \\
	\hline
(\romannumeral2)
& $\beta_{s}<\b=\beta_2<\beta_{m}$
& \makecell{$N_1(1,1)\diamond D(\lambda)$ \\ $-1\neq\lambda<0$}
& linearly unstable \\
	\hline
	(\romannumeral3)&$\b=\beta_{s}=\beta_2<\beta_{m}$ & \makecell{$ N_1(1,1)\diamond N_1(-1,1)$} &  \makecell {spectrally stable \\ and  linearly unstable} \\
	\hline	
	(\romannumeral4)&$\beta_{s}<\b=\beta_2=\beta_{m}$ & \makecell{$ N_1(1,1)\diamond N_1(-1,-1)$} & \makecell {spectrally stable \\ and  linearly unstable} \\
	\hline	
	(\romannumeral5)& $\beta_{m}<\b=\beta_2<\beta_{k}$ & \makecell{$ N_1(1,1)\diamond R(\theta)$ \\ $\theta\in(0,\pi)$} & \makecell {spectrally stable \\ and  linearly unstable} \\
	\hline	
	\multirow{2}{*}[-5pt]{(\romannumeral6)}& \multirow{2}{*}[-5pt]{$\beta_{m}<\b=\beta_2=\beta_{k}$}            
	& \makecell{$ N_1(1,-1)\diamond D(\lambda)$ \\ $0<\lambda\neq1$} & linearly unstable             \\ \cline{3-4}
	& &\makecell{$ M_2(1,c)$\\ $c_1,c_2\in\mathbb{R}$ and $c_2\neq 0$} & \makecell {spectrally stable \\ and  linearly unstable} \\ 
	\hline	
	(\romannumeral7)&\makecell{$\b=\beta_{s}<\beta_{m},$ \\  $\b=\beta_{s}<\beta_2$} & \makecell{$N_1(-1,1)\diamond D(\lambda)$ \\ $0<\lambda\neq1$} &  linearly unstable \\
	\hline
		(\romannumeral8)&$\beta_2<\b=\beta_{s}<\beta_{m}$ & \makecell{$ N_1(-1,1)\diamond R(\theta)$ \\ $\theta\in(\pi,2\pi)$} & \makecell {spectrally stable \\ and  linearly unstable} \\
	\hline
	(\romannumeral9)&$\beta_2<\b=\beta_{s}=\beta_{m}<\beta_{k}$ & \makecell{$ -I_2\diamond R(\theta)$ \\ $\theta\in(\pi,2\pi)$} &  linearly stable \\
	\hline
	(\romannumeral10)&$\beta_{s}<\b=\beta_{m}<\beta_2$           
	& \makecell{$ N_1(-1,-1)\diamond D(\lambda)$ \\ $0<\lambda\neq1$} & linearly unstable           \\ 
	\hline	
	(\romannumeral11)&$\b=\beta_{s}=\beta_{m}<\beta_2$           
	&\makecell{$ -I_2\diamond D(\lambda)$\\ $0<\lambda\neq 1$} &  linearly unstable \\

\hline	
	(\romannumeral12)&$\b=\beta_{s}=\beta_{m}=\beta_2$           
	&\makecell{$ -I_2\diamond N_{1}(1,1)$} &   \makecell {spectrally stable \\ and  linearly unstable} \\

	\hline	
		(\romannumeral13)&\makecell{$\beta_{s}<\b=\beta_{m}<\beta_{k}$ \\and $\b=\beta_{m}>\beta_2$} & \makecell{$ N_1(-1,-1)\diamond R(\theta)$ \\ $\theta\in(\pi,2\pi)$} &  \makecell {spectrally stable \\ and  linearly unstable} \\
	\hline
		(\romannumeral14)&\makecell{$\beta_{s}\leq\beta_{m}<\b=\beta_{k}$ \\and $\beta_2<\b=\beta_{k}$} & \makecell{$ N_2(e^{\sqrt{-1}\theta},b)$ \\ $\theta\in(0,\pi)$ and $b=\begin{pmatrix}b_1&b_2\\b_3&b_4\end{pmatrix}$ \\satisfying $(b_2-b_3)\sin\theta>0$} &  \makecell {spectrally stable \\ and  linearly unstable} \\
	\hline
	\multirow{2}{*}[-5pt]{(\romannumeral15)}&\multirow{2}{*}[-5pt]{\makecell{$\beta_{s}<\b=\beta_{m}=\beta_k$\\ $\beta_2<\beta_{k}$}}            
	& \makecell{$ N_1(-1,1)\diamond D(\lambda)$ \\ $-1\neq\lambda<0$} & linearly unstable             \\ \cline{3-4}
	& &\makecell{$M_2(-1,c)$ \\ $c_1,c_2\in\mathbb{R}$ and $c_2\neq 0$} & \makecell {spectrally stable \\ and  linearly unstable} \\ 
	\hline	
	(\romannumeral16)&\makecell{$\b=\beta_{s}=\beta_{m}=\beta_{k},$ \\ $\beta_2<\beta_{k}$}
	& \makecell{$ N_1(-1,1)\diamond N_1(-1,1)$} & \makecell {spectrally stable \\ and  linearly unstable} \\
	\hline	
\end{longtable}
\end{thm}
\begin{proof}
	The proofs of (ix), (xiv) and (xv) are analogous to those of items (ii), (iv) and (v) of \cite[Theorem~1.8]{hu2014linear}, so we omit them here.
	
	(i) Note that $\nu_{1}(\gamma_{\b_{2}(e,1),e}^{\alpha})=1$, $i_1(\gamma_{\b_{2}(e,1),e}^{\alpha})=0$ and $i_{-1}(\gamma_{\b_{2}(e,1),e}^{\alpha})=2$. As the limiting case of cases (i) and (ii) of Theorem \ref{thm:normal form 01inter}, the matrix $\gamma_{\b_{2}(e,1),e}^{\alpha}(\Theta_{\alpha}(e))$ must have all eigenvalues in $\mathbb{U}$, and the normal form of $\gamma_{\b_{2}(e,1),e}^{\alpha}(\Theta_{\alpha}(e))$ is either $M_2(1,c)$ for some $c_2\neq0$, or $N_1(1,a)\diamond R(\theta)$ for some $a\in\{-1,1\}$ and $\theta\in(\pi,2\pi)$.
	
	If $\gamma_{\b_{2}(e,1),e}^{\alpha}(\Theta_{\alpha}(e))\approx M_2(1,c)$ for some $c_2\neq 0$,  then its basic normal form is $N_1(1,b)\diamond D(\lambda)$ for some $b\in\{1,-1\}$ and $\lambda\neq \pm1$. Therefore we can obtain the following contradiction
		\begin{align*}
			2&=i_{-1}(\gamma_{\b_{2}(e,1),e}^{\alpha})-i_1(\gamma_{\b_{2}(e,1),e}^{\alpha})\\
			&=S^{+}_{\gamma_{\b_{2}(e,1),e}^{\alpha}(\Theta_{\alpha}(e))}(1)-S^{-}_{\gamma_{\b_{2}(e,1),e}^{\alpha}(\Theta_{\alpha}(e))}(-1)<2.
		\end{align*}
Therefore, this case cannot occur, and $\gamma_{\b_{2}(e,1),e}^{\alpha}(\Theta_{\alpha}(e))$ must be $ N_1(1,a)\diamond R(\theta)$ for some $a\in\{-1,1\}$ and $\theta\in(\pi,2\pi)$. Applying the splitting number formula again, we deduce that $a=1$. So $\gamma_{\b_{2}(e,1),e}^{\alpha}(\Theta_{\alpha}(e))$ is spectrally stable and linearly unstable.

(ii) Note that $\nu_{1}(\gamma_{\b_{2}(e,1),e}^{\alpha})=1$, $i_1(\gamma_{\b_{2}(e,1),e}^{\alpha})=0$ and $i_{-1}(\gamma_{\b_{2}(e,1),e}^{\alpha})=1$. As the limiting case of cases (iii) and (iv) of Theorem \ref{thm:normal form 01inter}, the matrix must satisfy $\gamma_{\b_{2}(e,1),e}^{\alpha}(\Theta_{\alpha}(e))\approx N_1(1,a)\diamond D(\lambda)$ for some $a\in\{1,-1\}$ and $-1\neq \lambda<0$. Applying the splitting number formula, we obtain $a=1$.

(iii) Note that $\nu_{1}(\gamma_{\b_{2}(e,1),e}^{\alpha})=1$, $\nu_{-1}(\gamma_{\b_{2}(e,1),e}^{\alpha})=1$, $i_1(\gamma_{\b_{2}(e,1),e}^{\alpha})=0$ and $i_{-1}(\gamma_{\b_{2}(e,1),e}^{\alpha})=1$. $\gamma_{\b_{2}(e,1),e}^{\alpha}(\Theta_{\alpha}(e))$ must be $ N_1(1,a)\diamond N_1(-1,b)$ for some $a$ and $b\in\{-1,1\}$. Applying the splitting number formula, we obtain $a=1$, $b=1$.

(iv) Note that $\nu_{1}(\gamma_{\b_{2}(e,1),e}^{\alpha})=1$, $\nu_{-1}(\gamma_{\b_{2}(e,1),e}^{\alpha})=1$, $i_1(\gamma_{\b_{2}(e,1),e}^{\alpha})=0$ and $i_{-1}(\gamma_{\b_{2}(e,1),e}^{\alpha})=0$. $\gamma_{\b_{2}(e,1),e}^{\alpha}(\Theta_{\alpha}(e))$ must be $ N_1(1,a)\diamond N_1(-1,b)$ for some $a$ and $b\in\{-1,1\}$. For fixed $e$ and $\b$ just below $\b_2(e,1)=\b_{m,-1}(e)$, case (iii) of Theorem \ref{thm:normal form 01inter} gives a hyperbolic matrix with all $\omega$-indices equal to $1$. At $\b=\b_2(e,1)$ the only eigenvalues are $1$ and $-1$, so the $\omega$-index remains $1$ for each $\omega$ in the open upper semicircle. Thus the splitting numbers $S^+(1)$ and $S^-(-1)$ are both $1$, which gives $a=1$, $b=-1$.

(v) Note that $\nu_{1}(\gamma_{\b_{2}(e,1),e}^{\alpha})=1$, $\nu_{-1}(\gamma_{\b_{2}(e,1),e}^{\alpha})=0$, $i_1(\gamma_{\b_{2}(e,1),e}^{\alpha})=0$ and $i_{-1}(\gamma_{\b_{2}(e,1),e}^{\alpha})=0$. As the limiting case of cases (v) and (vi) of Theorem \ref{thm:normal form 01inter}, the matrix $\gamma_{\b_{2}(e,1),e}^{\alpha}(\Theta_{\alpha}(e))$ must have all eigenvalues in $\mathbb{U}$, and the normal form of $\gamma_{\b_{2}(e,1),e}^{\alpha}(\Theta_{\alpha}(e))$ is either $M_2(1,c)$ for some $c_2\neq0$, or $N_1(1,a)\diamond R(\theta)$ for some $a\in\{-1,1\}$ and $\theta\in(0,\pi)$.

Since $\b_{2}(e,1)<\b_k(e)$, a slight increase in $\b$ puts us in case (v) of Theorem \ref{thm:normal form 01inter}. By its proof and Corollary \ref{index omega decreas}, there exists some $\omega_0=e^{\sqrt{-1}\theta_0}$, $\theta_0\in(0,\pi)$, such that $i_{\omega_0}(\gamma_{\b_{2}(e,1),e}^{\alpha})>0$. If $\gamma_{\b_{2}(e,1),e}^{\alpha}(\Theta_{\alpha}(e))\approx M_2(1,c)$ for some $c_2\neq0$, then $1$ is its only eigenvalue. Thus the index is constant on $\mathbb{U}\setminus\{1\}$, giving
$$0<i_{\omega_0}(\gamma_{\b_{2}(e,1),e}^{\alpha})=i_{-1}(\gamma_{\b_{2}(e,1),e}^{\alpha})=0,$$
a contradiction.

Therefore, this case cannot occur, and $\gamma_{\b_{2}(e,1),e}^{\alpha}(\Theta_{\alpha}(e))$ must be $ N_1(1,a)\diamond R(\theta)$ for some $a\in\{-1,1\}$ and $\theta\in(0,\pi)$. Applying the splitting number formula again, we deduce that $a=1$. So $\gamma_{\b_{2}(e,1),e}^{\alpha}(\Theta_{\alpha}(e))$ is spectrally stable and linearly unstable.

(vi) Note that $\nu_{1}(\gamma_{\b_{2}(e,1),e}^{\alpha})=1$, $\nu_{-1}(\gamma_{\b_{2}(e,1),e}^{\alpha})=0$, $i_1(\gamma_{\b_{2}(e,1),e}^{\alpha})=0$ and $i_{-1}(\gamma_{\b_{2}(e,1),e}^{\alpha})=0$. For a fixed $e\in[0,1)$, if $\b>\b_k(e)$, then the matrix $\gamma_{\b,e}^{\alpha}(\Theta_{\alpha}(e))$ is hyperbolic. As a limit from this region and from case (vi) of Theorem \ref{thm:normal form 01inter}, the matrix $\gamma_{\b_{k}(e),e}^{\alpha}(\Theta_{\alpha}(e))$ must satisfy either $\gamma_{\b_{k}(e),e}^{\alpha}(\Theta_{\alpha}(e))\approx M_2(1,c)$ for some $c_2\neq0$, or $\gamma_{\b_{k}(e),e}^{\alpha}(\Theta_{\alpha}(e))\approx N_1(1,a)\diamond D(\lambda)$ for some $a\in\{-1,1\}$ and $0<\lambda\neq1$. Applying the splitting number formula, in the latter case we obtain $a=-1$.

(vii) Note that $\nu_{-1}(\gamma_{\b_{s,-1}(e),e}^{\alpha})=1$, $i_1(\gamma_{\b_{s,-1}(e),e}^{\alpha})=1$ and $i_{-1}(\gamma_{\b_{s,-1}(e),e}^{\alpha})=1$. This is the limiting case of (i) and (iii) of Theorem \ref{thm:normal form 01inter}, and the analysis is analogous to that in (ii).

(viii) Note that $\nu_{-1}(\gamma_{\b_{s,-1}(e),e}^{\alpha})=1$, $i_1(\gamma_{\b_{s,-1}(e),e}^{\alpha})=0$ and $i_{-1}(\gamma_{\b_{s,-1}(e),e}^{\alpha})=1$. As the limiting case of cases (ii) and (iv) of Theorem \ref{thm:normal form 01inter}, the matrix $\gamma_{\b_{s,-1}(e),e}^{\alpha}(\Theta_{\alpha}(e))$ must have all eigenvalues in $\mathbb{U}$, and the normal form of $\gamma_{\b_{s,-1}(e),e}^{\alpha}(\Theta_{\alpha}(e))$ is either $M_2(-1,c)$ for some $c_2\neq0$, or $N_1(-1,a)\diamond R(\theta)$ for some $a\in\{-1,1\}$ and $\theta\in(\pi,2\pi)$.

If $\gamma_{\b_{s,-1}(e),e}^{\alpha}(\Theta_{\alpha}(e))\approx M_2(-1,c)$ for some $c_2\neq 0$,  then its basic normal form is $N_1(-1,b)\diamond D(\lambda)$ for some $b\in\{1,-1\}$ and $\lambda\neq \pm1$. Therefore we can obtain the following contradiction
\begin{align*}
	1&=i_{-1}(\gamma_{\b_{s,-1}(e),e}^{\alpha})-i_1(\gamma_{\b_{s,-1}(e),e}^{\alpha})\\
	&=S^{+}_{\gamma_{\b_{s,-1}(e),e}^{\alpha}(\Theta_{\alpha}(e))}(1)-S^{-}_{\gamma_{\b_{s,-1}(e),e}^{\alpha}(\Theta_{\alpha}(e))}(-1)\leq0.
\end{align*}
Therefore, this case cannot occur, and $\gamma_{\b_{s,-1}(e),e}^{\alpha}(\Theta_{\alpha}(e))$ must be $ N_1(-1,a)\diamond R(\theta)$ for some $a\in\{-1,1\}$ and $\theta\in(\pi,2\pi)$. Applying the splitting number formula again, we deduce that $a=1$. So $\gamma_{\b_{s,-1}(e),e}^{\alpha}(\Theta_{\alpha}(e))$ is spectrally stable and linearly unstable.

(x) Note that $\nu_{-1}(\gamma_{\b_{m,-1}(e),e}^{\alpha})=1$, $i_1(\gamma_{\b_{m,-1}(e),e}^{\alpha})=1$ and $i_{-1}(\gamma_{\b_{m,-1}(e),e}^{\alpha})=0$. As the limiting case of cases (iii) and (vi) of Theorem \ref{thm:normal form 01inter}, the matrix must satisfy $\gamma_{\b_{m,-1}(e),e}^{\alpha}(\Theta_{\alpha}(e))\approx N_1(-1,a)\diamond D(\lambda)$ for some $a\in\{1,-1\}$ and $0<\lambda\neq1$. Applying the splitting number formula, we deduce that $a=-1$.

(xi) Note that $\nu_{-1}(\gamma_{\b_{m,-1}(e),e}^{\alpha})=2$, $i_1(\gamma_{\b_{m,-1}(e),e}^{\alpha})=1$ and $i_{-1}(\gamma_{\b_{m,-1}(e),e}^{\alpha})=0$. Since $1$ is not an eigenvalue, the odd $1$-index gives $\det(\gamma_{\b_{m,-1}(e),e}^{\alpha}(\Theta_{\alpha}(e))-I_4)<0$, so there is a positive real reciprocal pair. Since the geometric multiplicity of $-1$ is $2$, we obtain $\gamma_{\b_{m,-1}(e),e}^{\alpha}(\Theta_{\alpha}(e))\approx (-I_2)\diamond D(\lambda)$ for some $0<\lambda\neq1$, and it is linearly unstable.

(xii) Note that $\nu_{-1}(\gamma_{\b_{m,-1}(e),e}^{\alpha})=2$, $\nu_{1}(\gamma_{\b_{m,-1}(e),e}^{\alpha})=1$, $i_1(\gamma_{\b_{m,-1}(e),e}^{\alpha})=0$ and $i_{-1}(\gamma_{\b_{m,-1}(e),e}^{\alpha})=0$. The normal form of $\gamma_{\b_{m,-1}(e),e}^{\alpha}(\Theta_{\alpha}(e))$ is $-I_2\diamond N_1(1,a)$. Applying the splitting number formula, we deduce that $a=1$. So $\gamma_{\b_{m,-1}(e),e}^{\alpha}(\Theta_{\alpha}(e))$ is spectrally stable and linearly unstable.
 	
(xiii) Note that $\nu_{-1}(\gamma_{\b_{m,-1}(e),e}^{\alpha})=1$, $i_1(\gamma_{\b_{m,-1}(e),e}^{\alpha})=0$ and $i_{-1}(\gamma_{\b_{m,-1}(e),e}^{\alpha})=0$. As the limiting case of cases (iv) and (v) of Theorem \ref{thm:normal form 01inter}, the matrix $\gamma_{\b_{m,-1}(e),e}^{\alpha}(\Theta_{\alpha}(e))$ must have all eigenvalues in $\mathbb{U}$, and the normal form of $\gamma_{\b_{m,-1}(e),e}^{\alpha}(\Theta_{\alpha}(e))$ is either $M_2(-1,c)$ for some $c_2\neq0$, or $N_1(-1,a)\diamond R(\theta)$ for some $a\in\{-1,1\}$ and $\theta\in(\pi,2\pi)$.

Since $\b_{m,-1}(e)<\b_k(e)$, the argument in (v) gives some $\omega_0=e^{\sqrt{-1}\theta_0}$, $\theta_0\in(0,\pi)$, such that $i_{\omega_0}(\gamma_{\b_{m,-1}(e),e}^{\alpha})>0$. If $\gamma_{\b_{m,-1}(e),e}^{\alpha}(\Theta_{\alpha}(e))\approx M_2(-1,c)$ for some $c_2\neq0$, then $-1$ is its only eigenvalue. Thus the index is constant on $\mathbb{U}\setminus\{-1\}$, giving
$$0<i_{\omega_0}(\gamma_{\b_{m,-1}(e),e}^{\alpha})=i_1(\gamma_{\b_{m,-1}(e),e}^{\alpha})=0,$$
a contradiction.
Therefore, this case cannot occur, and $\gamma_{\b_{m,-1}(e),e}^{\alpha}(\Theta_{\alpha}(e))$ must be $ N_1(-1,a)\diamond R(\theta)$ for some $a\in\{-1,1\}$ and $\theta\in(\pi,2\pi)$. Applying the splitting number formula again, we deduce that $a=-1$. So $\gamma_{\b_{m,-1}(e),e}^{\alpha}(\Theta_{\alpha}(e))$ is spectrally stable and linearly unstable. 

(xvi) As in \cite[Theorem~1.8 (vi)]{hu2014linear}, the candidates are $N_1(-1,1)\diamond N_1(-1,1)$ and $M_2(-1,c)$ with $c_2=0$. Here $i_1=i_{-1}=0$. If $M=\gamma_{\b,e}^{\alpha}(\Theta_{\alpha}(e))\approx M_2(-1,c)$ with $c_2=0$, then $-1$ is its only eigenvalue, so the splitting number formula gives $S^-_M(-1)=0$.
In the symplectic basis $(e_1,e_4,e_3,-e_2)$, however, $M_2(-1,c)$ has diagonal blocks $-I_2$ and upper right block $\bigl(\begin{smallmatrix}c_1&-1\\-1&0\end{smallmatrix}\bigr)$. This symmetric block has determinant $-1$ and is congruent to $\operatorname{diag}(1,-1)$. Hence $M\approx N_1(-1,1)\diamond N_1(-1,-1)$, giving $S^-_M(-1)=1$, a contradiction.
\end{proof}

\subsection{The case $1\leq \a<2$}

For $\a\in[1,2)$, the analysis of the normal form of the matrix $\gamma_{\b,e}^{\alpha}(\Theta_{\alpha}(e))$ is exactly the same as in the case $\a=1$ in \cite{hu2014linear}. The $\b_k(e)$ in this section is the same as that defined in equation \eqref{bk}. Note that for $\a\in[1,2)$, this $\b_k(e)$ coincides with the definition given in \cite{hu2014linear}. We state the following results:
\begin{thm}\label{thm:normal form 12inter}
When $\a\in[1,2)$, for the normal forms of $\gamma_{\b,e}^{\alpha}(\Theta_{\alpha}(e))$, we have the following results:
	\par\vspace{10pt}
\noindent
	\begin{tabular}{|c|c|c|c|}
	\hline
	&Parameter range & Normal form & Stability \\
	\hline
	(i)&$0<\b<\beta_{s}$ & \makecell{$R(\theta_{1})\diamond R(\theta_2)$\\$\theta_1,\theta_2\in(\pi,2\pi)$} & linearly stable \\
	\hline
	(ii)&$\beta_{s}<\b<\beta_{m}$ & \makecell{$D(\lambda)\diamond R(\theta)$\\$0>\lambda\neq-1$ and $\theta\in(\pi,2\pi)$} &  linearly unstable \\
	\hline	
	 (iii)&$\beta_{m}<\b<\b_{k}$  & \makecell{$R(\theta_{1})\diamond R(\theta_2)$ \\ $\theta_1\in(0,\pi) $ and $\theta_2\in(\pi,2\pi)$\\ with $2\pi-\theta_{2}<\theta_1$} &  linearly stable \\
	\hline	
\end{tabular}
\end{thm}

\begin{thm}\label{thm:normal form 12curve}
The normal forms of the matrix $\gamma_{\b,e}^{\alpha}(\Theta_{\alpha}(e))$ along the degenerate curves give the following results:
\par\vspace{10pt}
\noindent
		\begin{tabular}{|c|c|c|c|}
	\hline
	&Parameter range & Normal form & Stability \\
	\hline
		 (i)&$\b=\beta_{s}<\beta_{m}$ & \makecell{$ N_1(-1,1)\diamond R(\theta)$ \\ $\theta\in(\pi,2\pi)$} & \makecell {spectrally stable \\ and  linearly unstable} \\
	\hline
	(ii)&$\b=\beta_{s}=\beta_{m}<\b_k$ & \makecell{$ -I_2\diamond R(\theta)$ \\ $\theta\in(\pi,2\pi)$} &  linearly stable \\
	\hline
		(iii)&\makecell{$\beta_{s}<\b=\beta_{m}<\b_k$ } & \makecell{$ N_1(-1,-1)\diamond R(\theta)$ \\ $\theta\in(\pi,2\pi)$} &  \makecell {spectrally stable \\ and  linearly unstable} \\
	\hline
		(iv)&\makecell{$\beta_{s}\leq\beta_{m}<\b=\beta_{k}$ } & \makecell{$ N_2(e^{\sqrt{-1}\theta},b)$ \\ $\theta\in(0,\pi)$ and $b=\begin{pmatrix}b_1&b_2\\b_3&b_4\end{pmatrix}$ \\satisfying $(b_2-b_3)\sin\theta>0$} &  \makecell {spectrally stable \\ and  linearly unstable} \\
	\hline
	\multirow{2}{*}[-5pt]{(v)}&\multirow{2}{*}[-5pt]{\makecell{ $\beta_{s}<\b=\beta_{m}=\beta_k$}}            
	& \makecell{$ N_1(-1,1)\diamond D(\lambda)$ \\ $-1\neq\lambda<0$} & linearly unstable             \\ \cline{3-4}
	& &\makecell{$M_2(-1,c)$ \\ $c_1,c_2\in\mathbb{R}$ and $c_2\neq 0$} & \makecell {spectrally stable \\ and  linearly unstable} \\ 
	\hline	
	(vi)&$\b=\beta_{s}=\beta_{m}=\beta_{k}$
	& \makecell{$ N_1(-1,1)\diamond N_1(-1,1)$} & \makecell {spectrally stable \\ and  linearly unstable} \\
	\hline	
	
\end{tabular}

\end{thm}

In (vi), $i_1=i_{-1}=0$, so the argument in the proof of Theorem~\ref{thm:normal formal 01curve} (xvi) again excludes $M_2(-1,c)$ with $c_2=0$.

For $\alpha=1$, Hu, Wu, and Zhu~\cite{huWuZhuSeparation2026} proved that $\beta_{s,-1}(e)<\beta_{m,-1}(e)$ for $0<e<1$. Thus cases (ii) and (vi) of Theorem~\ref{thm:normal form 12curve} do not occur in the Newtonian case.
    \appendix
\addtocontents{toc}{\protect\setcounter{tocdepth}{1}}
\section{The Maslov-type index theory}\label{Appendix_A}
Let $(\mathbb{R}^{2n},\Omega)$ be the standard symplectic vector space with coordinates $(x_1,\cdots,x_n,y_1,\cdots,y_n)$ and the symplectic form $\Omega=\sum_{i=1}^n \mathrm{d}x_i\wedge \mathrm{d}y_i$. Let $J=\begin{pmatrix}
	0 & -I_n\\
	I_n & 0
\end{pmatrix}$
be the standard symplectic matrix, where $I_n$ is the identity matrix on $\mathbb{R}^n$.

As usual, the symplectic group $\mathrm{Sp}(2n)$ is defined by
\begin{equation*}
	\mathrm{Sp}(2n)=\bigl\{M\in\mathrm{GL}(2n,\mathbb{R})\,\big|\, M^T J M=J\bigr\},
\end{equation*}
whose topology is induced from that of $\mathbb{R}^{4n^2}$. For $\tau>0$, we are interested in paths in $\mathrm{Sp}(2n)$:
\begin{equation*}
	\mathcal{P}_\tau(2n)=\bigl\{\gamma\in C([0,\tau],\mathrm{Sp}(2n))\,\big|\, \gamma(0)=I_{2n}\bigr\},
\end{equation*}
which is equipped with the topology of uniform convergence. For any $\omega\in \mathbb{U}$ and $M\in\mathrm{Sp}(2n)$, the following real function was introduced in \cite{long1999bott}:
\begin{equation*}D_\omega(M)=(-1)^{n-1}\overline{\omega}^{\,n}\det(M-\omega I_{2n}).
\end{equation*}
Thus for any $\omega\in\mathbb{U}$, the following codimension $1$ hypersurface in $\mathrm{Sp}(2n)$ is defined (\cite{long1999bott}):
\begin{equation*}
	\mathrm{Sp}(2n)_\omega^0=\bigl\{M\in\mathrm{Sp}(2n)\,\big|\, D_\omega(M)=0\bigr\}.
\end{equation*}
For any $M\in\mathrm{Sp}(2n)_\omega^0$, we define a co‑orientation of $\mathrm{Sp}(2n)_\omega^0$ at $M$ by the positive direction $\frac{\mathrm{d}}{\mathrm{d}t}Me^{tJ}\big|_{t=0}$ of the path $Me^{tJ}$ with $0\leq t\leq \varepsilon$ and $\varepsilon$ being a small enough positive number. Let
\begin{align*}
	\mathrm{Sp}(2n)_\omega^*&=\mathrm{Sp}(2n)\setminus \mathrm{Sp}(2n)_\omega^0,\quad
	\mathcal{P}_{\tau,\omega}^*(2n)=\bigl\{\gamma\in\mathcal{P}_\tau(2n)\,\big|\, \gamma(\tau)\in\mathrm{Sp}(2n)_\omega^*\bigr\},\\
	\mathcal{P}_{\tau,\omega}^0(2n)&=\mathcal{P}_\tau(2n)\setminus \mathcal{P}_{\tau,\omega}^*(2n).
\end{align*}
For any two continuous paths $\xi$ and $\eta:[0,\tau]\to \text{Sp}(2n)$ with $\xi(\tau)=\eta(0)$, we define their concatenation by:
\begin{equation*}
	\eta*\xi(t)=
\begin{cases}
	\xi(2t), & \text{if } 0\le t\le \tau/2,\\
	\eta(2t-\tau), & \text{if } \tau/2\le t\le \tau.
\end{cases}
\end{equation*}
Given any two $2m_k\times 2m_k$ matrices of square block form
$M_k=\begin{pmatrix}A_k & B_k\\ C_k & D_k\end{pmatrix}$ with $k=1,2$,
the symplectic sum of $M_1$ and $M_2$ is defined (cf. \cite{long1999bott,long2002index}) by the following $2(m_1+m_2)\times 2(m_1+m_2)$ matrix $M_1\diamond M_2$:
\begin{equation}\label{eq:symplectic-sum}
	M_1\diamond M_2=
	\begin{pmatrix}
		A_1 & 0 & B_1 & 0\\
		0 & A_2 & 0 & B_2\\
		C_1 & 0 & D_1 & 0\\
		0 & C_2 & 0 & D_2
	\end{pmatrix},
\end{equation}
and $M^{\diamond k}$ denotes the $k$ copy $\diamond$-sum of $M$.
For any two paths $\gamma_j\in \mathcal P_\tau(2n_j)$ with $j=0$ and $1$, let
$\gamma_0\diamond\gamma_1(t)=\gamma_0(t)\diamond\gamma_1(t)$ for all $t\in[0,\tau]$.

As in \cite{long2002index}, for $\lambda\in\mathbb R\setminus\{0\}$, $a\in\mathbb R$, $\theta\in(0,\pi)\cup(\pi,2\pi)$,
$b=\begin{pmatrix}b_1 & b_2\\ b_3 & b_4\end{pmatrix}$ with $b_i\in\mathbb R$ for $i=1,\cdots,4$,
and $c_j\in\mathbb R$ for $j=1,2$, we denote respectively some normal forms by
\begin{equation*}
	\begin{aligned}
	D(\lambda)&=\begin{pmatrix}\lambda & 0\\ 0 & \lambda^{-1}\end{pmatrix},
	\quad
	R(\theta)=\begin{pmatrix}\cos\theta & -\sin\theta\\ \sin\theta & \cos\theta\end{pmatrix},\\[4pt]
	N_1(\lambda,a)&=\begin{pmatrix}\lambda & a\\ 0 & \lambda\end{pmatrix},
	\quad
	N_2(e^{\sqrt{-1}\theta},b)=\begin{pmatrix}R(\theta) & b\\ 0 & R(\theta)\end{pmatrix},\\[6pt]
	M_2(\lambda,c)&=
	\begin{pmatrix}
		\lambda & 1 & c_1 & 0\\
		0 & \lambda & c_2 & (-\lambda)c_2\\
		0 & 0 & \lambda^{-1} & 0\\
		0 & 0 & -\lambda^{-2} & \lambda^{-1}
	\end{pmatrix}.
\end{aligned}
\end{equation*}
For $N_1(\lambda,a)$ we require $\lambda=\pm1$, and for $N_2(e^{\sqrt{-1}\theta},b)$ we require $R(\theta)^Tb$ to be symmetric and $b_2\ne b_3$.
Here $N_2(e^{\sqrt{-1}\theta},b)$ is \textit{trivial} if $(b_2-b_3)\sin\theta>0$, or \textit{non-trivial} if $(b_2-b_3)\sin\theta<0$, in the sense of Definition 1.8.11 on p.~41 of \cite{long2002index}.
Note that by Theorem 1.5.1 on p.~24--25 and (1.4.7)--(1.4.8) on p.~18 of \cite{long2002index}, when $\lambda=-1$ there hold
\begin{equation*}
	\begin{aligned}
	c_2\neq 0 &\quad \text{if and only if } \dim\ker(M_2(-1,c)+I)=1,\\
	c_2=0 &\quad \text{if and only if } \dim\ker(M_2(-1,c)+I)=2.
\end{aligned}
\end{equation*}
Note that we have $N_1(\lambda,a)\approx N_1(\lambda,a/|a|)$ for $a\in\mathbb R\setminus\{0\}$ by symplectic coordinate change, because
\begin{equation*}
	\begin{pmatrix}
	1/\sqrt{|a|} & 0\\
	0 & \sqrt{|a|}
\end{pmatrix}
\begin{pmatrix}
	\lambda & a\\
	0 & \lambda
\end{pmatrix}
\begin{pmatrix}
	\sqrt{|a|} & 0\\
	0 & 1/\sqrt{|a|}
\end{pmatrix}
=
\begin{pmatrix}
	\lambda & a/|a|\\
	0 & \lambda
\end{pmatrix}.
\end{equation*}

\begin{defi}(\cite{long1999bott,long2002index})\label{def:homo}
	For any $\omega \in \mathbb{U}$ and $M \in \Sp(2n)$, define
	\begin{equation}
		\nu_\omega(M) = \dim_{\mathbb{C}} \ker_{\mathbb{C}}(M - \omega I_{2n}).
	\end{equation}
    
	For every $M \in \Sp(2n)$ and $\omega \in \mathbb{U}$, as in Definition 1.8.5 on p.~38 of \cite{long2002index}, we define the $\omega$-homotopy set $\Omega_\omega(M)$ of $M$ in $\Sp(2n)$ by
	\[
	\Omega_\omega(M) = \{N \in \Sp(2n)\mid \nu_\omega(N)=\nu_\omega(M)\},
	\]
	and the homotopy set $\Omega(M)$ of $M$ in $\Sp(2n)$ by
	\[
	\begin{aligned}
		\Omega(M) = \bigl\{N\in \Sp(2n)\,\big|\,& \sigma(N)\cap \mathbb{U}=\sigma(M)\cap \mathbb{U},\text{ and }\\
		& \nu_\lambda(N)=\nu_\lambda(M),\ \forall\lambda\in \sigma(M)\cap \mathbb{U}\bigr\}.
	\end{aligned}
	\]
	We denote by $\Omega^0(M)$ (or $\Omega_\omega^0(M)$) the path connected component of $\Omega(M)$ ($\Omega_\omega(M)$) which contains $M$, and call it the homotopy component (or $\omega$-homotopy component) of $M$ in $\Sp(2n)$. Following Definition 5.0.1 on p.~111 of \cite{long2002index}, for $\omega\in \mathbb{U}$ and $\gamma_i\in \mathcal P_\tau(2n)$ with $i=0,1$, we write $\gamma_0\sim_\omega \gamma_1$ if $\gamma_0$ is homotopic to $\gamma_1$ via a homotopy map $h\in C([0,1]\times[0,\tau],\Sp(2n))$ such that $h(0)=\gamma_0$, $h(1)=\gamma_1$, $h(s)(0)=I$, and $h(s)(\tau)\in \Omega_\omega^0(\gamma_0(\tau))$ for all $s\in[0,1]$. We also write $\gamma_0\sim \gamma_1$ if $h(s)(\tau)\in \Omega^0(\gamma_0(\tau))$ for all $s\in[0,1]$ is further satisfied.

$M$ is called \emph{$\omega$-degenerate}
(\emph{$\omega$-non-degenerate} respectively) if $\nu_\omega(M) > 0$
($\nu_\omega(M) = 0$ respectively). When $\omega = 1$ and if there is no
confusion, we shall simply omit the subindex $1$ and say just
\emph{degenerate} or \emph{non-degenerate}. In this paper, for any $M$ and $N \in \mathrm{Sp}(2n)$, we write $M \approx N$ if $M = P^{-1}NP$ holds for some $P \in \mathrm{Sp}(2n)$, that is, $N$ can be obtained from $M$ by a symplectic coordinate change.
Recall that as defined in Chapter~1 of~\cite{long2002index}, the normal form of an
$M \in \mathrm{Sp}(2n)$ is the simplest matrix $N \in \mathrm{Sp}(2n)$
satisfying $N \approx M$ (cf.~Theorem~1.7.3 on p.~36 of~\cite{long2002index}).
Recall also that as introduced in Definition~1.8.9 and Theorem~1.8.10
on p.~41 of~\cite{long2002index} (cf.~Definition~\ref{def:homo} ), the basic normal form of an $M \in \mathrm{Sp}(2n)$ is the simplest matrix $N \in \Omega^0(M)$. It yields the homotopically simplest form of $M$ based on the normal form of $M$ for eigenvalues in $\mathbb{U}$.
	
	Following Definition 1.8.9 in p.~41 of \cite{long2002index}, we call the above matrices $D(\lambda)$, $R(\theta)$, $N_1(\lambda,a)$ and $N_2(\omega,b)$ basic normal forms of symplectic matrices. As proved in \cite{long1999bott} and \cite{long2000precise} (cf. Theorem 1.9.3 in p.~46 of \cite{long2002index}), every $M\in \Sp(2n)$ has its basic normal form decomposition in $\Omega^0(M)$ as a $\diamond$-sum of these basic normal forms. This is very important when we derive basic normal forms for $\gamma^\alpha_{\beta,e}(\Theta_\alpha(e))$ to compute the $\omega$-index $i_\omega(\gamma^\alpha_{\beta,e})$ of the path $\gamma^\alpha_{\beta,e}$ in Sections 4 and 7.
	
	We define a special continuous symplectic path $\xi_n \subset \Sp(2n)$ by
	\begin{equation}
		\xi_n(t)=
		\begin{pmatrix}
			2-\frac{t}{\tau} & 0\\
			0 & \big(2-\frac{t}{\tau}\big)^{-1}
		\end{pmatrix}
		^{\diamond n}
		\quad \text{for } 0\le t\le \tau.
		\label{2.3}
	\end{equation}
\end{defi}

\begin{defi}(\cite{long1999bott,long2002index})
	For any $\tau>0$ and $\gamma\in \mathcal P_\tau(2n)$, define
	\begin{equation}
		\nu_\omega(\gamma)=\nu_\omega(\gamma(\tau)).
			\end{equation}
	
	If $\gamma\in \mathcal P_{\tau,\omega}^*(2n)$, define
	\begin{equation}
		i_\omega(\gamma)=\bigl[\Sp(2n)^0_\omega: \gamma*\xi_n\bigr],
		\label{2.5}
	\end{equation}
	where the right hand side of \eqref{2.5} is the usual homotopy intersection number, and the orientation of $\gamma*\xi_n$ is its positive time direction under homotopy with fixed end points.
	
	If $\gamma\in \mathcal P_{\tau,\omega}^0(2n)$, we let $\mathcal F(\gamma)$ be the set of all open neighborhoods of $\gamma$ in $\mathcal P_\tau(2n)$, and define
	\begin{equation}
		i_\omega(\gamma)=\sup_{U\in \mathcal F(\gamma)}\inf\bigl\{i_\omega(\beta)\,\big|\, \beta\in U\cap \mathcal P_{\tau,\omega}^*(2n)\bigr\}.
	\end{equation}
	Then
	$\bigl(i_\omega(\gamma),\nu_\omega(\gamma)\bigr)\in \mathbb Z\times\{0,1,\dots,2n\}$
is called the index function of $\gamma$ at $\omega$.
\end{defi}

\begin{defi}(\cite{long1999bott,long2002index})
	For any $M\in \Sp(2n)$ and $\omega\in \mathbf{U}$, the splitting numbers $S_M^\pm(\omega)$ of $M$ at $\omega$ are defined by
	\begin{equation}\label{spnumber}
		S_M^\pm(\omega)=\lim_{\epsilon\to 0^+}i_{\omega\exp(\pm\sqrt{-1}\epsilon)}(\gamma)-i_\omega(\gamma),
		\end{equation}
	for any path $\gamma\in \mathcal P_\tau(2n)$ satisfying $\gamma(\tau)=M$.
\end{defi}

For splitting numbers, we have:

\begin{lem}(\cite{long1999bott,long2002index})
	Splitting numbers $S_M^\pm(\omega)$ are well defined, i.e., they are independent of the choice of the path $\gamma\in \mathcal P_\tau(2n)$ in \eqref{spnumber} satisfying $\gamma(\tau)=M$. For $\omega\in \mathbb{U}$ and $M\in \Sp(2n)$, splitting numbers $S_N^\pm(\omega)$ are constant for all $N\in \Omega^0(M)$.
\end{lem}

\begin{lem}(\cite{long1999bott}, \cite[p. 198--199]{long2002index})
	For $M\in \Sp(2n)$ and $\omega\in \mathbb{U}$, the following formulas hold. For the rotation blocks take $0<\theta<\pi$, and for $N_2(\omega,b)$ write $\omega=e^{\sqrt{-1}\theta}$ with $\theta\in(0,\pi)\cup(\pi,2\pi)$.

	\begin{equation*}
			\begin{aligned}
			S_M^\pm(\omega)&=0,\quad \text{if } \omega\notin \sigma(M),\\
		S_M^\pm(\omega)&=S_M^\mp(\bar{\omega}),\\
		0\le S_M^\pm(\omega)&\le \dim\ker(M-\omega I),\\
		S_M^+(\omega)+S_M^-(\omega)&\le \dim\ker(M-\omega I)^{2n},\quad \text{if } \omega\in \sigma(M),\\
		\big(S_{N_1(1,a)}^+(1),\, S_{N_1(1,a)}^-(1)\big)&=
		\begin{cases}
			(1,1), & \text{if } a=0,1,\\
			(0,0), & \text{if } a=-1,
		\end{cases}\\
		\big(S_{N_1(-1,a)}^+(-1),\, S_{N_1(-1,a)}^-(-1)\big)&=
		\begin{cases}
			(1,1), & \text{if } a=0,-1,\\
			(0,0), & \text{if } a=1,
		\end{cases}\\
		\big(S_{R(\theta)}^+(e^{\sqrt{-1}\theta}),\, S_{R(\theta)}^-(e^{\sqrt{-1}\theta})\big)&=(0,1),\\
		\big(S_{R(2\pi-\theta)}^+(e^{\sqrt{-1}\theta}),\, S_{R(2\pi-\theta)}^-(e^{\sqrt{-1}\theta})\big)&=(1,0),\\
		\big(S_{N_2(\omega,b)}^+(\omega),\, S_{N_2(\omega,b)}^-(\omega)\big)&=
		\begin{cases}
			(1,1), & \text{if } (b_2-b_3)\sin\theta<0,\\
			(0,0), & \text{if } (b_2-b_3)\sin\theta>0,
		\end{cases}
		\end{aligned}
	\end{equation*}
	
	For any $M_i\in \Sp(2n_i)$ with $i=0$ and $1$, there holds
	\begin{equation*}
		S_{M_0\diamond M_1}^\pm(\omega)=S_{M_0}^\pm(\omega)+S_{M_1}^\pm(\omega),\quad \forall\omega\in \mathbb{U}.
	\end{equation*}
\end{lem}

For any symplectic path $\gamma\in \mathcal P_\tau(2n)$ and $m\in \mathbb{N}$, we define its $m$-th iteration $\gamma^m\colon [0,m\tau]\to \Sp(2n)$ by
\begin{equation*}
	\gamma^m(t)=\gamma(t-j\tau)\gamma(\tau)^j,\quad \text{for } j\tau\le t\le (j+1)\tau,\ j=0,1,\dots,m-1.
\end{equation*}
The next Bott-type iteration formula is a basic tool for the geometric multiplicity of periodic orbits.

\begin{lem}(\cite[Theorem 9.2.1, p. 199]{long2002index})
	For any $z\in \mathbb{U}$,
	\begin{equation*}
		i_z(\gamma^m)=\sum_{\omega^m=z}i_\omega(\gamma).
	\end{equation*}
\end{lem}

For $M\in \Sp(2n)$, we denote by $e(M)$ the total algebraic multiplicity of all eigenvalues of $M$ on $\mathbf{U}$.

\begin{defi}
	For $M\in \Sp(2n)$, we say $M$ is linearly stable if $\|M^k\|$ is bounded for all $k\in \mathbb{N}$, and $M$ is spectrally stable if $e(M)=2n$.
\end{defi}

We refer to \cite{long2002index} for more details on this index theory of symplectic matrix paths and periodic solutions of Hamiltonian systems.

For $T>0$, suppose $x$ is a critical point of the functional
\begin{equation*}
	F(x)=\int_{0}^{T} L(t,x,\dot{x})\,dt,
\end{equation*}
where $F$ is assumed to be well defined and twice differentiable in a neighborhood of $x$ in $W^{1,2}(\mathbb R/T\mathbb Z,\mathbb R^{n})$, as in our application.
Here $L\in C^{2}((\mathbb R/T\mathbb Z)\times\mathbb R^{2n},\mathbb R)$ satisfies the strict Legendre condition $L_{p,p}(t,x,p)>0$. It is well known that $x$ satisfies the corresponding Euler-Lagrangian equation:
\begin{equation}\label{el equ}
	\frac{\mathrm{d}}{\mathrm{d}t}L_{p}(t,x,\dot{x})-L_{x}(t,x,\dot{x})=0,
\end{equation}
\begin{equation}\label{condition}
	x(0)=x(T),\quad \dot{x}(0)=\dot{x}(T).
\end{equation}

For such an extremal loop, define
\begin{equation*}
	P(t)=L_{p,p}(t,x(t),\dot{x}(t)),\quad
	Q(t)=L_{x,p}(t,x(t),\dot{x}(t)),\quad
	R(t)=L_{x,x}(t,x(t),\dot{x}(t)).
\end{equation*}
Note that
\begin{equation*}
	F''(x)=-\frac{\mathrm{d}}{\mathrm{d}t}\Bigl(P\frac{\mathrm{d}}{\mathrm{d}t}+Q\Bigr)+Q^{T}\frac{\mathrm{d}}{\mathrm{d}t}+R.
\end{equation*}

For $\omega\in \mathbb{U}$, set
\begin{equation*}
	D(\omega,T)=\bigl\{y\in W^{1,2}([0,T],\mathbb C^{n})\,\big|\, y(T)=\omega y(0)\bigr\}.
\end{equation*}
We define the $\omega$-Morse index $\phi_\omega(x)$ of $x$ to be the dimension of the largest negative definite subspace of
\begin{equation*}
	\langle F''(x)y_1,y_2\rangle,\quad \forall\, y_1,y_2\in D(\omega,T),
\end{equation*}
where the pairing is understood in the sense of the second variation on $D(\omega,T)$. For $\omega\in \mathbb{U}$, we also set
\begin{equation*}
	\overline{D}(\omega,T)=\bigl\{y\in W^{2,2}([0,T],\mathbb C^{n})\,\big|\,y(T)=\omega y(0),\,\dot{y}(T)=\omega\dot{y}(0)\bigr\}.
\end{equation*}
When $P$ and $Q$ are $C^1$, as in our application, $F''(x)$ is a self‑adjoint operator on $L^{2}([0,T],\mathbb C^{n})$ with domain $\overline{D}(\omega,T)$. We also define
\begin{equation*}
	\nu_\omega(x)=\dim\ker\bigl(F''(x)\bigr).
\end{equation*}

In general, for a self‑adjoint operator $A$ on the Hilbert space $\mathcal{H}$, we set $\nu(A)=\dim\ker(A)$ and denote by $\phi(A)$ its Morse index which is the maximum dimension of the negative definite subspace of the symmetric form $\langle A\cdot,\cdot\rangle$. When the negative spectrum of $A$ is discrete, the Morse index of $A$ is equal to the total multiplicity of the negative eigenvalues of $A$.

On the other hand, $\tilde{x}(t)=(\partial L/\partial \dot{x}(t),x(t))^{T}$ is the solution of the corresponding Hamiltonian system of \eqref{el equ}--\eqref{condition}, and its fundamental solution $\gamma(t)$ is given by
\begin{equation}
	\dot{\gamma}(t)=J B(t)\gamma(t),
\end{equation}
\begin{equation}
	\gamma(0)=I_{2n},
\end{equation}
with
\begin{equation}
	B(t)=
	\begin{pmatrix}
		P^{-1}(t) & -P^{-1}(t)Q(t)\\
		-Q(t)^{T}P^{-1}(t) & Q(t)^{T}P^{-1}(t)Q(t)-R(t)
	\end{pmatrix}.
\end{equation}

\begin{lem}\label{maslov and morse}(\cite[p.~172]{long2002index})
	For the $\omega$-Morse index $\phi_\omega(x)$ and nullity $\nu_\omega(x)$ of the solution $x=x(t)$ and the $\omega$-Maslov-type index $i_\omega(\gamma)$ and nullity $\nu_\omega(\gamma)$ of the symplectic path $\gamma$ corresponding to $\tilde{x}$, for any $\omega\in \mathbb{U}$, we have
	\begin{equation}
		\phi_\omega(x)=i_\omega(\gamma),\quad \nu_\omega(x)=\nu_\omega(\gamma).
	\end{equation}
\end{lem}

A generalization of the above lemma to arbitrary boundary conditions is given in \cite{hu2009index}. For more information on these topics, we refer to \cite{long2002index}.

\section{Nondegeneracy conditions in Martínez--Samà--Simó's framework}\label{Appendix_B}
The results of Martínez--Samà--Simó in \cite{martinezAnalysisStabilityFamily2006} assume suitable nondegeneracy conditions.
In this appendix, we will discuss the nondegeneracy conditions for triangular homographic solutions with $0<\alpha<2$.
We will prove that degeneracy only appears at finitely many values of the mass parameter $\beta_{t}$ for each fixed $\alpha \in (0 , 2)$ and each fixed sufficiently small $\epsilon>0$. 

\subsection{Notation}\label{sec:notation}
To make the argument self-contained, we recall the definitions and symbols we need according to  \cite{martinezAnalysisStabilityFamily2006}.
For the application to the planar three-body problem, the authors in Section 6 of \cite{martinezAnalysisStabilityFamily2006} used the generalized true anomaly $f$ as the independent variable.
As in \cite{martinezAnalysisStabilityFamily2006}, we normalize the force constant to one and use dots for derivatives with respect to $f$.
Let $r (t)$ be the radial scale of the triangular homographic solution for a given angular momentum $\omega>0$ and energy $E_{K}$.
Define $g \coloneqq \omega^{\frac{2}{2 - \alpha}} r^{- 1} .$ Then $g (f)$ is a periodic solution of the following equation (equation (71) in \cite{martinezAnalysisStabilityFamily2006})
\begin{equation}
	\ddot{z} = z^{\alpha - 1} - z = - \frac{\mathrm{d} \mathcal{U} (z)}{\mathrm{d} z} ,
	\label{eq_z}
\end{equation}
where
$\mathcal{U} (z) = \frac{z^{2}}{2} - \frac{z^{\alpha}}{\alpha} 
	\coloneqq z^{\alpha} V (z)$
with
$V (z) = - \frac{1}{\alpha} + \frac{z^{2 - \alpha}}{2} \coloneqq \gamma + z^{s} V_{1} (z)$, $\gamma = - \frac{1}{\alpha}$ and $s = 2 - \alpha$ appearing in assumptions (A1) and (A2) in \cite{martinezAnalysisStabilityFamily2006}.
Hence, the positive value $z_{a} = (\frac{2}{\alpha})^{\frac{1}{s}}$ is determined by $V (z_{a}) = 0$.
The corresponding energy of $g$ is
$E = \frac{\dot{g}^{2}}{2} + \frac{g^{2}}{2} - \frac{g^{\alpha}}{\alpha} 
	= \omega^{\frac{2 \alpha}{2 - \alpha}} E_{K}$.

In the singular limit $e = 1$, one has $E = 0$.
Let $g_{0}$ denote the increasing branch on the zero-energy level, with the collision singularity chosen at $f = 0$.
Then the scaled reciprocal radius is given by
\begin{equation}
	g_{0} (f) = z_{a} \left(\sin \left(\frac{s}{2} f \right) \right)^{\frac{2}{s}} , 
	\quad 0 \le f \le f_{a} ,
	\label{eq_g-0}
\end{equation}
where the turning anomaly is
$f_{a} = \frac{\pi}{s}$.
In particular,
$g_{0} (0) = 0, \, g_{0} (f_{a}) = z_{a} , \, \dot{g}_{0} (f_{a}) = 0$.

After introducing the blown-up variable $q = g^{\frac{s}{2}}$ and blown-up time $\mathrm{d} f = q \mathrm{d} \tau$ in Sections 2 and 3 of \cite{martinezAnalysisStabilityFamily2006}, at the turning point,
\begin{equation}
	q_{a} = z_{a}^{\frac{2 - \alpha}{2}} 
	= \sqrt{\frac{2}{\alpha}} , 
	\quad 
	Q_{p} = (2 - \alpha) \sqrt{- 2 \gamma} 
	= (2 - \alpha) \sqrt{\frac{2}{\alpha}} 
	= s q_{a} .
	\label{eq_val-turing-point}
\end{equation}
Choosing $\tau = 0$ at the turning point, along the zero-energy heteroclinic branch $\gamma_{+}$, we have
\begin{equation}
	q (\tau) 
	= \frac{q_{a}}{\cosh \left(\frac{Q_{p} \tau}{2}\right)} , 
	\quad 
	Q (\tau) 
	= Q_{p} \tanh \left(\frac{Q_{p} \tau}{2} \right) .
	\label{eq_q_Q}
\end{equation}
These actually are $q_{L_{2}}$ and $Q_{L_{2}}$ in \cite{martinezAnalysisStabilityFamily2006} and we omit the subscript for convenience.
Thus $\tau \to - \infty$ corresponds to collision, whereas $\tau = 0$ corresponds to the turning point $g_{0} = z_{a}$.
From the construction in \cite{martinezAnalysisStabilityFamily2006}, fix a sufficiently small auxiliary section $q = \epsilon$ and let $\tau_{\epsilon} > 0$ be determined by $q (- \tau_{\epsilon}) = \epsilon .$
Here $\tau_{\epsilon}$ is $\tau_{L_{2}}$ in \cite{martinezAnalysisStabilityFamily2006}.

According to \cite{martinezAnalysisStabilityFamily2006}, the coefficients $d_{g}$ and $e_{g}$ are given in Lemma 5 (p. 663) and its proof (p. 669):
$d_{g} = x_{11}$ and $e_{g} = \det X_{1}$.
Here the $2 \times 2$ matrix $X_{1} = \begin{pmatrix}x_{11} & x_{12} \\ x_{21} & x_{22}\end{pmatrix}$ is given by $A_{2} = \begin{pmatrix}X_{1} & X_{2} \\ X_{3} & X_{4}\end{pmatrix}$ with
$A_{2} = P^{T} Z_{2} (0)^{T} G_{M} Z_{2} (0) P$.

In the following, we give the expression of $d_{g}$ and $e_{g}$ in detail for triangular homographic solutions.
In Appendix A of \cite{martinezAnalysisStabilityFamily2006}, the authors showed that the two parameters $\lambda_{1}$ and $\lambda_{2}$ are the roots of
$\lambda^{2} - (\alpha + 2) \lambda + \frac{\beta_{t}}{4} = 0$.
Here $\beta_{t} = 3 (\alpha + 2)^{2} (m_{1} m_{2} + m_{1} m_{3} + m_{2} m_{3})$ for each fixed $\alpha \in (0 , 2)$ with $m_1+m_2+m_3=1$ and $m_j \geq 0$.
For convenience, let $\Lambda \coloneqq \alpha + 2$ and $\mu \coloneqq \lambda_{2} \le \lambda_{1}$.
Then
\begin{equation}
	\lambda_{1} = \Lambda - \mu , \quad 
	\beta_{t} = 4 \mu (\Lambda - \mu) , \quad 
	0 \le \mu \le \frac{\Lambda}{2} .
	\label{eq_mu_beta_t}
\end{equation}

Obviously, the endpoint $\mu = 0$ is the boundary corresponding to $\beta_{t} = 0$; for strictly positive masses, one has $\mu > 0$.
The function $\mu \mapsto \beta_{t}$ is strictly increasing in $\mu$ from $[0 , \frac{\Lambda}{2}]$ onto $[0 , \Lambda^{2}]$.
Then the dependence of $d_{g}$ and $e_{g}$ on the parameter $\beta_{t}$ can be given by $\mu$.
To follow the convention of \cite{martinezAnalysisStabilityFamily2006}, we reflect the second coordinate, $(x,y)\mapsto(x,-y)$, reversing the sign of the gyroscopic term of Section 3 without changing the characteristic multipliers.
We write the matrix $Z_{2} (\tau)$ as $Z_{\epsilon} (\tau ; \mu)$, which is the fundamental matrix of the linear system along $\gamma_{+}$
\begin{equation}
	u' = B (\tau ; \mu) u ,
	\label{eq_limiting_variational_equation}
\end{equation}
with
\begin{equation}
	B (\tau ; \mu) = 
	\begin{pmatrix}
		0 & 0 & 1 & 0 \\ 
		0 & 0 & 0 & 1 \\ 
		\Lambda - \mu & 0 & - \frac{Q (\tau)}{2} & - 2 q (\tau) \\ 
		0 & \mu & 2 q (\tau) & - \frac{Q (\tau)}{2}
	\end{pmatrix}
	\label{eq_matrix_B_tau_mu}
\end{equation}
such that $Z_{\epsilon} (- \tau_{\epsilon} ; \mu) = I_{4} .$
This is equation (21) in \cite{martinezAnalysisStabilityFamily2006}.

Let $\hat{\lambda} = \frac{\gamma s^{2}}{8} = - \frac{s^{2}}{8 \alpha} ,$ then
\begin{equation}
	\beta_{j} (\mu) 
	= \sqrt{1 - \frac{\lambda_{j} (\mu)}{\hat{\lambda}}} 
	= \sqrt{1 + \frac{8 \alpha \lambda_{j} (\mu)}{s^{2}}} , 
	\quad 
	\rho_{j}^{\pm} (\mu) 
	= \frac{Q_{p}}{4} \big(1 \pm \beta_{j} (\mu) \big) , 
	\quad j = 1 , 2 .
	\label{eq_evalue-Bp}
\end{equation}
Define
\begin{equation}
	P_{+} (\mu) = 
	\begin{pmatrix}
		1 & 0 \\
		0 & 1 \\ 
		\rho_{1}^{+} (\mu) & 0 \\ 
		0 & \rho_{2}^{+} (\mu)
	\end{pmatrix} 
	= 
	\begin{pmatrix}
		p_{1}^{+} (\mu) & p_{2}^{+} (\mu)
	\end{pmatrix} ,
	\label{eq_matrix_P_plus}
\end{equation}
which are the first two columns of the matrix $P$ in \cite{martinezAnalysisStabilityFamily2006} (p. 661).
Finally, let
$G_{M} = 
	\begin{pmatrix}
		- 2 q_{a} \mathcal{K} & \mathcal{G} \\ 
		\mathcal{G} & O_{2}
	\end{pmatrix}$
where 
	$\mathcal{G} = 
	\begin{pmatrix}
		- 1 & 0 \\ 
		0 & 1
	\end{pmatrix}$ and 
	$\mathcal{K} = 
	\begin{pmatrix}
		0 & 1 \\ 
		1 & 0
	\end{pmatrix}$.
The upper-left block of the matrix $A_{2}$ is
	$X_{1} (\mu) = P_{+} (\mu)^{T} Z_{\epsilon} (0 ; \mu)^{T} G_{M} Z_{\epsilon} (0 ; \mu) P_{+} (\mu)$
and the coefficients $d_{g}$ and $e_{g}$ are given by $d_{g} (\mu) \coloneqq (X_{1} (\mu))_{11}$ and $e_{g} (\mu) \coloneqq \det X_{1} (\mu)$.
Let $Z_{\epsilon} (0 ; \mu) P_{+} (\mu) = 
	\begin{pmatrix}
		y_{1} (\mu) & y_{2} (\mu)
	\end{pmatrix}$.
Substitution into the definition of $X_{1}$ yields
\begin{equation*}
	X_{1} (\mu) = 
	\begin{pmatrix}
		y_{1}^{T} G_{M} y_{1} & y_{1}^{T} G_{M} y_{2} \\ 
		y_{2}^{T} G_{M} y_{1} & y_{2}^{T} G_{M} y_{2}
	\end{pmatrix} .
\end{equation*}
Consequently, the two nondegeneracy coefficients are
\begin{equation}
	d_{g , \epsilon} (\alpha , \mu) = y_{1}^{T} G_{M} y_{1} , 
	\quad 
	e_{g , \epsilon} (\alpha , \mu) = (y_{1}^{T} G_{M} y_{1}) (y_{2}^{T} G_{M} y_{2}) - (y_{1}^{T} G_{M} y_{2})^{2} .
	\label{eq_def_d_g_e_g}
\end{equation}
Here, we write explicitly the $\epsilon$ as a subscript to show the coefficients are dependent on the auxiliary section $q = \epsilon$.
When there is no confusion, $\alpha$ and $\epsilon$ are omitted.
In Proposition~\ref{prop:finitez_zeros}, we also use $d_{g,\epsilon}(\alpha,\beta_{t}) = d_{g,\epsilon}(\alpha,\mu(\beta_{t}))$ and $e_{g,\epsilon}(\alpha,\beta_{t}) = e_{g,\epsilon}(\alpha,\mu(\beta_{t}))$ where $\mu(\beta_{t})$ is the inverse $\beta_{t} \mapsto \mu$ for convenience.

\subsection{The analyticity of $d_{g}$ and $e_{g}$ in $\mu$}\label{sec:real-analysis}

\begin{lem}\label{lem:real-analytic}
	For every fixed $\alpha \in (0 , 2)$ and an admissible $\epsilon > 0$, the functions $d_{g} (\mu)$ and $e_{g} (\mu)$ can be extended to real-analytic functions on an open neighborhood of $I_{\alpha} \coloneqq [0 , \frac{\Lambda}{2}]$.
\end{lem}

\begin{proof}
	By definition, we consider each term in $A_{2}$.
	First, we prove that the matrix $Z_{\epsilon} (0 ; \mu)$ is holomorphic in $\mu$.
	The coefficient matrix in \eqref{eq_matrix_B_tau_mu} of the linear system can be written as
	\begin{equation*}
		B (\tau ; \mu) = B_{0} (\tau) + \mu B_{1} ,
	\end{equation*}
	where
	\begin{equation}
		B_{0} (\tau) = 
		\begin{pmatrix}
			0 & 0 & 1 & 0 \\ 
			0 & 0 & 0 & 1 \\ 
			\Lambda & 0 & - \frac{Q (\tau)}{2} & - 2 q (\tau) \\ 
			0 & 0 & 2 q (\tau) & - \frac{Q (\tau)}{2}
		\end{pmatrix} , \quad
		B_{1} = 
		\begin{pmatrix}
			0 & 0 & 0 & 0 \\ 
			0 & 0 & 0 & 0 \\ 
			- 1 & 0 & 0 & 0 \\ 
			0 & 1 & 0 & 0
		\end{pmatrix} .
		\label{eq_B_1}
	\end{equation}
	Thus the matrix $B (\tau ; \mu)$ is entire in the complex parameter $\mu$.

	The integral equation associated with \eqref{eq_limiting_variational_equation} for the fundamental matrix $Z_{\epsilon} (\tau ; \mu)$ is
	\begin{equation*}
		Z_{\epsilon} (\tau ; \mu) = I_{4} + \int_{- \tau_{\epsilon}}^{\tau} B (s ; \mu) Z_{\epsilon} (s ; \mu) \mathrm{d} s .
	\end{equation*}
	The interval of integration $[- \tau_{\epsilon} , \tau]$ is finite and independent of $\mu$.
	By the Peano--Baker series in \cite{PeanoBakerSeries2011a} for nonautonomous linear systems, the solution can be given by the series
	\begin{equation}
		Z_{\epsilon} (\tau ; \mu) = I_{4} + \sum_{n = 1}^{\infty} Z_{n} (\tau ; \mu) ,
		\label{eq_Peano_Baker_series}
	\end{equation}
	where
	\begin{equation*}
		Z_{n} (\tau ; \mu) \coloneqq \int_{- \tau_{\epsilon}}^{\tau} B (s_{1} ; \mu) \int_{- \tau_{\epsilon}}^{s_{1}} B (s_{2} ; \mu) \cdots \int_{- \tau_{\epsilon}}^{s_{n - 1}} B (s_{n} ; \mu) \mathrm{d} s_{n} \cdots \mathrm{d} s_{2} \mathrm{d} s_{1} .
	\end{equation*}

	In the above integral, every term of the integrand is holomorphic in $\mu$. If $L \subset \mathbb{C}$ is compact,
	then $\exists M_{L} > 0$ such that $\sup_{\tau \in [- \tau_{\epsilon} , 0] , \mu \in L} \lVert B (\tau ; \mu) \rVert \le M_{L}$,
	where the matrix norm is defined as the usual linear operator norm. Therefore, the $n$th term satisfies
	\begin{equation*}
		\lVert Z_{n} (\tau ; \mu) \rVert \le \frac{(M_{L} \tau_{\epsilon})^{n}}{n!}
	\end{equation*}
	by induction. Hence, the Peano--Baker series \eqref{eq_Peano_Baker_series} converges locally uniformly in $\mu$.
	It follows that the function $Z_{\epsilon} (0 ; \mu)$ is holomorphic in $\mu$.

	Second, we prove that the matrix $P_{+} (\mu)$ is holomorphic in $\mu$.
	Since $\lambda_{1} (\mu) = \Lambda - \mu$ and $\lambda_{2} (\mu) = \mu$
	are entire and the arguments of the square roots $1 + \frac{8 \alpha \lambda_{j} (\mu)}{s^{2}}$ $(j = 1 , 2)$
	are strictly positive on $I_{\alpha}$, a sufficiently small complex neighborhood of this interval contains no zero of the arguments. Therefore,
	the positive square-root branches extend
	holomorphically to a complex neighborhood of $I_{\alpha}$. Hence $P_{+} (\mu)$ in \eqref{eq_matrix_P_plus} is real-analytic in the neighborhood of $I_{\alpha}$.

	As a consequence, the entries of
	$X_{1} (\mu) = P_{+} (\mu)^{T} Z_{\epsilon} (0 ; \mu)^{T} G_{M} Z_{\epsilon} (0 ; \mu) P_{+} (\mu)$
	are analytic in a neighborhood of $I_{\alpha}$. Therefore, both
	$d_{g} (\mu) = (X_{1} (\mu))_{11}$ and $e_{g} (\mu) = \det X_{1} (\mu)$
	are real analytic on an open neighborhood of $I_{\alpha}$.
\end{proof}

\subsection{An asymptotic estimate for the linear system}\label{sec:aymptotics}
The proof that $d_{g}$ is nontrivial uses the strong unstable solution selected at the collision equilibrium.
We first establish the parameter-dependent asymptotics needed for both the collision first variation and comparison with the finite section.

\begin{lem}\label{lem:strong_Jost_solu}
	There are a real neighborhood $J$ of $\mu = 0$, constants $C > 0$, $0 < \kappa_{1} < \frac{Q_{p}}{2}$, and a unique solution $u_{J} (\tau ; \mu)$ of the linear equation \eqref{eq_limiting_variational_equation} such that
	\begin{equation*}
		u_{J} (\tau ; \mu) = e^{\rho_{1}^{+} (\mu) \tau} [p_{1}^{+} (\mu) + r (\tau ; \mu)]
	\end{equation*}
	where $\lVert r (\tau ; \mu) \rVert + \lVert r_{\mu} (\tau ; \mu) \rVert \le C e^{\kappa_{1} \tau}$ uniformly for $\mu \in J$ and $\tau \le 0$.
	Moreover, the map $\mu \mapsto u_{J} (0 ; \mu)$ is real analytic.
\end{lem}

\begin{proof}
	The coefficient matrix can be written as $B (\tau ; \mu) = B_{p} (\mu) + R (\tau) ,$
	where
	\begin{equation*}
		B_{p} (\mu) \coloneqq \lim_{\tau \to - \infty} B (\tau ; \mu) = \begin{pmatrix}0 & 0 & 1 & 0 \\ 0 & 0 & 0 & 1 \\ \Lambda - \mu & 0 & \frac{Q_{p}}{2} & 0 \\ 0 & \mu & 0 & \frac{Q_{p}}{2}\end{pmatrix}
	\end{equation*}
	and
	\begin{equation*}
		R (\tau) \coloneqq \begin{pmatrix}O_{2} & O_{2} \\ O_{2} & B_{11}\end{pmatrix} , \quad B_{11} = \begin{pmatrix}- \frac{1}{2} (Q (\tau) + Q_{p}) & - 2 q (\tau) \\ 2 q (\tau) & - \frac{1}{2} (Q (\tau) + Q_{p})\end{pmatrix} .
	\end{equation*}
	From the explicit expressions for $q (\tau)$ and $Q (\tau)$ given in \eqref{eq_q_Q}, one immediately obtains $\lvert q (\tau) \rvert \le 2 q_{a} e^{\kappa \tau}$ and $\lvert Q (\tau) + Q_{p} \rvert \le 2 Q_{p} e^{2 \kappa \tau}$ for $\tau \le 0$ with $\kappa \coloneqq \frac{s q_{a}}{2} = \frac{Q_{p}}{2} > 0$.
	Hence, there is a constant $C_{R} > 0$ such that
	\begin{equation}
		\lVert R (\tau) \rVert \le C_{R} e^{\kappa \tau}
		\label{eq_decay_R}
	\end{equation}
	for $\tau \le 0$ and uniformly for $\mu$ since $R$ is actually independent of $\mu$.

	Due to \cite{martinezAnalysisStabilityFamily2006}, the eigenvalues of $B_{p} (\mu)$ are given in \eqref{eq_evalue-Bp} and are real.
	At $\mu = 0$, $\lambda_{1} = \Lambda$ and $\lambda_{2} = 0 .$ We have
	$\beta_{1} (0) = \frac{3 \alpha + 2}{s}$ and $\beta_{2} (0) = 1$.
	Using $Q_{p} = s q_{a}$ given in \eqref{eq_val-turing-point}, the eigenvalues are
	\begin{equation}
		\begin{aligned}
			\rho_{1}^{+} (0) & = \frac{Q_{p}}{4} (1 + \beta_{1} (0)) = \frac{\Lambda Q_{p}}{2 s} = \frac{\Lambda q_{a}}{2} , \quad & \rho_{1}^{-} (0) & = \frac{Q_{p}}{4} (1 - \beta_{1} (0)) = - \frac{\alpha Q_{p}}{s} \\
			\rho_{2}^{+} (0) & = \frac{Q_{p}}{4} (1 + \beta_{2} (0)) = \frac{Q_{p}}{2} = \frac{s q_{a}}{2} , \quad & \rho_{2}^{-} (0) & = \frac{Q_{p}}{4} (1 - \beta_{2} (0)) = 0 .
		 \end{aligned}
		\label{eq_evalues-mu-0}
	\end{equation}
	Therefore, the eigenvalues are all simple and
	\begin{equation}
		\rho_{1}^{+} (0) > \rho_{2}^{+} (0) > \rho_{2}^{-} (0) = 0 > \rho_{1}^{-} (0)
		\label{eq_evalue-Bp-0}
	\end{equation}
	since $\Lambda = \alpha + 2 > 2 - \alpha = s$ for $\alpha \in (0 , 2)$.
	According to \cite{katoPerturbationTheoryLinear1995}, we obtain that there is a small neighborhood $J$ of $\mu = 0$ such that $\rho_{1}^{+} (\mu)$ is a simple eigenvalue of $B_{p} (\mu)$ and is strictly larger than the other eigenvalues for $\mu \in J$.
	Let $M (\mu) = B_{p} (\mu) - \rho_{1}^{+} (\mu) I_{4}$.
	Then $M (\mu)$ has a simple eigenvalue of zero and three eigenvalues less than $- \gamma_g$ for a constant $\gamma_g > 0$.
	Consequently, there is a constant $C_{M} > 0$ such that
	\begin{equation}
		\lVert e^{M (\mu) t} \rVert \le C_{M} , \quad t \ge 0
		\label{eq_bound-M_mu}
	\end{equation}
	uniformly on $J$.
	Moreover, the restriction of $e^{M (\mu) t}$ to the complementary subspace of the eigenspace with respect to $\rho_{1}^{+} (\mu)$ decays exponentially like $e^{- \gamma_g t}$.

	Let $u = e^{\rho_{1}^{+} (\mu) \tau} w$. Then the equation \eqref{eq_limiting_variational_equation} is reduced to
	\begin{equation}
		w' = M (\mu) w + R (\tau) w .
		\label{eq_w-equ}
	\end{equation}
	If $w$ is a solution to \eqref{eq_w-equ} satisfying $w (\tau ; \mu) \to p_{1}^{+} (\mu)$ as $\tau \to - \infty$, then $w$ is a fixed point of the integral equation
	\begin{equation}
		w (\tau ; \mu) = p_{1}^{+} (\mu) + \int_{- \infty}^{\tau} e^{M (\mu) (\tau - s)} R (s) w (s ; \mu) \mathrm{d} s .
		\label{eq_fixed_pt_w}
	\end{equation}
	In the following, we prove that the fixed point $w$ exists and satisfies the asymptotic estimate in the lemma.
	Let
	$r (\tau ; \mu) \coloneqq w (\tau ; \mu) - p_{1}^{+} (\mu) .$
	Then $r$ needs to satisfy

	\begin{equation}
		r (\tau ; \mu) = \int_{- \infty}^{\tau} e^{M (\mu) (\tau - s)} R (s) [p_{1}^{+} (\mu) + r (s ; \mu)] \mathrm{d} s
		\label{eq_fixed_pt_r}
	\end{equation}
	Choosing $0 < \kappa_{1} < \min \{\kappa , \gamma_g\} ,$ for a fixed $\tau_{0} < 0$, we define the space
	\begin{equation*}
		X_{\kappa_{1} , \tau_{0}} = 
		\left\{
			r \in C \left((- \infty , \tau_{0}] , \mathbb{R}^{4} \right) \,\middle| \, 
			\lVert r \rVert_{\kappa_{1} , \tau_{0}} \coloneqq \sup_{\tau \le \tau_{0}} e^{- \kappa_{1} \tau} \lVert r (\tau) \rVert < \infty
		\right\} .
	\end{equation*}
	Using the right-hand side of \eqref{eq_fixed_pt_r}, we define the integral operator by
	\begin{equation}
		\left(\mathcal{F}_{\mu} r \right) (\tau) 
		\coloneqq \int_{- \infty}^{\tau} e^{M (\mu) (\tau - s)} R (s) [p_{1}^{+} (\mu) + r (s)] \, \mathrm{d} s .
		\label{eq_map_F}
	\end{equation}
	By the decay of $R$ in \eqref{eq_decay_R} and boundedness in \eqref{eq_bound-M_mu}, $\mathcal{F}_{\mu}$ is well-defined and a contraction map from $X_{\kappa_{1} , \tau_{0}}$ to $X_{\kappa_{1} , \tau_{0}}$ for sufficiently negative $\tau_{0}$.
	Indeed, for any $r_{1} , r_{2} \in X_{\kappa_{1} , \tau_{0}}$ and $\tau \le \tau_{0}$, we have
	\begin{equation*}
		\begin{aligned}
			\lVert (\mathcal{F}_{\mu} r_{1} - \mathcal{F}_{\mu} r_{2}) (\tau) \rVert 
			\leq \frac{C_{M} C_{R}}{\kappa + \kappa_{1}} e^{(\kappa + \kappa_{1}) \tau} \lVert r_{1} - r_{2} \rVert_{\kappa_{1} , \tau_{0}} .
		\end{aligned}
	\end{equation*}
	Multiplying by $e^{- \kappa_{1} \tau}$ and taking the supremum over $\tau \le \tau_{0}$ gives
	\begin{equation*}
		\lVert \mathcal{F}_{\mu} r_{1} - \mathcal{F}_{\mu} r_{2} \rVert_{\kappa_{1} , \tau_{0}} \le L (\tau_{0}) \lVert r_{1} - r_{2} \rVert_{\kappa_{1} , \tau_{0}}
	\end{equation*}
	where $L (\tau_{0}) = \frac{C_{M} C_{R}}{\kappa + \kappa_{1}} e^{\kappa \tau_{0}} \to 0 \, (\tau_{0} \to - \infty) .$
	Hence, we may choose $\tau_{0} < 0$ sufficiently negative that
	$L (\tau_{0}) \le \frac{1}{2} .$
	Consequently, $\mathcal{F}_{\mu}$ is a contraction.
	Due to the contraction principle, for each $\mu \in J$, there is a unique solution $r$ of \eqref{eq_fixed_pt_r} with $\lVert r (\tau ; \mu) \rVert \le C_{r} e^{\kappa_{1} \tau}$ for $\tau \le \tau_{0}$.
	Consequently, there is a unique fixed point $w (\tau ; \mu) = p_{1}^{+} (\mu) + O (e^{\kappa_{1} \tau})$ for \eqref{eq_fixed_pt_w}.
	Hence,
	$u_{J} (\tau ; \mu) = e^{\rho_{1}^{+} (\mu) \tau} [p_{1}^{+} (\mu) + r (\tau ; \mu)] = e^{\rho_{1}^{+} (\mu) \tau} [p_{1}^{+} (\mu) + O (e^{\kappa_{1} \tau})]$
	is a solution to the linear equation \eqref{eq_limiting_variational_equation}.

	In the following, we give the asymptotic estimate of $r$ in the interval $[\tau_{0} , 0]$.
	Since $M (\mu) p_{1}^{+} (\mu) = 0$, substituting $w (\tau ; \mu)$ into \eqref{eq_w-equ} shows that the solution of \eqref{eq_fixed_pt_r} also satisfies
	\begin{equation}
		r' = [M (\mu) + R (\tau)] r + R (\tau) p_{1}^{+} (\mu)
		\label{eq_linear_eq-r}
	\end{equation}
	with the initial value $r (\tau_{0} ; \mu)$.
	Because it is a linear differential equation with continuous coefficients, the initial value problem has a unique solution on all of $[\tau_{0} , 0]$.
	Gronwall's inequality implies $\lVert r (\tau ; \mu) \rVert \le \tilde{C}_{r}$ for $(\tau ; \mu) \in [\tau_{0} , 0] \times J$ for some constant $\tilde{C}_{r}$.
	Therefore, $\lVert r (\tau ; \mu) \rVert \le \tilde{C}_{r} e^{- \kappa_{1} \tau_{0}} e^{\kappa_{1} \tau}$ for $\tau_{0} \le \tau \le 0$.
	Consequently, by taking $C_{1} = \max \{C_{r} , \tilde{C}_{r} e^{- \kappa_{1} \tau_{0}}\}$, we obtain
	\begin{equation*}
		\lVert r (\tau ; \mu) \rVert \le C_{1} e^{\kappa_{1} \tau} ,
		\qquad \forall \tau \in (- \infty , 0] .
	\end{equation*}

	Next, we consider the derivative of $r$ with respect to $\mu$. In a sufficiently small complex neighborhood of $\mu=0$, the eigenvalues of $M(\mu)$ remain simple, with one equal to zero and the others uniformly in the open left half-plane. Thus \eqref{eq_bound-M_mu} holds uniformly after shrinking this neighborhood. The iterates of \eqref{eq_map_F} starting at zero are holomorphic in $\mu$ and converge locally uniformly in the complexification of $X_{\kappa_{1},\tau_{0}}$ by the same contraction estimate. Hence $r$ is analytic in $\mu$ in this space, and also on $[\tau_0,0]$ by \eqref{eq_linear_eq-r} with analytic initial value $r(\tau_0;\mu)$.
	Let $z (\tau ; \mu) = \partial_{\mu} r (\tau ; \mu)$ for convenience.
	Differentiating \eqref{eq_linear_eq-r} in $\mu$ and using variation of constants with $z(\tau;\mu)\to0$ as $\tau\to-\infty$, we obtain
	\begin{equation}
		\begin{aligned}
			z (\tau ; \mu) & = \int_{- \infty}^{\tau} 
				e^{M (\mu) (\tau - s)} 
				\left[R (s) z (s ; \mu) + \frac{\mathrm{d} M (\mu)}{\mathrm{d} \mu} r (s ; \mu) + R (s) \frac{\mathrm{d} p_{1}^{+} (\mu)}{\mathrm{d} \mu} \right] \, \mathrm{d} s \\ 
			& \coloneqq (\mathcal{K}_{\mu} z) (\tau) + g_{\mu} (\tau)
		\end{aligned}
		\label{eq_z-dif_r}
	\end{equation}
	where
	\begin{equation*}
		\begin{aligned}
			(\mathcal{K}_{\mu} z) (\tau) & = \int_{- \infty}^{\tau} 
				e^{M (\mu) (\tau - s)} R (s) z (s ; \mu) \, \mathrm{d} s , \\ 
			g_{\mu} (\tau) & = \int_{- \infty}^{\tau} 
				e^{M (\mu) (\tau - s)} 
				\left[\frac{\mathrm{d} M (\mu)}{\mathrm{d} \mu} r (s ; \mu) + R (s) \frac{\mathrm{d} p_{1}^{+} (\mu)}{\mathrm{d} \mu} \right] \, \mathrm{d} s .
		\end{aligned}
	\end{equation*}
	Because $\frac{\mathrm{d} \rho_{1}^{+} (\mu)}{\mathrm{d} \mu} = - \frac{Q_{p} \alpha}{s^{2} \beta_{1} (\mu)}$ by the definition in \eqref{eq_evalue-Bp}, we have
	\begin{equation*}
		\frac{\mathrm{d} M (\mu)}{\mathrm{d} \mu} 
		= \frac{\mathrm{d} B_{p} (\mu)}{\mathrm{d} \mu} - \frac{\mathrm{d} \rho_{1}^{+} (\mu)}{\mathrm{d} \mu} I_{4} 
		= 
		\begin{pmatrix}
			0 & 0 & 0 & 0 \\ 
			0 & 0 & 0 & 0 \\ 
			- 1 & 0 & 0 & 0 \\ 
			0 & 1 & 0 & 0
		\end{pmatrix} 
		+ \frac{Q_{p} \alpha}{s^{2} \beta_{1} (\mu)} I_{4} .
	\end{equation*}
	Consequently, $\lVert \frac{\mathrm{d} M (\mu)}{\mathrm{d} \mu} \rVert \le \tilde{C}_{M}$ and $\lVert \frac{\mathrm{d} p_{1}^{+} (\mu)}{\mathrm{d} \mu} \rVert \le \tilde{C}_{M}$ uniformly for $\mu \in J$ with a constant $\tilde{C}_{M}$.
	Combining the exponential decay of $R$ in \eqref{eq_decay_R} and the solution $r \in X_{\kappa_{1} , \tau_{0}}$, we have $\lVert g_{\mu} (\tau) \rVert \le C_{g} e^{\kappa_{1} \tau}$ for $\tau \le \tau_{0}$ with some constant $C_{g} > 0$.
	This means that $g_{\mu} \in X_{\kappa_{1} , \tau_{0}}$.

	Note that the operator $\mathcal{K}_{\mu}$ on $X_{\kappa_{1} , \tau_{0}}$ is precisely the derivative of $\mathcal{F}_{\mu}$ in \eqref{eq_map_F} with respect to $r$.
	The contraction calculation for the $\mathcal{F}_{\mu}$ implies that the operator norm satisfies
	$\lVert \mathcal{K}_{\mu} \rVert_{\kappa_{1} , \tau_{0}} \le L (\tau_{0}) \le \frac{1}{2} .$
	Therefore, $I - \mathcal{K}_{\mu}$ is invertible with $\lVert (I - \mathcal{K}_{\mu})^{- 1} \rVert_{\kappa_{1} , \tau_{0}} \le 2$. Hence, by \eqref{eq_z-dif_r}, we have on $(- \infty , \tau_{0}]$,
	$z (\cdot ; \mu) = (I - \mathcal{K}_{\mu})^{- 1} g_{\mu} \in X_{\kappa_{1} , \tau_{0}}$
	with
	$\lVert z (\cdot ; \mu) \rVert_{\kappa_{1} , \tau_{0}} \le 2 \lVert g_{\mu} \rVert_{\kappa_{1} , \tau_{0}} .$
	Therefore, there is a constant $C_{2} > 0$ such that $\lVert \partial_{\mu} r (\tau ; \mu) \rVert \le C_{2} e^{\kappa_{1} \tau}$ for $\tau \le \tau_{0}$.
	Similar to $r$, $\partial_{\mu} r$ on $[\tau_{0} , 0]$ still has the exponential decay.

	Finally, we prove that the solution $u_{J} (0 ; \mu)$ is real analytic in $\mu \in J$. As shown above, the fixed point depends analytically on $\mu$.
	Moreover, the solution $r (\tau ; \mu)$ to \eqref{eq_linear_eq-r} on $(- \infty , \tau_{0}]$ is the unique fixed point of $\mathcal{F}_{\mu}$. Consequently, the solution $u_{J} (\tau ; \mu) = e^{\rho_{1}^{+} (\mu) \tau} [p_{1}^{+} (\mu) + r (\tau ; \mu)]$ is real analytic in $\mu \in J$ for $\tau \le \tau_{0}$.
	By an argument similar to that in the proof of Lemma~\ref{lem:real-analytic}, we have that the solution to the linear system \eqref{eq_limiting_variational_equation} with the real analytic initial value $u_{J} (\tau_{0} ; \mu)$ is real analytic in $\mu$ for $\tau \in (- \infty , 0]$.
	Hence, we complete the proof that $\mu \mapsto u_{J} (0 ; \mu)$ is real analytic.
\end{proof}

\subsection{Nontriviality of $d_{g}$}\label{sec:non0_d}
We will show that $d_{g}$ is not identically zero. 
The proof is divided into two parts.
Recall that the definition of $d_{g}$ depends on $\epsilon$ by the choice of sections.
In the first part, we compute an asymptotically normalized version $\mathfrak{d}_{\alpha}$ of the coefficient $d_{g}$ which is independent of $\epsilon$.
Then we will use the explicit solution on the zero-energy level to analyze the behavior of $\mathfrak{d}_{\alpha}$ at $\mu = 0$.
In the second part, we will approximate the normalized coefficient $e^{-2\rho_1^+(\mu)\tau_\epsilon}d_{g,\epsilon}(\mu)$ by $\mathfrak{d}_{\alpha}$. So we can prove that $d_{g} \not\equiv 0$.

\emph{Part \uppercase\expandafter{\romannumeral1}: (1) The auxiliary quantity $\mathfrak{d}_{\alpha}$ approximating the normalized coefficient.}
By \eqref{eq_def_d_g_e_g}, we have $d_{g , \epsilon} (\mu) = v_{\epsilon} (0 ; \mu)^{T} G_{M} v_{\epsilon} (0 ; \mu)$, 
where $v_{\epsilon} (\tau ; \mu) = Z_{\epsilon} (\tau ; \mu) p_{1}^{+} (\mu)$ satisfies $v_{\epsilon} (- \tau_{\epsilon} ; \mu) = p_{1}^{+} (\mu)$. Obviously, the difference between it and $u_{J}$ in Lemma~\ref{lem:strong_Jost_solu} is mainly the leading factor $e^{- \rho_{1}^{+} (\mu) \tau_{\epsilon}}$.
Let $\hat{v}_{\epsilon} (\tau ; \mu) = e^{- \rho_{1}^{+} (\mu) \tau_{\epsilon}} v_{\epsilon} (\tau ; \mu)$ replace $v_{\epsilon}$ since we can approximate $\hat{v}_{\epsilon} (0 ; \mu)$ by $u_{J} (0 ; \mu)$ (See the proof in the second part). 
Due to
\begin{equation}
	d_{g , \epsilon} (\mu) = e^{2 \rho_{1}^{+} (\mu) \tau_{\epsilon}} (\hat{v}_{\epsilon} (0 ; \mu)^{T} G_{M} \hat{v}_{\epsilon} (0 ; \mu)) ,
	\label{eq_d-v}
\end{equation}
we define the auxiliary quantity by
\begin{equation*}
	\mathfrak{d}_{\alpha} (\mu) \coloneqq u_{J} (0 ; \mu)^{T} G_{M} u_{J} (0 ; \mu)
\end{equation*}
which is independent of $\epsilon$ and can approximate the term in the brackets.
Therefore, it is sufficient to prove that $\mathfrak{d}_{\alpha}$ is not identically zero.
In the following, we analyze $\mathfrak{d}_{\alpha}$ at $\mu = 0$.

\emph{(2) The explicit boundary solution.}
Note that in \eqref{eq_g-0} we have given the solution $g_{0}$ on the increasing zero-energy branch, which satisfies
\begin{equation}
	\ddot{g} = g^{\alpha - 1} - g
	\label{eq_g_equation}
\end{equation}
with
\begin{equation*}
	\dot{g}_{0}^{2} = \frac{2}{\alpha} g_{0}^{\alpha} - g_{0}^{2} , 
	\quad g_{0} (0) = 0 , 
	\quad g_{0} (f_{a}) = z_{a} , 
	\quad \dot{g}_{0} (f_{a}) = 0 .
\end{equation*}
In the generalized true anomaly $f$, the linear equations (equation (78) in \cite{martinezAnalysisStabilityFamily2006}) are
\begin{equation}
	\begin{cases}
		\ddot{x} =  (\Lambda - \mu) g_{0}^{\alpha - 2} x - 2 \dot{y}, \\ 
		\ddot{y} =  \mu g_{0}^{\alpha - 2} y + 2 \dot{x}.
	\end{cases}
	\label{eq_limiting_vari_equ_f}
\end{equation}

In the case $\mu = 0$, equivalently $\beta_{t} = 0$, the linear system \eqref{eq_limiting_vari_equ_f} has the explicit solution $x_{0} = g_{0} \dot{g}_{0}$, $y_{0} = g_{0}^{2}$.
Indeed, direct computation gives $\dot{y}_{0} = 2 g_{0} \dot{g}_{0} = 2 x_{0}$, $\ddot{y}_{0} = 2 \dot{x}_{0}$.
For $x_{0}$, $\dot{x}_{0} = \dot{g}_{0}^{2} + g_{0} \ddot{g}_{0}$, and
\begin{equation}
    \ddot{x}_{0}  = 3 \dot{g}_{0} (g_{0}^{\alpha - 1} - g_{0}) + g_{0} [(\alpha - 1) g_{0}^{\alpha - 2} - 1] \dot{g}_{0}  
     = \Lambda g_{0}^{\alpha - 2} x_{0} - 2 \dot{y}_{0} .
	\label{eq_solu_x_0}
\end{equation}
Here we use \eqref{eq_g_equation} in the first equation.

\emph{(3) The behavior of $\mathfrak{d}_{\alpha}$ at $\mu=0$.} 
We first prove that the solution $(x_{0} , y_{0} , \dot{x}_{0} , \dot{y}_{0})$ of the linear system of order $1$ identifies the strong unstable branch $\gamma_{+}$ of the blown-up system. (See Fig. 1 for $\gamma_{+}$ in \cite{martinezAnalysisStabilityFamily2006}.)
It suffices to show that the corresponding blown-up vector
$u_{0} = (x_{0} , y_{0} , q \dot{x}_{0} , q \dot{y}_{0})^{T}$ approaches the strongest unstable direction $p_{1}^{+} (0) = (1 , 0 , \rho_{1}^{+} (0) , 0)$ as $g_{0}$ goes to $0$, i.e., $f$ goes to $0$.
Since the blown-up variables and time satisfy $g = q^{\frac{2}{s}}$, $Q = - s q^{- \frac{\alpha}{s}} \dot{g}$ and $\mathrm{d} f = q \mathrm{d} \tau$, the heteroclinic orbit $\gamma_{+}$ satisfies $q' = - \frac{1}{2} q Q$ where ``$\prime$'' denotes differentiation with respect to $\tau$ throughout this section (see the equation (14) in \cite{martinezAnalysisStabilityFamily2006}).
By differentiating in the blown-up time $\tau$, we have $\dot{g}_{0} = - \frac{Q}{s} q^{\frac{2}{s} - 1}$.
Therefore, using $4 - s = \Lambda$, we have $x_{0} = - \frac{Q}{s} q^{\frac{\Lambda}{s}}$ and $y_{0} = q^{\frac{\Lambda}{s} + 1}.$
Because $q \dot{x}_{0} = \frac{\mathrm{d} x_{0}}{\mathrm{d} \tau}$ and
$q \dot{y}_{0} = \frac{\mathrm{d} y_{0}}{\mathrm{d} \tau}$, direct differentiation gives
\begin{equation*}
	u_{0} (\tau) = q^{\frac{\Lambda}{s}} 
	\left(- \frac{Q}{s} , q , - \frac{Q'}{s} + \frac{\Lambda Q^{2}}{2 s^{2}} , - \frac{2 Q q}{s} \right)^{T}.
\end{equation*}

As $\tau \to - \infty$, the explicit heteroclinic expression in \eqref{eq_q_Q} gives
\begin{equation*}
	q (\tau) = 2 q_{a} e^{\frac{Q_{p}}{2} \tau} [1 + O (e^{Q_{p} \tau})] , 
	\quad Q (\tau) = - Q_{p} + O (e^{Q_{p} \tau}) , \quad Q' (\tau) = O (e^{Q_{p} \tau}) .
\end{equation*}
Substituting them into $u_{0}$ and using \eqref{eq_evalues-mu-0} yields
$u_{0} (\tau) = C_{\alpha} e^{\rho_{1}^{+} (0) \tau} \Big[p_{1}^{+} (0) + O \Big(e^{\frac{Q_{p}}{2} \tau} \Big)\Big]$
as $\tau \to - \infty$ where $C_{\alpha} = 2^{\frac{\Lambda}{s}} q_{a}^{\frac{\Lambda}{s} + 1} > 0$.
Consequently, we have
\begin{equation*}
	\frac{u_{0}}{C_{\alpha} e^{\rho_{1}^{+} (0) \tau}} \longrightarrow p_{1}^{+} (0) = \Big(1 , 0 , \frac{\Lambda q_{a}}{2} , 0 \Big)^{T} , \quad \tau \to - \infty .
\end{equation*}
Therefore, by Lemma~\ref{lem:strong_Jost_solu}, we have
\begin{equation}
	u_{J} (\tau ; 0) = C_{\alpha}^{- 1} u_{0} (\tau) .
	\label{eq_u-J}
\end{equation}

\begin{lem}\label{lem:nonid_0_d_f}
	For every $\alpha \in (0 , 2)$, $\mu = 0$ is a simple zero of $\mathfrak{d}_{\alpha}$, i.e., $\mathfrak{d}_{\alpha} (0) = 0$ and $\frac{\mathrm{d} \mathfrak{d}_{\alpha}}{\mathrm{d} \mu}(0) \ne 0$.
\end{lem}

\begin{proof}
	(\romannumeral1) Since $q > 0$ on the open heteroclinic orbit $\gamma_{+} \setminus \{P_{\pm}\}$, the solution to the linear system \eqref{eq_limiting_variational_equation} is $u = (x , y , q \dot{x} , q \dot{y})^{T}$ in $f$.
	By the previous argument for $u_{J}$ at $\mu = 0$  in \eqref{eq_u-J}, we use the family of $u (\tau ; \mu) = c_{\alpha} (\mu) u_{J} (\tau ; \mu)$, where $c_{\alpha} (\mu)$ is a nonvanishing analytic scalar in $\mu$ near $\mu = 0$ such that $c_{\alpha} (0) = C_{\alpha}$.
	This means $u (\tau ; 0) = u_{0} (\tau)$.
	Because at the turning point $q (f_{a}) = q_{a}$, and $\tau = 0$ identifies $f = f_{a}$, we have
	\begin{equation}
		\begin{aligned}
			\mathfrak{d}_{\alpha} (\mu) 
			& = 2 c_{\alpha} (\mu)^{- 2} q_{a} (- 2 x (f_{a}) y (f_{a}) - x (f_{a}) \dot{x} (f_{a}) + y (f_{a}) \dot{y} (f_{a})) .
		\end{aligned}
		\label{eq_def_d_frak}
	\end{equation}
	Near $\mu=0$, the zero set of $\mathfrak{d}_{\alpha}$ coincides with that of $\hat{\mathfrak{d}}_{\alpha}\coloneqq - 2 x (f_{a}) y (f_{a}) - x (f_{a}) \dot{x} (f_{a}) + y (f_{a}) \dot{y} (f_{a})$.
	Note that at $\mu = 0$, $x_{0} (f_{a}) = 0 , \dot{y}_{0} (f_{a}) = 0$.
	We have $\mathfrak{d}_{\alpha} (0) = 0$. Moreover,
	\begin{equation*}
		\frac{\mathrm{d} \mathfrak{d}_{\alpha}}{\mathrm{d} \mu} (0) = 2 c_{\alpha} (0)^{- 2} q_{a} \frac{\mathrm{d} \hat{\mathfrak{d}}_{\alpha}}{\mathrm{d} \mu} (0) .
	\end{equation*}

	(\romannumeral2) We first analyze the derivatives of $x$ and $y$ at $\mu=0$ as follows.
	Since $g_{0}$ depends on $\alpha$, but not on $\mu$, differentiating the system \eqref{eq_limiting_vari_equ_f} with respect to $\mu$ at $\mu = 0$ yields
	\begin{equation}
		\begin{cases}
			\ddot{x}_{1}  = \Lambda g_{0}^{\alpha - 2} x_{1} - g_{0}^{\alpha - 1} \dot{g}_{0} - 2 \dot{y}_{1} \\ \ddot{y}_{1}  = g_{0}^{\alpha} + 2 \dot{x}_{1} \\ \end{cases} ,
		\label{eq_dif_mu}
	\end{equation}
	where $x_{1} = \frac{\partial x}{\partial \mu} |_{\mu = 0}$ and $y_{1} = \frac{\partial y}{\partial \mu} |_{\mu = 0}$.
	
	From the second equation in \eqref{eq_dif_mu}, we can get $\frac{\mathrm{d}}{\mathrm{d} f} (\dot{y}_{1} - 2 x_{1}) = g_{0}^{\alpha}$.
    Integrating it from a small $\delta > 0$ to $f$, we have
	\begin{equation}
		(\dot{y}_{1} (f) - 2 x_{1} (f)) - (\dot{y}_{1} (\delta) - 2 x_{1} (\delta)) = \int_{\delta}^{f} (g_{0} (s))^{\alpha} \mathrm{d} s .
		\label{eq_inte-y-1}
	\end{equation}
	We now consider $x_{1} (\delta)$ and $\dot{y}_{1} (\delta)$ when $\delta$ decreases to $0$. This can be given from the first and fourth components of $u$.
	By differentiating $u_{J}$ at $\mu = 0$ in Lemma~\ref{lem:strong_Jost_solu}, we have
	\begin{equation*}
		\frac{\mathrm{d} u_{J}}{\mathrm{d} \mu} (\tau ; 0) 
		= e^{\rho_{1}^{+} (0) \tau} 
		\bigg[\tau \frac{\mathrm{d} \rho_{1}^{+}}{\mathrm{d} \mu}(0) p_{1}^{+} (0) + \frac{\mathrm{d} p_{1}^{+}}{\mathrm{d} \mu}(0) + O \big((1+ \lvert\tau\rvert)e^{\kappa_{1} \tau}\big) \bigg] .
	\end{equation*}
	Note that the first and fourth components of $p_{1}^{+} (\mu)$ are  $1$ and $0$ for all $\mu$, respectively.
	Since $q (\tau) \sim 2q_a e^{\frac{Q_{p}}{2} \tau}$ as $\tau \to - \infty$ and $\rho_{1}^{+} (0) = \frac{\Lambda q_{a}}{2} > \frac{Q_{p}}{2}$, the asymptotic expansions of  $u_{J}$ and $\frac{\mathrm{d} u_{J}}{\mathrm{d} \mu}$ yield $x_{1} (f (\tau)) \to 0$ and $\dot{y}_{1} (f (\tau)) \to 0$ as $\tau \to - \infty$.
	Hence
	\begin{equation*}
		\lim_{f \to 0^{+}} [\dot{y}_{1} (f) - 2 x_{1} (f)] = 0 .
	\end{equation*}
	Since $g_0^\alpha$ is integrable near $0$ by \eqref{eq_g-0}, letting $\delta\to0^+$ in \eqref{eq_inte-y-1} gives
	\begin{equation}
		\dot{y}_{1} (f) - 2 x_{1} (f) = I (f) , \quad I (f) \coloneqq \int_{0}^{f} (g_{0} (s))^{\alpha} \mathrm{d} s .
		\label{eq_dot-y_1-x_1}
	\end{equation}

	Substituting it into the first equation in \eqref{eq_dif_mu}, we have
	\begin{equation}
		\ddot{x}_{1} - (\Lambda g_{0}^{\alpha - 2} - 4) x_{1} = - g_{0}^{\alpha - 2} x_{0} - 2 I .
		\label{eq_nonhomo_x_1}
	\end{equation}
	From \eqref{eq_solu_x_0}, $x_{0} = g_{0} \dot{g}_{0}$ solves the associated homogeneous equation of \eqref{eq_nonhomo_x_1}.
	For a solution $x_{1}$ to \eqref{eq_nonhomo_x_1}, define
	$W \coloneqq x_{0} \dot{x}_{1} - \dot{x}_{0} x_{1} .$
	Then differentiating $W$ and using \eqref{eq_solu_x_0} and \eqref{eq_nonhomo_x_1} yields
	\begin{equation}
		\dot{W} = - g_{0}^{\alpha} \dot{g}_{0}^{2} - 2 g_{0} \dot{g}_{0} I .
		\label{eq_def_W}
	\end{equation}
	By \eqref{eq_g-0}, $x_{0} (0) = \dot{x}_{0} (0) = 0$. Since $q\sim (Q_p/2)f$ as $f\to0^+$, the first and third components of $\partial_\mu u$ at $\mu=0$ give $x_1=O(f^{\Lambda/s}(1+|\log f|))$ and $\dot{x}_1=O(f^{\Lambda/s-1}(1+|\log f|))$ by Lemma~\ref{lem:strong_Jost_solu}.
	As $\Lambda/s>1$, this implies $W(0)=0$. Hence, we can obtain
	\begin{equation*}
		W (f_{a}) = \int_{0}^{f_{a}} \bigl(- g_{0}^{\alpha} \dot{g}_{0}^{2} - 2 g_{0} \dot{g}_{0} I\bigr) \,\mathrm{d} f .
	\end{equation*}
	For the first term in the integral, using the zero-energy relation $\dot{g}_{0}^{2} = \frac{2}{\alpha} g_{0}^{\alpha} - g_{0}^{2}$, it follows that
	\begin{equation*}
		\int_{0}^{f_{a}} g_{0}^{\alpha} \dot{g}_{0}^{2} \mathrm{d} f 
		= \int_{0}^{f_{a}} \left(\frac{2}{\alpha} g_{0}^{2 \alpha} - g_{0}^{\alpha + 2}\right) \mathrm{d} f 
		\coloneqq \frac{2}{\alpha} J_{2 \alpha} - J_{\alpha + 2} ,
	\end{equation*}
	where $J_{p} \coloneqq \int_{0}^{f_{a}} (g_{0} (f))^{p} \mathrm{d} f .$
	For the second term, integration by parts gives
	\begin{equation*}
		\int_{0}^{f_{a}} g_{0} \dot{g}_{0} I \mathrm{d} f  
		= \frac{1}{2} z_{a}^{2} I (f_{a}) - \frac{1}{2} J_{\alpha + 2}
    \end{equation*}
	since $g_{0} (0) = 0$ and $g_{0} (f_{a}) = z_{a}$.
	Therefore,
	\begin{equation}
		W (f_{a}) = - \frac{2}{\alpha} J_{2 \alpha} + 2 J_{\alpha + 2} - z_{a}^{2} I (f_{a}) .
		\label{eq_W_f_a-1}
	\end{equation}

	On the other hand, at the turning point $f = f_{a}$, $g_{0} (f_{a}) = z_{a}$ and $\dot{g}_{0} (f_{a}) = 0$.
	By \eqref{eq_g_equation} and  \eqref{eq_solu_x_0}, we have $x_{0} (f_{a}) = 0$ and $\dot{x}_{0} (f_{a}) = \frac{\alpha - 2}{2} z_{a}^{2} = - \frac{s z_{a}^{2}}{2}$.
        Hence, by definition, we have
	\begin{equation}
		W (f_{a}) = x_{0} (f_{a}) \dot{x}_{1} (f_{a}) - \dot{x}_{0} (f_{a}) x_{1} (f_{a}) = \frac{1}{2} s z_{a}^{2} x_{1} (f_{a}) .
		\label{eq_W_f_a-2}
	\end{equation}

	(\romannumeral3) Now differentiating $\hat{\mathfrak{d}}_{\alpha}$ at $\mu = 0$, we have
	\begin{equation*}
		\frac{\mathrm{d} \hat{\mathfrak{d}}_{\alpha}}{\mathrm{d} \mu} (0)
        = z_{a}^{2} I (f_{a}) + \frac{1}{2} s z_{a}^{2} x_{1} (f_{a}) 
	\end{equation*}
	with \eqref{eq_dot-y_1-x_1}, $x_{0} (f_{a}) = \dot{y}_{0} (f_{a}) = 0$ and $y_{0} (f_{a}) = z_{a}^{2}$.
	Combining \eqref{eq_W_f_a-1} and \eqref{eq_W_f_a-2}, we have
	\begin{equation}
		\frac{\mathrm{d} \hat{\mathfrak{d}}_{\alpha}}{\mathrm{d} \mu} (0) 
		\overset{\eqref{eq_W_f_a-2}}{=} z_{a}^{2} I (f_{a}) + W (f_{a}) 
		\overset{\eqref{eq_W_f_a-1}}{=} 2 J_{\alpha + 2} - \frac{2}{\alpha} J_{2 \alpha} .
		\label{eq_d_d_alpha}
	\end{equation}
	Therefore, it remains to evaluate the two integrals $J_{\alpha + 2}$ and $J_{2 \alpha}$.
	
	Since on the zero-energy level $\dot{g}_{0}^{2} = g_{0}^{\alpha} \big(\frac{2}{\alpha} - g_{0}^{s}\big)$, we obtain
	\begin{equation*}
		J_{p} = \int_{0}^{z_{a}} \frac{g^{p - \frac{\alpha}{2}}}{(\frac{2}{\alpha} - g^{s})^{\frac{1}{2}}} \,\mathrm{d} g.
	\end{equation*}
	By $z_{a}^{s} = \frac{2}{\alpha}$ and  the change of variable $u = (\frac{g}{z_{a}})^{s}$,
	\begin{equation*}
		J_{p} = \frac{z_{a}^{p}}{s} \int_{0}^{1} u^{\frac{2 p - \alpha + 2}{2 s} - 1} (1 - u)^{- \frac{1}{2}} \mathrm{d} u 
		= \frac{z_{a}^{p}}{s} B \left(\frac{2 p - \alpha + 2}{2 s} , \frac{1}{2}\right) ,
	\end{equation*}
	where $B (p , q) = \int_{0}^{1} t^{p - 1} (1 - t)^{q - 1} \mathrm{d} t$ is the Beta function.

	Let $v_{\alpha} = \frac{3 \alpha + 2}{2 s}$. Then the first argument of the Beta function for $J_{\alpha + 2}$ is $v_{\alpha} + 1$, whereas that for $J_{2 \alpha}$ is $v_{\alpha}$.
	Therefore $\frac{J_{\alpha + 2}}{J_{2 \alpha}}  = \frac{3 \alpha + 2}{\alpha (\alpha + 2)}$.
	Consequently, substituting into \eqref{eq_d_d_alpha}, we have
	\begin{equation}
		\frac{\mathrm{d} \hat{\mathfrak{d}}_{\alpha}}{\mathrm{d} \mu} (0) 
		= \frac{4 J_{2 \alpha}}{\alpha + 2} 
		= \frac{4}{\alpha + 2} \int_{0}^{f_{a}} (g_{0} (f))^{2 \alpha} \mathrm{d} f > 0 .
		\label{eq_dif_d_frak}
	\end{equation}
	Thus it follows that for every $\alpha \in (0 , 2)$, $\mathfrak{d}_{\alpha} (0) = 0$ and $\frac{\mathrm{d} \mathfrak{d}_{\alpha}}{\mathrm{d} \mu} (0) > 0 .$
	Hence
	$\mathfrak{d}_{\alpha} \not\equiv 0 .$
\end{proof}

\emph{Part \uppercase\expandafter{\romannumeral2}:} We will use $\mathfrak{d}_{\alpha}$ to approximate the normalized coefficient in \eqref{eq_d-v} on the neighborhood $J$ of $\mu = 0$.
So we get the conclusion of $d_{g} \not\equiv 0$.

\begin{lem}\label{lem:nonid_0_d}
	Fix $\alpha \in (0 , 2)$. There exists $\epsilon_{0} = \epsilon_{0} (\alpha) > 0$ such that for every $0 < \epsilon < \epsilon_{0}$ the analytic function $d_{g} (\mu)$ is not identically zero.
\end{lem}

\begin{proof}
	We first claim that on a sufficiently small fixed neighborhood $J$ of $\mu = 0$,
	$\tilde{d}_{\epsilon} (\mu) \coloneqq \hat{v}_{\epsilon} (0 ; \mu)^{T} G_{M} \hat{v}_{\epsilon} (0 ; \mu)$
	converges to $\mathfrak{d}_{\alpha} (\mu)$ in $C^{1} (J)$ as $\epsilon \to 0$.

	Note that $\hat{v}_{\epsilon} (\tau ; \mu) = e^{- \rho_{1}^{+} (\mu) \tau_{\epsilon}} Z_{\epsilon} (\tau ; \mu) p_{1}^{+} (\mu)$ solves the linear equation \eqref{eq_limiting_variational_equation} and so does $\delta_{\epsilon} (\tau ; \mu) \coloneqq \hat{v}_{\epsilon} (\tau ; \mu) - u_{J} (\tau ; \mu)$.
	By Lemma~\ref{lem:strong_Jost_solu}, we have $u_{J} (\tau ; \mu) = e^{ \rho_{1}^{+} (\mu) \tau} [p_{1}^{+} (\mu) + r ( \tau ; \mu)]$. At $\tau = - \tau_{\epsilon}$, $Z_{\epsilon} (- \tau_{\epsilon} ; \mu) = I_{4}$.
	This means that as $\epsilon \to 0$,
	\begin{equation}
		\begin{aligned}
			\delta_{\epsilon} (- \tau_{\epsilon} ; \mu) 
			& = - e^{- \rho_{1}^{+} (\mu) \tau_{\epsilon}} r (- \tau_{\epsilon} ; \mu) 
			= O \Big(e^{- (\rho_{1}^{+} (\mu) + \kappa_{1}) \tau_{\epsilon}}\Big) , \\ 
			\frac{\partial \delta_{\epsilon} (- \tau_{\epsilon} ; \mu)}{\partial \mu} 
			& = \frac{\partial \rho_{1}^{+} (\mu)}{\partial \mu} \tau_{\epsilon} e^{- \rho_{1}^{+} (\mu) \tau_{\epsilon}} r (- \tau_{\epsilon} ; \mu) - e^{- \rho_{1}^{+} (\mu) \tau_{\epsilon}} \frac{\partial r (- \tau_{\epsilon} ; \mu)}{\partial \mu} \\ 
			& = O \Big((1 + \tau_{\epsilon}) e^{- (\rho_{1}^{+} (\mu) + \kappa_{1}) \tau_{\epsilon}}\Big)
		\end{aligned}
		\label{eq_dif_delta}
	\end{equation}
	since $\frac{\partial \rho_{1}^{+} (\mu)}{\partial \mu}$ is bounded on any compact interval of $J$.

	Let $\Phi (\tau , s ; \mu)$ be the fundamental matrix of \eqref{eq_limiting_variational_equation} with initial matrix $\Phi (s , s ; \mu) = I_{4}$.
	Then $\delta_{\epsilon} (0 ; \mu) = \Phi (0 , - \tau_{\epsilon} ; \mu) \delta_{\epsilon} (- \tau_{\epsilon} ; \mu)$.
    Since $\rho_{1}^{+} (\mu)$ is the largest unstable exponent of $B_{p}$ and $B_{p}$ has spectral separation for $\mu$ by the choice of $J$ in Lemma~\ref{lem:strong_Jost_solu}, we can get a uniform estimate
	\begin{equation}
		\lVert \Phi (\tau , s ; \mu) \rVert \le C_{\Phi} e^{\rho_{1}^{+} (\mu) (\tau - s)} , \quad s \le \tau \le 0 ,
		\label{eq_norm_Phi}
	\end{equation}
	for some constant $C_{\Phi} > 0$ (cf.~\cite{coppelDichotomiesStabilityTheory1978}). Indeed, applying variation of constants and Gronwall's inequality to $e^{-\rho_1^+(\mu)(\tau-s)}\Phi(\tau,s;\mu)$ gives $C_\Phi=C_M\exp(C_M C_R/\kappa)$ by \eqref{eq_bound-M_mu} and \eqref{eq_decay_R}.
	Hence we obtain

	\begin{equation}
		\lVert \delta_{\epsilon} (0 ; \mu) \rVert = O (e^{- \kappa_{1} \tau_{\epsilon}}) .
		\label{eq_delta_0}
	\end{equation}

	Since $\tau_{\epsilon}$ is independent of $\mu$,
	differentiating $\delta_{\epsilon} (0 ; \mu)$ with respect to $\mu$, we get
	\begin{equation*}
		\frac{\partial \delta_{\epsilon} (0 ; \mu)}{\partial \mu} 
		=  \frac{\partial \Phi (0 , - \tau_{\epsilon} ; \mu)}{\partial \mu} \delta_{\epsilon} (- \tau_{\epsilon} ; \mu) 
		+ \Phi (0 , - \tau_{\epsilon} ; \mu) \frac{\partial \delta_{\epsilon} (- \tau_{\epsilon} ; \mu)}{\partial \mu} .
	\end{equation*}
	For $\frac{\partial \Phi (0 , - \tau_{\epsilon} ; \mu)}{\partial \mu}$, it solves a nonhomogeneous linear matrix equation with zero initial value.
	So we have
	\begin{equation*}
		\frac{\partial \Phi (0 , - \tau_{\epsilon} ; \mu)}{\partial \mu} = \int_{- \tau_{\epsilon}}^{0} \Phi (0 , s ; \mu) \, B_{1} \, \Phi (s , - \tau_{\epsilon} ; \mu) \, \mathrm{d} s
	\end{equation*}
	for $\frac{\partial B}{\partial \mu} = B_{1}$ in \eqref{eq_B_1}.
	From \eqref{eq_norm_Phi}, we obtain
	\begin{equation*}
		\left\lVert \frac{\partial \Phi (0 , - \tau_{\epsilon} ; \mu)}{\partial \mu} \right\rVert \le \tilde{C}_{\Phi} \tau_{\epsilon} e^{\rho_{1}^{+} (\mu) \tau_{\epsilon}} .
	\end{equation*}
	Combining with \eqref{eq_dif_delta} and \eqref{eq_norm_Phi}, we get
	\begin{equation*}
        \left\lVert \frac{\partial \Phi (0 , - \tau_{\epsilon} ; \mu)}{\partial \mu} \delta_{\epsilon} (- \tau_{\epsilon} ; \mu) \right\rVert 
		= O (\tau_{\epsilon} e^{- \kappa_{1} \tau_{\epsilon}}) , 
        \quad 
		\left\lVert \Phi (0 , - \tau_{\epsilon} ; \mu) \frac{\partial \delta_{\epsilon} (- \tau_{\epsilon} ; \mu)}{\partial \mu} \right\rVert 
		= O ((1 + \tau_{\epsilon}) e^{- \kappa_{1} \tau_{\epsilon}}) .
	\end{equation*}
	They imply
	\begin{equation}
		\left\lVert \frac{\partial \delta_{\epsilon} (0 ; \mu)}{\partial \mu} \right\rVert = O ((1 + \tau_{\epsilon}) e^{- \kappa_{1} \tau_{\epsilon}}) .
		\label{eq_dif_delta_0}
	\end{equation}
	Consequently, \eqref{eq_delta_0} and \eqref{eq_dif_delta_0} yield
	\begin{equation}
		\sup_{\mu \in J} \left( 
			\lVert \hat{v}_{\epsilon} (0 ; \mu) - u_{J} (0 ; \mu) \rVert 
			+ \left\lVert \frac{\partial \hat{v}_{\epsilon} (0 ; \mu)}{\partial \mu} - \frac{\partial u_{J} (0 ; \mu)}{\partial \mu} \right\rVert
		\right) 
		\leq C (1 + \tau_{\epsilon}) e^{- \kappa_{1} \tau_{\epsilon}} .
		\label{eq_c-1_bound}
	\end{equation}
	Because $(1 + \tau_{\epsilon}) e^{- \kappa_{1} \tau_{\epsilon}} \to 0$ as $\tau_{\epsilon} \to + \infty$ and $\tau_{\epsilon} \to + \infty$ as $\epsilon \to 0$, we have $\hat{v}_{\epsilon} (0 ; \cdot) \to u_{J} (0 ; \cdot)$ in $C^{1}$-norm on the neighborhood $J$ of $\mu = 0$ as $\epsilon \to 0$.

	By definition
	\begin{equation*}
		\tilde{d}_{\epsilon} (\mu) - \mathfrak{d}_{\alpha} (\mu) 
		= (\hat{v}_{\epsilon} (0 ; \mu) - u_{J} (0 ; \mu))^{T} G_{M} \hat{v}_{\epsilon} (0 ; \mu) 
		+ u_{J} (0 ; \mu)^{T} G_{M} (\hat{v}_{\epsilon} (0 ; \mu) - u_{J} (0 ; \mu)) .
	\end{equation*}
	Hence, 
	\begin{equation*}
		\lvert \tilde{d}_{\epsilon} - \mathfrak{d}_{\alpha} \rvert \leq \lVert G_{M} \rVert (\lVert \hat{v}_{\epsilon} (0 ; \mu) \rVert 
		+ \lVert u_{J} (0 ; \mu) \rVert) \lVert \hat{v}_{\epsilon} (0 ; \mu) - u_{J} (0 ; \mu) \rVert .
	\end{equation*}
	Similarly, since the fixed matrix $G_{M}$ is symmetric, we have

	\begin{equation*}
		\begin{aligned}
			\left\lvert \frac{\mathrm{d} \tilde{d}_{\epsilon}}{\mathrm{d} \mu} - \frac{\mathrm{d} \mathfrak{d}_{\alpha}}{\mathrm{d} \mu} \right\rvert 
			\le \lVert G_{M} \rVert 
			&\left(
				 \lVert \hat{v}_{\epsilon} (0 ; \mu) - u_{J} (0 ; \mu) \rVert 
				\left(
					\left\lVert \frac{\mathrm{d} \hat{v}_{\epsilon}}{\mathrm{d} \mu} (0 ; \mu) \right\rVert 
					+ \left\lVert \frac{\mathrm{d} u_{J}}{\mathrm{d} \mu} (0 ; \mu) \right\rVert
				\right) 
			\right.\\ 
			& \quad \left. + 
			\left\lVert \frac{\mathrm{d} \hat{v}_{\epsilon}}{\mathrm{d} \mu} (0 ; \mu) - \frac{\mathrm{d} u_{J}}{\mathrm{d} \mu} (0 ; \mu) \right\rVert 
			(\lVert \hat{v}_{\epsilon} (0 ; \mu) \rVert + \lVert u_{J} (0 ; \mu) \rVert)
			\right) .
		\end{aligned}
	\end{equation*}
	The vectors $\hat{v}_{\epsilon} (0 ; \mu)$ and $u_{J} (0 ; \mu)$ and their first derivatives in $\mu$ are uniformly bounded on $J$ after shrinking $J$ if necessary, so we have
	\begin{equation*}
		\lvert \tilde{d}_{\epsilon} - \mathfrak{d}_{\alpha} \rvert 
		+ \left\lvert \frac{\mathrm{d} \tilde{d}_{\epsilon}}{\mathrm{d} \mu} - \frac{\mathrm{d} \mathfrak{d}_{\alpha}}{\mathrm{d} \mu} \right\rvert 
		\le C_{J} (1 + \tau_{\epsilon}) e^{- \kappa_{1} \tau_{\epsilon}}
	\end{equation*}
	for some uniform constant $C_{J}$.
	Therefore $\tilde{d}_{\epsilon} \longrightarrow \mathfrak{d}_{\alpha}$ in $C^{1}$-norm on a neighborhood $J$ of $\mu = 0$ as $\epsilon \to 0$.
	We have proved the claim.

	By the claim, we have $\frac{\mathrm{d} \tilde{d}_{\epsilon}}{\mathrm{d} \mu} (0) \to \frac{\mathrm{d} \mathfrak{d}_{\alpha}}{\mathrm{d} \mu} (0)$ as $\epsilon \to 0$.
	Since we have proved in Lemma~\ref{lem:nonid_0_d_f} that $\frac{\mathrm{d} \mathfrak{d}_{\alpha}}{\mathrm{d} \mu} (0) > 0$,
	we obtain
	$\frac{\mathrm{d} \tilde{d}_{\epsilon}}{\mathrm{d} \mu} (0) \ne 0$
	for all sufficiently small fixed $\epsilon$.
	Hence, $\tilde{d}_{\epsilon} \not\equiv 0 .$
	Because $d_{g , \epsilon} (\mu) = e^{2 \rho_{1}^{+} (\mu) \tau_\epsilon} \tilde{d}_{\epsilon} (\mu)$ in \eqref{eq_d-v}, we have
	$d_{g , \epsilon} (\mu) \not\equiv 0 .$
\end{proof}

\subsection{Nontriviality of $e_{g}$}\label{sec:non0_e}
In the following, we consider $e_{g}$ which admits an explicit expression in \eqref{eq_def_d_g_e_g} at $\mu = \frac{\Lambda}{2}$. This can give us $e_{g} (\frac{\Lambda}{2}) \ne 0$.
At $\mu = \frac{\Lambda}{2}$, we have $\lambda_{1} = \lambda_{2} = \mu = \frac{\Lambda}{2} .$
For convenience, let $\lambda = \frac{\Lambda}{2}$, and therefore
$\rho_{1}^{+} \big(\frac{\Lambda}{2}\big) = \rho_{2}^{+} \big(\frac{\Lambda}{2}\big) \eqcolon \rho^{+}$.

Firstly, the linear system $u' = B (\tau ; \mu) u$ given in \eqref{eq_limiting_variational_equation} admits rotational symmetry at $\mu = \frac{\Lambda}{2}$.
With the sign convention of \cite{martinezAnalysisStabilityFamily2006}, let
\begin{equation*}
	J_{2} = \begin{pmatrix}0 & 1 \\ - 1 & 0\end{pmatrix} , \quad \mathcal{J} = \begin{pmatrix}J_{2} & O_{2} \\ O_{2} & J_{2}\end{pmatrix} .
\end{equation*}
Because $\lambda_{1} = \lambda_{2} = \lambda$, the coefficient matrix can be written in $2 \times 2$ block form as
\begin{equation*}
	B (\tau) \coloneqq B (\tau ; \lambda) 
	= 
	\begin{pmatrix}
		O_{2} & I_{2} \\ 
		\lambda I_{2} & - \frac{Q (\tau)}{2} I_{2} - 2 q (\tau) J_{2}
	\end{pmatrix} .
\end{equation*}
Since every block commutes with $J_{2}$, we have $B (\tau) \mathcal{J} = \mathcal{J} B (\tau)$.
Note that $Z_{\epsilon} (\tau) \coloneqq Z_{\epsilon} (\tau ; \lambda)$ is the fundamental matrix of the linear system $u' = B (\tau) u$ with $Z_{\epsilon} (- \tau_{\epsilon}) = I_{4} .$
Define $F (\tau) \coloneqq Z_{\epsilon} (\tau) \mathcal{J} - \mathcal{J} Z_{\epsilon} (\tau)$.
Then $F' = B (\tau) F$ .
Hence, $F (\tau)$ is also a solution to the linear equation with $F (- \tau_{\epsilon}) = O_{4}$.
By uniqueness of the solution to linear systems with an initial value,
we have
\begin{equation}
	Z_{\epsilon} (\tau) \mathcal{J} = \mathcal{J} Z_{\epsilon} (\tau)
	\label{eq_rotat-syme}
\end{equation}

Secondly, we consider the relationship between the two unstable vectors belonging to eigenvalue $\rho^{+}$.
The eigenvectors are $p_{1}^{+} \coloneqq p_{1}^{+} (\frac{\Lambda}{2}) = (1 , 0 , \rho^{+} , 0)^{T}$ and $p_{2}^{+} \coloneqq p_{2}^{+} (\frac{\Lambda}{2}) = (0 , 1 , 0 , \rho^{+})^{T} .$
By direct computation, $p_{2}^{+} = - \mathcal{J} p_{1}^{+}$.

Thirdly, we give the expression of $e_{g} (\lambda)$.
By definition $y_{j} \coloneqq Z_{\epsilon} (0) p_{j}^{+} \, (j = 1 , 2) ,$ and the rotation symmetry in \eqref{eq_rotat-syme}, we obtain
\begin{equation}
	y_{2} = - Z_{\epsilon} (0) \mathcal{J} p_{1}^{+} 
    = - \mathcal{J} y_{1} .
	\label{eq_y_2_y_1}
\end{equation}
Due to $J_{2}^{T} \mathcal{K} J_{2} = - \mathcal{K}$, $J_{2}^{T} \mathcal{G} J_{2} = - \mathcal{G}$,
a direct computation from the definition of $G_{M} = \begin{pmatrix}- 2 q_{a} \mathcal{K} & \mathcal{G} \\ \mathcal{G} & O_{2}\end{pmatrix}$ gives
\begin{equation}
	\mathcal{J}^{T} G_{M} \mathcal{J} = - G_{M} .
	\label{eq_G_M_sym}
\end{equation}
Set
$a \coloneqq y_{1}^{T} G_{M} y_{1}$, $b \coloneqq y_{1}^{T} G_{M} y_{2}$.
Because $G_{M}$ is symmetric, we have
$y_{2}^{T} G_{M} y_{1} = b .$
Using \eqref{eq_y_2_y_1} and \eqref{eq_G_M_sym},
$y_{2}^{T} G_{M} y_{2} = y_{1}^{T} (\mathcal{J}^{T} G_{M} \mathcal{J}) y_{1}= - y_{1}^{T} G_{M} y_{1} = - a$.
Thus we have
$X_{1} = 
	\begin{pmatrix}
		a & b \\ 
		b & - a
	\end{pmatrix}$.
Consequently,
\begin{equation}
	e_{g} = \det X_{1} = - a^{2} - b^{2} .
	\label{eq_e_g_0}
\end{equation}

\begin{lem}\label{lem:nonid_0_e}
	For every fixed $\alpha \in (0 , 2)$ and every fixed $\epsilon > 0$ small enough, $e_{g} (\frac{\Lambda}{2}) < 0$.
	Consequently, $e_{g} \not\equiv 0$ on $I_{\alpha}$.
\end{lem}

\begin{proof}
	From \eqref{eq_e_g_0}, it suffices to show that $a$ and $b$ cannot vanish together.
	By \eqref{eq_y_2_y_1}, we just need to consider $y_{1} = Z_{\epsilon} (0) p_{1}^{+}$ first.

	Let
	$u (\tau) \coloneqq Z_{\epsilon} (\tau) p_{1}^{+} = (x (\tau) , y (\tau) , X (\tau) , Y (\tau))^{T} .$
	Then the linear system is
	\begin{equation*}
		\begin{cases}
			\frac{\mathrm{d}^{2} x}{\mathrm{d} \tau^{2}} 
			& = \lambda x - \frac{Q}{2} \frac{\mathrm{d} x}{\mathrm{d} \tau} - 2 q \frac{\mathrm{d} y}{\mathrm{d} \tau} , \\
			\frac{\mathrm{d}^{2} y}{\mathrm{d} \tau^{2}} 
			& = \lambda y + 2 q \frac{\mathrm{d} x}{\mathrm{d} \tau} - \frac{Q}{2} \frac{\mathrm{d} y}{\mathrm{d} \tau} .
		\end{cases}
	\end{equation*}
	for $X (\tau) = \frac{\mathrm{d} x}{\mathrm{d} \tau} , Y (\tau) = \frac{\mathrm{d} y}{\mathrm{d} \tau}$.
	Since $Z_{\epsilon} (- \tau_{\epsilon}) = I_{4}$, $u (- \tau_{\epsilon}) = p_{1}^{+}$, i.e.,
	\begin{equation}
		x (- \tau_{\epsilon}) = 1 , \quad y (- \tau_{\epsilon}) = 0 , \quad x' (- \tau_{\epsilon}) = \rho^{+} , \quad y' (- \tau_{\epsilon}) = 0 .
		\label{eq_iv_p_1}
	\end{equation}
	Introduce a complex-valued function
	$z (\tau) \coloneqq x (\tau) + i y (\tau) .$
	Then the real linear system is equivalent to
	\begin{equation}
		z'' = \lambda z + \left(- \frac{Q (\tau)}{2} + i 2 q (\tau)\right) z' .
		\label{eq_dot_z_d}
	\end{equation}
	Since $\mathrm{d} f = q \mathrm{d} \tau$ and $\tau = 0$ corresponds to $f = f_{a}$,
	let $\tilde{f} (\tau) \coloneqq f (\tau) - f_{a} = \int_{0}^{\tau} q (s) \,\mathrm{d} s$.
	Then set
	$z (\tau) = w (\tau) e^{i \tilde{f} (\tau)}$.
	Substituting it into \eqref{eq_dot_z_d} and canceling $e^{i \tilde{f}}$, we have
	\begin{equation*}
		w'' + \frac{Q}{2} w' + (q^{2} - \lambda) w + i \left(q' + \frac{q Q}{2} \right) w = 0 .
	\end{equation*}
	Since $q' = - \frac{q Q}{2}$, we finally get a scalar equation with real coefficients
	\begin{equation}
		w'' + \frac{Q (\tau)}{2} w' + (q^{2} (\tau) - \lambda) w = 0 .
		\label{eq_dot_w_dob_2}
	\end{equation}

	Due to the coefficients being real, $\overline{w}$
	also satisfies \eqref{eq_dot_w_dob_2}. The Wronskian determinant of $w$ and $\overline{w}$ is defined by $\mathcal{W} (\tau) \coloneqq w \overline{w}' - w' \overline{w} $.
	Then, we have $\mathcal{W}' = - \frac{Q (\tau)}{2} \mathcal{W}$.
	This means $\frac{\mathrm{d}}{\mathrm{d} \tau} \big(\frac{\mathcal{W}}{q}\big) = 0$.
	Therefore, $\frac{\mathcal{W} (\tau)}{q (\tau)}$ is a constant.

	At $\tau = -\tau_{\epsilon}$ for small $\epsilon > 0$,
	$q (- \tau_{\epsilon}) = \epsilon .$
	By the initial values in \eqref{eq_iv_p_1}, we have
	$z (- \tau_{\epsilon}) = 1$, $z' (- \tau_{\epsilon}) = \rho^{+} .$
	Hence
		$w (- \tau_{\epsilon}) = e^{- i \tilde{f} (- \tau_{\epsilon})}$ and $w' (- \tau_{\epsilon}) = e^{- i \tilde{f} (- \tau_{\epsilon})} (\rho^{+} - i \epsilon)$.
	Consequently, $\mathcal{W} (- \tau_{\epsilon}) = 2 i \epsilon$.
	This means $\mathcal{W} (\tau) = i 2 q (\tau), \,\forall \tau \in [- \tau_{\epsilon} , 0]$. 
    At $\tau = 0$, we have $q (0) = q_{a}$.
	So
	\begin{equation}
		\mathcal{W} (0) = i 2 q_{a} \ne 0 .
		\label{eq_W_0}
	\end{equation}
	Consequently, the definition of $\mathcal{W}$ implies
	\begin{equation}
		w (0) \ne 0 , \qquad w' (0) \ne 0 .
		\label{eq_w_0}
	\end{equation}

	Finally, we express $a$ and $b$ in terms of $w (0)$ and $w' (0)$ to give the conclusion.
	At $\tau = 0$, $y_{1} = (x , y , x' , y')^{T} (0) \coloneqq (x_{a} , y_{a} , x'_{a} , y'_{a})^{T}$.
	By direct computation, we have
	\begin{equation*}
		\begin{aligned}
			a & = y_{1}^{T} G_{M} y_{1} = 2 (- 2 q_{a} x_{a} y_{a} - x_{a} x'_{a} + y_{a} y'_{a}) , \\
			b & = y_{2}^{T} G_{M} y_{1} = 2 (- q_{a} x_{a}^{2} + q_{a} y_{a}^{2} + x_{a} y'_{a} + y_{a} x'_{a}) .
		\end{aligned}
	\end{equation*}
	for $y_{2} = - \mathcal{J} y_{1}$.
	Therefore, $a - i b = - 2 z_{*} (z'_{*} - i q_{a} z_{*})$, where $z_{*} = z (0) = x_{a} + i y_{a}$ and $z_{*}^{\prime} = z' (0) = x_{a}^{\prime} + i y_{a}^{\prime}$.
	By the definition of $z$ and the expression in $w$ and $f$, we have $z_{*} = w (0)$ since $\tilde{f} (0) = 0$.
	Because $z' - i q z = e^{i \tilde{f}} w'$, we obtain
	$z_{*}^{\prime} - i q_{a} z_{*} = w' (0) .$
	Consequently, $a - i b = - 2 w (0) w' (0) $.
	From \eqref{eq_W_0}, we have $\lvert w (0) \rvert \lvert w' (0) \rvert \ge \frac{1}{2} \lvert \mathcal{W} (0) \rvert = q_{a} $. 
    This yields $a^{2} + b^{2} \ge 4 q_{a}^{2} > 0$.
	Therefore, by \eqref{eq_e_g_0} we have $e_{g} \big(\frac{\Lambda}{2} \big) \le - 4 q_{a}^{2} < 0$.
	Hence $e_{g}$ is not identically zero.
\end{proof}

\subsection{Finiteness of the degenerate parameters}\label{sec:finite}
\begin{prop}\label{prop:finitez_zeros}
	Fix $\alpha \in (0 , 2)$.
	There exists $\epsilon_{0} (\alpha) > 0$ such that for every $\epsilon \in (0 , \epsilon_{0} (\alpha))$,  Lemma~\ref{lem:nonid_0_d} and Lemma~\ref{lem:nonid_0_e} hold.
	For each such fixed $\epsilon$, there exist only finitely many mass parameters
	$\beta_{t} \in [0 , (\alpha + 2)^{2}]$
	for which at least one of $d_{g}$ and $e_{g}$ vanishes.
\end{prop}

\begin{proof}
	For a fixed $\alpha \in (0 , 2)$, we have an admissible section $q = \epsilon$ in \cite{martinezAnalysisStabilityFamily2006}.
	Under the parametrization $\lambda_{2} = \mu$, $ \lambda_{1} = \alpha + 2 - \mu$ for $0 \le \mu \le \frac{\alpha + 2}{2}$,
	the quantities $d_{g , \epsilon}$ and $e_{g , \epsilon}$ could be regarded as functions of $\mu$ by the previous argument.
	By Lemma~\ref{lem:real-analytic}, both can be extended to real-analytic functions on an open neighborhood $U_{\alpha}$ of the interval $I_{\alpha} = [0 , \frac{\alpha + 2}{2}]$.
	By Lemma~\ref{lem:nonid_0_d} and Lemma~\ref{lem:nonid_0_e}, there is a sufficiently small $\epsilon_{0} (\alpha)$ such that neither $d_{g , \epsilon}$ nor $e_{g , \epsilon}$ is identically zero.

	Now, we claim that each zero set of $d_{g}$ and $e_{g}$ is finite.
	Suppose, for contradiction, that $d_{g , \epsilon}$ has infinitely many distinct zeros in $I_{\alpha}$.
	Since $I_{\alpha}$ is compact, there would exist a sequence of distinct zeros $\{\mu_{n}\}_{n = 1}^{+ \infty}$ and a point $\mu_{*} \in I_{\alpha}$ such that
	$\mu_{n} \to \mu_{*}$ as $n \to + \infty .$
	Since $U_{\alpha}$ is an open neighborhood of the closed interval $I_{\alpha}$,
	the point $\mu_{*}$ is an interior point of the analytic domain of $d_{g , \epsilon}$.
	For one-variable real-analytic functions, this would imply $d_{g} \equiv 0$ on the connected component of $U_{\alpha}$ containing $I_{\alpha}$, which contradicts Lemma~\ref{lem:nonid_0_d}.
	Hence the zero set of $d_{g , \epsilon}$ in $I_{\alpha}$ is finite.
	The same argument proves that the zero set
	of $e_{g , \epsilon}$ in $I_{\alpha}$ is finite using $e_{g , \epsilon} \not\equiv 0$ in Lemma~\ref{lem:nonid_0_e}.
	Consequently, the union of the zero sets is finite.

	Finally, come back to the mass parameter $\beta_{t}$. Note that $\beta_{t} = 4 \mu (\alpha + 2 - \mu)$ is one-to-one from $I_{\alpha}$ onto $[0 , (\alpha + 2)^{2}]$. 
	Let the inverse be $\mu(\beta_{t})$ and $d_{g,\epsilon}(\alpha,\beta_{t}) = d_{g,\epsilon}(\alpha,\mu(\beta_{t}))$, $e_{g,\epsilon}(\alpha,\beta_{t}) = e_{g,\epsilon}(\alpha,\mu(\beta_{t}))$.
	This yields
	\begin{equation*}
		\# \{\beta_{t} \in [0 , (\alpha + 2)^{2}] : d_{g,\epsilon} (\alpha , \beta_{t}) = 0 \text{ or } e_{g,\epsilon} (\alpha , \beta_{t}) = 0\} < + \infty .
	\end{equation*}
\end{proof}

\noindent{\bf Declaration of generative AI and AI-assisted technologies in the manuscript preparation process.}
During the preparation of this work, the authors used generative AI
tools to assist with language editing and selected calculations. After using these tools, the authors reviewed and edited the manuscript as needed and take full responsibility for the content of the publication.

\noindent{\bf Acknowledgement.}
X.Hu and Y.Yang are partially supported by the National Natural Science Foundation of China (Grant number: 12521001) and the Taishan Scholars Climbing Program of Shandong Province (Grant number: TSPD20240802).

    \bibliographystyle{abbrv}
    \bibliography{sub-section-ref/ref_alpha_Kepler}

@book{coppelDichotomiesStabilityTheory1978,
    AUTHOR = {Coppel, W. A.},
     TITLE = {Dichotomies in stability theory},
    SERIES = {Lecture Notes in Mathematics},
    VOLUME = {629},
 PUBLISHER = {Springer-Verlag, Berlin-New York},
      YEAR = {1978},
     PAGES = {ii+98},
      ISBN = {3-540-08536-X},
   MRCLASS = {34A30 (34DXX)},
  MRNUMBER = {481196},
MRREVIEWER = {G.\ R.\ Sell},
}

@book{katoPerturbationTheoryLinear1995,
    AUTHOR = {Kato, Tosio},
     TITLE = {Perturbation theory for linear operators},
    SERIES = {Classics in Mathematics},
      NOTE = {Reprint of the 1980 edition},
 PUBLISHER = {Springer-Verlag, Berlin},
      YEAR = {1995},
     PAGES = {xxii+619},
      ISBN = {3-540-58661-X},
   MRCLASS = {47A55 (46-00 47-00)},
  MRNUMBER = {1335452},
}

@article{PeanoBakerSeries2011a,
    AUTHOR = {Baake, Michael and Schl\"agel, Ulrike},
     TITLE = {The {P}eano-{B}aker series},
   JOURNAL = {Tr. Mat. Inst. Steklova},
  FJOURNAL = {Trudy Matematicheskogo Instituta Imeni V. A. Steklova},
    VOLUME = {275},
      YEAR = {2011},
     PAGES = {167--171},
      ISSN = {0371-9685,3034-1809},
      ISBN = {5-7846-0120-2; 978-5-7846-0120-9},
   MRCLASS = {34A25},
  MRNUMBER = {2962976},
MRREVIEWER = {Micka\"el\ Matusinski},
       DOI = {10.1134/S0081543811080098},
       URL = {https://doi.org/10.1134/S0081543811080098},
}

@article{martinezAnalysisStabilityFamily2006,
    AUTHOR = {Mart\'inez, Regina and Sam\`a, Anna and Sim\'o, Carles},
     TITLE = {Analysis of the stability of a family of singular-limit linear
              periodic systems in {${\mathbb{R}}^4$}. {A}pplications},
   JOURNAL = {J. Differential Equations},
  FJOURNAL = {Journal of Differential Equations},
    VOLUME = {226},
      YEAR = {2006},
    NUMBER = {2},
     PAGES = {652--686},
      ISSN = {0022-0396,1090-2732},
   MRCLASS = {37J25 (34D05 37N05 70F07)},
  MRNUMBER = {2237695},
MRREVIEWER = {Cristina\ Stoica},
       DOI = {10.1016/j.jde.2005.09.012},
       URL = {https://doi.org/10.1016/j.jde.2005.09.012},
}

@article{bertrand1873,
  author  = {Joseph Bertrand},
  title   = {Th\'eor\`eme relatif au mouvement d'un point attir\'e vers un centre fixe},
  journal = {Comptes Rendus de l'Acad\'emie des Sciences},
  volume  = {77},
  pages   = {849--853},
  year    = {1873}
}

@book{whittaker1959,
    AUTHOR = {Whittaker, E. T.},
     TITLE = {A treatise on the analytical dynamics of particles and rigid
              bodies: {W}ith an introduction to the problem of three bodies},
      NOTE = {4th ed},
 PUBLISHER = {Cambridge University Press, New York},
      YEAR = {1959},
     PAGES = {xiv+456},
   MRCLASS = {70.00},
  MRNUMBER = {103613},
}

@article{valluri2005,
  author  = {S. R. Valluri and P. Yu and G. E. Smith and P. A. Wiegert},
  title   = {An Extension of {Newton}'s Apsidal Precession Theorem},
  journal = {Mon. Not. R. Astron. Soc.},
  volume  = {358},
  number  = {4},
  pages   = {1273--1284},
  year    = {2005},
  doi     = {10.1111/j.1365-2966.2005.08819.x}
}

@article{santos2009,
    AUTHOR = {Santos, Filadelfo C. and Soares, Vitorvani and Tort, Alexandre
              C.},
     TITLE = {Determination of the apsidal angles and {B}ertrand's theorem},
   JOURNAL = {Phys. Rev. E (3)},
  FJOURNAL = {Physical Review E. Statistical, Nonlinear, and Soft Matter
              Physics},
    VOLUME = {79},
      YEAR = {2009},
    NUMBER = {3},
     PAGES = {036605, 6},
      ISSN = {1539-3755,1550-2376},
   MRCLASS = {70F15},
  MRNUMBER = {2497199},
       DOI = {10.1103/PhysRevE.79.036605},
       URL = {https://doi.org/10.1103/PhysRevE.79.036605},
}

@article{castelli2014,
    AUTHOR = {Castelli, Roberto},
     TITLE = {A study of the apsidal angle and a proof of monotonicity in
              the logarithmic potential case},
   JOURNAL = {J. Math. Anal. Appl.},
  FJOURNAL = {Journal of Mathematical Analysis and Applications},
    VOLUME = {413},
      YEAR = {2014},
    NUMBER = {2},
     PAGES = {727--751},
      ISSN = {0022-247X,1096-0813},
   MRCLASS = {70F05},
  MRNUMBER = {3159801},
MRREVIEWER = {Martha\ Alvarez-Ram\'irez},
       DOI = {10.1016/j.jmaa.2013.12.035},
       URL = {https://doi.org/10.1016/j.jmaa.2013.12.035},
}

@article{castelli2015,
    AUTHOR = {Castelli, Roberto},
     TITLE = {The monotonicity of the apsidal angle in power-law potential
              systems},
   JOURNAL = {J. Math. Anal. Appl.},
  FJOURNAL = {Journal of Mathematical Analysis and Applications},
    VOLUME = {428},
      YEAR = {2015},
    NUMBER = {1},
     PAGES = {653--676},
      ISSN = {0022-247X,1096-0813},
   MRCLASS = {70F15},
  MRNUMBER = {3327008},
MRREVIEWER = {Alexander\ Burov},
       DOI = {10.1016/j.jmaa.2015.03.042},
       URL = {https://doi.org/10.1016/j.jmaa.2015.03.042},
}

@article{rojas2018,
    AUTHOR = {Rojas, D.},
     TITLE = {The monotonicity of the apsidal angle using the theory of
              potential oscillators},
   JOURNAL = {Qual. Theory Dyn. Syst.},
  FJOURNAL = {Qualitative Theory of Dynamical Systems},
    VOLUME = {17},
      YEAR = {2018},
    NUMBER = {3},
     PAGES = {631--635},
      ISSN = {1575-5460,1662-3592},
   MRCLASS = {70F05 (34C25 70F15)},
  MRNUMBER = {3846359},
MRREVIEWER = {Zhi-Qiang\ Wang},
       DOI = {10.1007/s12346-017-0265-9},
       URL = {https://doi.org/10.1007/s12346-017-0265-9},
}

@article{barutelloMorseIndexLinear2016,
    AUTHOR = {Barutello, Vivina and Jadanza, Riccardo D. and Portaluri,
              Alessandro},
     TITLE = {Morse index and linear stability of the {L}agrangian circular
              orbit in a three-body-type problem via index theory},
   JOURNAL = {Arch. Ration. Mech. Anal.},
  FJOURNAL = {Archive for Rational Mechanics and Analysis},
    VOLUME = {219},
      YEAR = {2016},
    NUMBER = {1},
     PAGES = {387--444},
      ISSN = {0003-9527,1432-0673},
   MRCLASS = {70F07 (37B30 37K45 53D20 70G45)},
  MRNUMBER = {3437854},
MRREVIEWER = {A.\ S.\ Sumbatov},
       DOI = {10.1007/s00205-015-0898-2},
       URL = {https://doi.org/10.1007/s00205-015-0898-2},
}

@article{MeyerSchmidt2005,
    AUTHOR = {Meyer, Kenneth R. and Schmidt, Dieter S.},
     TITLE = {Elliptic relative equilibria in the {$N$}-body problem},
   JOURNAL = {J. Differential Equations},
  FJOURNAL = {Journal of Differential Equations},
    VOLUME = {214},
      YEAR = {2005},
    NUMBER = {2},
     PAGES = {256--298},
      ISSN = {0022-0396,1090-2732},
   MRCLASS = {70F10 (37N05 70F07)},
  MRNUMBER = {2145251},
MRREVIEWER = {Jos\'e\ Claudio\ Vidal Diaz},
       DOI = {10.1016/j.jde.2004.09.006},
       URL = {https://doi.org/10.1016/j.jde.2004.09.006},
}

@article{hu2014linear,
    AUTHOR = {Hu, Xijun and Long, Yiming and Sun, Shanzhong},
     TITLE = {Linear stability of elliptic {L}agrangian solutions of the
              planar three-body problem via index theory},
   JOURNAL = {Arch. Ration. Mech. Anal.},
  FJOURNAL = {Archive for Rational Mechanics and Analysis},
    VOLUME = {213},
      YEAR = {2014},
    NUMBER = {3},
     PAGES = {993--1045},
      ISSN = {0003-9527,1432-0673},
   MRCLASS = {70F07},
  MRNUMBER = {3218836},
MRREVIEWER = {Charalampos\ Skokos},
       DOI = {10.1007/s00205-014-0749-6},
       URL = {https://doi.org/10.1007/s00205-014-0749-6},
}

@book{long2002index,
    AUTHOR = {Long, Yiming},
     TITLE = {Index theory for symplectic paths with applications},
    SERIES = {Progress in Mathematics},
    VOLUME = {207},
 PUBLISHER = {Birkh\"auser Verlag, Basel},
      YEAR = {2002},
     PAGES = {xxiv+380},
      ISBN = {3-7643-6647-8},
   MRCLASS = {37J45 (34C25 37-02 53D40 58-02 58E05 70H05)},
  MRNUMBER = {1898560},
MRREVIEWER = {Thomas\ Bartsch},
       DOI = {10.1007/978-3-0348-8175-3},
       URL = {https://doi.org/10.1007/978-3-0348-8175-3},
}

@article{hu2010morse,
    AUTHOR = {Hu, Xijun and Sun, Shanzhong},
     TITLE = {Morse index and stability of elliptic {L}agrangian solutions
              in the planar three-body problem},
   JOURNAL = {Adv. Math.},
  FJOURNAL = {Advances in Mathematics},
    VOLUME = {223},
      YEAR = {2010},
    NUMBER = {1},
     PAGES = {98--119},
      ISSN = {0001-8708,1090-2082},
   MRCLASS = {37J25 (37J45 37N05 53D12 58E05 70F07)},
  MRNUMBER = {2563212},
MRREVIEWER = {Igor\ Hoveijn},
       DOI = {10.1016/j.aim.2009.07.017},
       URL = {https://doi.org/10.1016/j.aim.2009.07.017},
}

@article{long1999bott,
    AUTHOR = {Long, Yiming},
     TITLE = {Bott formula of the {M}aslov-type index theory},
   JOURNAL = {Pacific J. Math.},
  FJOURNAL = {Pacific Journal of Mathematics},
    VOLUME = {187},
      YEAR = {1999},
    NUMBER = {1},
     PAGES = {113--149},
      ISSN = {0030-8730,1945-5844},
   MRCLASS = {37J45 (34C25 53D12 58E05)},
  MRNUMBER = {1674313},
MRREVIEWER = {James\ F.\ Reineck},
       DOI = {10.2140/pjm.1999.187.113},
       URL = {https://doi.org/10.2140/pjm.1999.187.113},
}

@article{long2000precise,
    AUTHOR = {Long, Yiming},
     TITLE = {Precise iteration formulae of the {M}aslov-type index theory
              and ellipticity of closed characteristics},
   JOURNAL = {Adv. Math.},
  FJOURNAL = {Advances in Mathematics},
    VOLUME = {154},
      YEAR = {2000},
    NUMBER = {1},
     PAGES = {76--131},
      ISSN = {0001-8708,1090-2082},
   MRCLASS = {37J45 (34C25 53D12)},
  MRNUMBER = {1780096},
MRREVIEWER = {James\ F.\ Reineck},
       DOI = {10.1006/aima.2000.1914},
       URL = {https://doi.org/10.1006/aima.2000.1914},
}

@article{hu2009index,
    AUTHOR = {Hu, Xijun and Sun, Shanzhong},
     TITLE = {Index and stability of symmetric periodic orbits in
              {H}amiltonian systems with application to figure-eight orbit},
   JOURNAL = {Comm. Math. Phys.},
  FJOURNAL = {Communications in Mathematical Physics},
    VOLUME = {290},
      YEAR = {2009},
    NUMBER = {2},
     PAGES = {737--777},
      ISSN = {0010-3616,1432-0916},
   MRCLASS = {37J45 (47J30 53D12 70F10 70H12 70K20)},
  MRNUMBER = {2525637},
MRREVIEWER = {Vittorio\ Coti Zelati},
       DOI = {10.1007/s00220-009-0860-y},
       URL = {https://doi.org/10.1007/s00220-009-0860-y},
}

@article {Danby1964,
    AUTHOR = {Danby, J. M. A.},
     TITLE = {The stability of the triangular {L}agrangian points in the
              general problem of three bodies},
   JOURNAL = {Astronom. J.},
  FJOURNAL = {The Astronomical Journal},
    VOLUME = {69},
      YEAR = {1964},
     PAGES = {294--296},
      ISSN = {0004-6256},
   MRCLASS = {85.34},
  MRNUMBER = {165957},
       DOI = {10.1086/109271},
       URL = {https://doi.org/10.1086/109271},
}

@article {Roberts2002,
    AUTHOR = {Roberts, Gareth E.},
     TITLE = {Linear stability of the elliptic {L}agrangian triangle
              solutions in the three-body problem},
   JOURNAL = {J. Differential Equations},
  FJOURNAL = {Journal of Differential Equations},
    VOLUME = {182},
      YEAR = {2002},
    NUMBER = {1},
     PAGES = {191--218},
      ISSN = {0022-0396,1090-2732},
   MRCLASS = {70F07 (70F15)},
  MRNUMBER = {1912075},
MRREVIEWER = {Jes\'us\ F.\ Palaci\'an},
       DOI = {10.1006/jdeq.2001.4089},
       URL = {https://doi.org/10.1006/jdeq.2001.4089},
}

@article {Mart2006,
    AUTHOR = {Mart\'inez, Regina and Sam\`a, Anna and Sim\'o, Carles},
     TITLE = {Stability diagram for 4{D} linear periodic systems with
              applications to homographic solutions},
   JOURNAL = {J. Differential Equations},
  FJOURNAL = {Journal of Differential Equations},
    VOLUME = {226},
      YEAR = {2006},
    NUMBER = {2},
     PAGES = {619--651},
      ISSN = {0022-0396,1090-2732},
   MRCLASS = {37J25 (34C20 34D05 70F07)},
  MRNUMBER = {2237694},
MRREVIEWER = {Cristina\ Stoica},
       DOI = {10.1016/j.jde.2006.01.014},
       URL = {https://doi.org/10.1016/j.jde.2006.01.014},
}

@incollection {Mart2005,
    AUTHOR = {Mart\'inez, Regina and Sam\`a, Anna and Sim\'o, Carles},
     TITLE = {Stability of homographic solutions of the planar three-body
              problem with homogeneous potentials},
 BOOKTITLE = {E{QUADIFF} 2003},
     PAGES = {1005--1010},
 PUBLISHER = {World Sci. Publ., Hackensack, NJ},
      YEAR = {2005},
      ISBN = {981-256-169-2},
   MRCLASS = {70F10 (34D20 70K20)},
  MRNUMBER = {2185164},
       DOI = {10.1142/9789812702067\_0166},
       URL = {https://doi.org/10.1142/9789812702067_0166},
}

@misc{wangZhouBoundaries2026,
       AUTHOR = {Wang, Jian and Zhou, Qinglong},
        TITLE = {Precise Analytic Boundaries and Positive Symplectic Paths in the Stability Diagrams of Elliptic Relative Equilibria},
 HOWPUBLISHED = {Preprint, \href{https://arxiv.org/abs/2611.21172}{arXiv:2611.21172}},
         YEAR = {2026},
       EPRINT = {2611.21172},
ARCHIVEPREFIX = {arXiv},
          URL = {https://arxiv.org/abs/2611.21172},
}

@misc{huWuDiagram2026,
       AUTHOR = {Hu, Xijun and Wu, Li},
        TITLE = {The linear stability diagram of the elliptic {Lagrange} triangle},
 HOWPUBLISHED = {Preprint, \href{https://arxiv.org/abs/2611.40170}{arXiv:2611.40170}},
         YEAR = {2026},
       EPRINT = {2611.40170},
ARCHIVEPREFIX = {arXiv},
          URL = {https://arxiv.org/abs/2611.40170},
}

@article{iturriagaMadernaJacobi2026,
    AUTHOR = {Iturriaga, Renato and Maderna, Ezequiel},
     TITLE = {A natural decomposition of the {Jacobi} equation for some classes of {$N$}-body problems},
   JOURNAL = {J. Differential Equations},
  FJOURNAL = {Journal of Differential Equations},
    VOLUME = {469},
      YEAR = {2026},
     PAGES = {114421},
       DOI = {10.1016/j.jde.2026.114421},
       URL = {https://doi.org/10.1016/j.jde.2026.114421},
}

@misc{huWuZhuSeparation2026,
       AUTHOR = {Hu, Xijun and Wu, Li and Zhu, Ao},
        TITLE = {Strict Separation of Antiperiodic Degeneracy Curves for Elliptic {Euler} and {Lagrangian} Solutions},
 HOWPUBLISHED = {Preprint, \href{https://arxiv.org/abs/2611.01719}{arXiv:2611.01719}},
         YEAR = {2026},
       EPRINT = {2611.01719},
ARCHIVEPREFIX = {arXiv},
          URL = {https://arxiv.org/abs/2611.01719},
}

\end{document}